\PassOptionsToPackage{dvipsnames,svgnames}{xcolor}
\documentclass[leqno,a4paper,11pt]{article}

\usepackage{xcolor}
\definecolor{darkgreen}{RGB}{0,0,0} 
\definecolor{restructured}{RGB}{0,0,0}
\definecolor{moved}{RGB}{0,0,0}

\usepackage{amsmath,amsthm,amssymb}
\usepackage[utf8]{inputenc}
\usepackage[T1]{fontenc}
\usepackage{comment}

\usepackage{amscd}

\usepackage{cancel}
\usepackage[normalem]{ulem}

\usepackage{enumerate}
\usepackage{bbm}
\usepackage{todonotes}
\usepackage{mathrsfs}
\usepackage{mathabx}
\usepackage[hidelinks]{hyperref}
\usepackage{nicefrac}
\usepackage{tikz}
\usepackage{tikz-cd}
\usetikzlibrary{matrix}

\usepackage{url}
\makeatletter
\g@addto@macro{\UrlBreaks}{\UrlOrds}
\makeatother

\usepackage[sort,numbers]{natbib}

\providecommand{\noopsort}[1]{} 

\def\qed{\unskip\quad \hbox{\vrule\vbox
to 6pt {\hrule width 4pt\vfill\hrule}\vrule} }

\newcommand{\bez}{\nopagebreak\hspace*{\fill}
 \nolinebreak$\qed$\vspace{5mm}\par}

\newtheorem{Th}{Theorem}[section]
\newtheorem{Prop}[Th]{Proposition}

\newtheorem{IntroTh}{Theorem}

\newtheorem{IntroProp}[IntroTh]{Proposition}

\newtheorem{IntroCor}[IntroTh]{Corollary}

\newtheorem{Lemma}[Th]{Lemma}
\newtheorem{Conj}{Conjecture}[section]
\newtheorem{Cor}[Th]{Corollary}

\theoremstyle{definition}
\newtheorem{Def}{Definition}[section]
\newtheorem{Remark}[Th]{Remark}

\newtheorem{Example}[Th]{Example}
\newtheorem{Question}[Conj]{Question}

\newcommand{\beq}{\begin{equation}}
\newcommand{\eeq}{\end{equation}}

\def\scalar(#1,#2){(#1\mid#2)}

\newcommand{\raz}{\mathbbm{1}}
\newcommand{\bax}{\overline{x}}
\newcommand{\baX}{\overline{X}}
\newcommand{\bamu}{\overline{\mu}}

\newcommand{\ca}{{\cal A}}
\newcommand{\cb}{{\cal B}}
\newcommand{\cc}{{\cal C}}
\newcommand{\cd}{{\cal D}}
\newcommand{\ce}{{\cal E}}
\newcommand{\cf}{{\cal F}}

\newcommand{\cm}{{\cal M}}

\newcommand{\xbm}{(X,{\cal B},\mu)}

\newcommand{\ycn}{(Y,{\cal C},\nu)}
\newcommand{\zdk}{(Z,{\cal D},\kappa)}
\newcommand{\ot}{\otimes}
\newcommand{\ov}{\overline}
\newcommand{\la}{\lambda}
\newcommand{\wh}{\widehat}

\newcommand{\Q}{\mathbb{Q}}
\newcommand{\R}{{\mathbb{R}}}
\newcommand{\T}{{\mathbb{T}}}
\newcommand{\C}{{\mathbb{C}}}
\newcommand{\Z}{{\mathbb{Z}}}
\newcommand{\N}{{\mathbb{N}}}
\newcommand{\E}{{\mathbb{E}}}
\newcommand{\EE}{{\mathbb{E}}}
\newcommand{\PP}{{\mathbb{P}}}
\newcommand{\D}{{\mathbb{D}}}
\newcommand{\vep}{\varepsilon}

\newcommand{\mob}{\boldsymbol{\mu}}

\newcommand{\bfu}{\boldsymbol{u}}

\newcommand{\ck}{\mathcal{K}}

\newcommand{\cA}{\mathcal A}
\newcommand{\cB}{\mathcal B}
\newcommand{\cI}{\mathcal I}

\newcommand{\Hpp}{H_{\mathrm{pp}}}
\newcommand{\PA}{P_{\cA}}

\theoremstyle{remark}

\newcommand{\dimP}{\operatorname{dim}_{\mathrm P}}

\providecommand{\Leb}{\mathrm{Leb}}

\begin{document}
\title{
Universal models for characteristic classes and orthogonality in dynamics. I}
\author{J.\ Aaronson, A.\,I.\ Danilenko,
J.\ Ku\l aga-Przymus,  M.\ Lema\'{n}czyk}
\maketitle

\begin{abstract}
We study universal (compact) topological models for characteristic classes of probability-preserving automorphisms.
{We establish general obstructions to their existence
and characterize the classes admitting universal models
as those generated by the invariant measures of a single
compact topological system.
In particular, every characteristic class generated
by an ergodic automorphism admits a universal model.}
 We entirely solve the problem in the class of systems whose a.a.\ ergodic components have discrete spectrum contained in a prescribed subgroup of the circle by showing that universal models exist if and only if the subgroup is sigma-compact.

Our motivation comes from arithmetic orthogonality: universal models offer a way to address an entire class of dynamical systems by studying a single topological system. We make this approach precise through a transfer principle involving the strong MOMO property. Applications include some cases of Möbius disjointness, and arithmetic orthogonality for classes generated by automorphisms with minimal self-joinings.
\end{abstract}

\tableofcontents

\section{Introduction}

\subsection*{The universal-model problem}

A characteristic class  $\mathcal F$ is a collection of
probability-preserving automorphisms closed under isomorphisms, factors and countable
joinings.
Characteristic classes play an important role in ergodic theory and its applications (see e.g.\ \cite{Ka-Ku-Le-Ru} and references therein).
The main problem studied in this paper
is to determine which characteristic classes admit a single
compact topological system $(X,T)$ whose invariant measures $\mu$ realize
\emph{exactly} $\mathcal F$: every $(X,\mu,T)$ belongs to $\mathcal F$,
and every member of $\mathcal F$ is isomorphic to $(X,\nu,T)$ for some
$T$-invariant probability measure $\nu$.
We call $(X, T)$ a \emph{universal
model of $\mathcal F$}.
It gathers an entire measure-theoretic class into one topological
system while excluding invariant measures outside the class.

Related problems concerning the existence of models
for certain classes of measure-preserving systems have been studied previously:
see, for example,
Weiss' universal minimal models \cite{WeissUniversal} and results concerning entropy by
Downarowicz--Serafin \cite{DoSeUniversal} and Serafin \cite{Se}.
In contrast, we study proper nontrivial characteristic classes $\mathcal F$, so they must satisfy  (\cite{Ka-Ku-Le-Ru})
\begin{equation}\label{krot}
\text{{\bf ID}}\subseteq\mathcal F\subseteq \text{{\bf ZE}},
\end{equation}
where {\bf ID} is the class of identity automorphisms and {\bf ZE} is the class of 0-entropy systems.
Note that  ${\bf ID}$, i.e.\ the smallest nontrivial
characteristic class, has  $([0,1], \text{Id})$ as a universal model  \cite{Ka-Ku-Le-Ru},
whereas ${\bf ZE}$, the largest proper characteristic class \cite{Ka-Ku-Le-Ru},
 has no universal
model  \cite{Se}.
We therefore ask which characteristic classes between these two extremes
admit universal models.
Our motivation for studying universal models in this framework comes from
arithmetic orthogonality, as explained at the end of the Introduction.

For a characteristic class $\mathcal F$, let $ \mathcal F_{\rm ec}$ be the set of all
automorphisms almost all of whose ergodic components belong to $\mathcal F$.
We note that $ \mathcal F_{\rm ec}$ is also a characteristic class \cite{Ka-Ku-Le-Ru}.

We write $\T$ for the unit circle with multiplication and identify
$\mathbb R/\mathbb Z$ with $\T$ via $t+\mathbb Z\mapsto e^{2\pi i t}$
when using additive coordinates.
We now state the main results and comment on their implications.

\begin{IntroTh}[general obstructions]\label{intro:obstructions}
Let $\mathcal F$ be a nontrivial  characteristic class.
If $\mathcal F$
has a universal model, then:
\begin{enumerate}[(i)]
\item  $\mathcal F$ is an ec-class, i.e.
$
        \mathcal F=\mathcal F_{\rm ec},
$
\item the
realization set of the nonatomic part of $\mathcal F$, i.e.
$$
\{S\in {\rm Aut}([0,1],\textcolor{black}{\Leb})\colon S\in\mathcal F\}
$$
is analytic, where ${\rm Aut}([0,1],\textcolor{black}{\Leb})$ is the group of all
measure-pre\-serving automorphisms of the space $([0,1],\textcolor{black}{\Leb})$.
\item
the point spectrum $\Lambda(\cf)$~
\footnote{Every subgroup $\Lambda\leq\T$, including
a nonmeasurable one, can arise as the
point spectrum of a characteristic class:
indeed,
$\Lambda({\bf DISP}(\Lambda))=\Lambda$.
Moreover, $\Lambda(\cf)$ is already
the union of the point spectra of the
ergodic members of $\cf$.
Consequently,
$\Lambda(\cf)=\Lambda(\cf_{\rm ec})$.
}  of the class $\cf$, i.e.,
    the union
$\Lambda(\cf):=\bigcup_{R\in\mathcal F}\Lambda(R)$ of the point spectra $\Lambda(R)$ of all members
of $\mathcal F$ is a sigma-compact subgroup of $\T$.
\end{enumerate}
\end{IntroTh}

Let ${\bf DISP}$ denote the set of automorphisms with discrete spectrum.
It is a characteristic class and
${\bf DISP}\subsetneq{\bf DISP}_{\rm ec}$ \cite{Ka-Ku-Le-Ru}.
Condition (i) therefore implies that ${\bf DISP}$ has no universal model.
Condition (ii) concerns descriptive complexity.
In Corollary~\ref{c:DISTno}, we use condition (ii) and
the theorem of Beleznay--Foreman
\cite{Bo-Fo} to show that the characteristic class ${\bf DIST}$ of distal
automorphisms has no universal model.
Condition~(ii) also rules out universal models
for ${\bf DISP}(\Lambda)_{\rm ec}$ whenever
$\Lambda$ is non-analytic
(Corollary~\ref{c:nonLeb}).
More generally, Theorem~\ref{intro:lambda-model}
gives a complete characterization valid for
every subgroup $\Lambda\leq\T$:
${\bf DISP}(\Lambda)_{\rm ec}$ admits a universal
model if and only if $\Lambda$ is sigma-compact.
Necessity follows from condition~(iii),
while sufficiency follows from our explicit
construction.

We note that ${\bf ZE}$ satisfies conditions (i)--(iii) (see \cite{Ro} for (ii)), yet has no universal model \cite{Se}.
However, the entropic obstruction argument in \cite{Se}
does not seem to extend to other, smaller characteristic classes.

\subsection*{Ec-discrete-spectrum classes}
The class ${\bf DISP}_{\rm ec}$, which consists of systems almost all of whose
ergodic components have discrete spectrum, turns out to be precisely the
class of systems with relative discrete spectrum over the sigma-algebra of invariant sets;
see Proposition~\ref{re:mrak}.
Let $G=\T^{\mathbb N}$ and define
$$
A(y,v,k)=(y,v,yk)\quad\text{on }G^3.
$$
Then $A$ is a continuous group automorphism of $G^3$.

\begin{IntroTh}[${\bf DISP}_{\rm ec}$ model]
\label{intro:disp-model}
\label{thm:disp-ec-universal-model}
Automorphism $(G^3,A)$ is a  universal model for
${\bf DISP}_{\rm ec}$.
Moreover, every $T\in{\bf DISP}_{\rm ec}$ admits the
following special representation on $(G^3,A)$: there exists 
a probability measure $\eta$  on $G^2$ such that $T$ is isomorphic to
$(G^3,\widetilde\eta,A)$, where
$$
\widetilde\eta=\int_{G\times G}\delta_y\otimes\delta_{v}\otimes\lambda_{K_y}\,d\eta(y,v)
$$
where $K_y\subset G$ is the closure of the subgroup generated by $y$, and $\lambda_{K_y}$ is the Haar measure on $K_y$.
\end{IntroTh}

\begin{Remark}  It is not hard to see that
${\bf DISP}_{\rm ec}={\bf NIL}_1$ \cite{Ka-Ku-Le-Ru}, where by ${\bf NIL}_s$ we denote the class of automorphisms whose a.a.\ ergodic components are inverse limits of nil-systems of step $\leq s$, $s=1,2,\ldots$, or $s=\infty$. For constructions of universal models for these nil-classes and relations with the logarithmic Sarnak's conjecture, see the continuation of this paper \cite{Da-Ku-Le}.
\end{Remark}

The class ${\bf DISP}$ contains many natural characteristic classes.
Indeed, let $\Lambda$ be a subgroup of $\mathbb T$.
Let ${\bf DISP}(\Lambda)$ consist of all automorphisms with discrete spectrum
all of whose eigenvalues belong to $\Lambda$ (note that $\Lambda=\Lambda ({\bf DISP}(\Lambda))=\Lambda ({\bf DISP}(\Lambda)_{\rm ec})$).
If $\Lambda$ is countable then it is not hard to see that
${\bf DISP}(\Lambda)_{\text{ec}}={\bf DISP}(\Lambda)$, while
if $\Lambda$ is Borel and uncountable, then
${\bf DISP}(\Lambda)_{\text{ec}}\supsetneq{\bf DISP}(\Lambda)$.
If $\Lambda$ is $F_\sigma$ (equivalently,
sigma-compact), choose an increasing sequence of compact sets $\Lambda_m$ with
$\{1\}\subset\Lambda_1$ and $\bigcup_m\Lambda_m=\Lambda$, and put
$\Lambda_\infty=\prod_m\Lambda_m$.
Define the homeomorphism $ A_\Lambda$ of
 $\Lambda_\infty\times G\times G$ by
\[
 A_\Lambda(y,v,k)=(y,v,yk).
\]

\begin{IntroTh}
\label{intro:lambda-model}
Let $\Lambda\leq\T$ be an arbitrary subgroup.
Then ${\bf DISP}(\Lambda)_{\rm ec}$ admits
a universal model if and only if
$\Lambda$ is sigma-compact.

If $\Lambda$ is sigma-compact, the topological
system
\[
(\Lambda_\infty\times G\times G,A_\Lambda)
\]
defined above is a universal model for
${\bf DISP}(\Lambda)_{\rm ec}$. Moreover, every
$S\in{\bf DISP}(\Lambda)_{\rm ec}$
is isomorphic to
\[
(\Lambda_\infty\times G\times G,
 \widetilde\eta,A_\Lambda)
\]
for some $A_\Lambda$-invariant probability
measure $\widetilde\eta$ satisfying,
modulo $\widetilde\eta$,
\[
\mathcal I(A_\Lambda)
=\mathcal B_{\Lambda_\infty\times G}
 \otimes\{\emptyset,G\}.
\]
\end{IntroTh}

In particular, it follows that there are Borel subgroups for which no such model exists
(Example~\ref{ex:A1-factorial}).

\subsection*{Universal models and generation}
It is not hard to see that the intersection of any family of characteristic classes is a characteristic class. {For a family $(\cf_i)_{i\in I}$ of characteristic classes,
we denote by $\bigvee_{i\in I}\cf_i$ the smallest
characteristic class containing all the $\cf_i$.}
Given an automorphism $T$, let $\mathcal F(T)$ be the smallest
characteristic class containing $T$.
In fact, $\mathcal F(T)$ is the class of factors
of countable self-joinings of $T$ \cite[Section~2.1]{Ka-Ku-Le-Ru}.

We ask when the characteristic class $\cf(T)$ generated
by an automorphism $T$ admits a universal model.
This is not always the case:
Berk, G\'orska and de la Rue construct nonidentity
automorphisms $T$ disjoint from all ergodic systems,
i.e.\ $T\in{\rm Erg}^{\perp}$, for which
$\cf(T)\subset{\rm Erg}^{\perp}$
\cite[Corollary~30]{Be-Go-Ru}.
Since ${\rm Erg}^{\perp}$ contains no nontrivial ergodic
automorphism, such examples cannot satisfy
$\cf(T)=\cf(T)_{\rm ec}$.
By Theorem~\ref{intro:obstructions}(i),
the corresponding classes admit no universal model.

To study the existence of universal models for generated
classes, we introduce a more general notion of generation.

For a topological system $(X,T)$, let $\cf(X,T)$ denote
the smallest characteristic class containing all systems
$(X,\nu,T)$, $\nu\in M(X,T)$.
We call a characteristic class $\cf$ topologically
generated if $\cf=\cf(X,T)$ for some topological
system $(X,T)$.
Denote by $M(X^{\mathbb N})$ the space of all Borel
probability measures on $X^{\mathbb N}$, endowed with
the weak-$*$ topology.
The coordinatewise action $T^{\times\mathbb N}$ induces
the homeomorphism
\[
(T^{\times\mathbb N})_*\rho
=\rho\circ(T^{\times\mathbb N})^{-1}
\]
of $M(X^{\mathbb N})$.

\begin{IntroTh}
\label{intro:topgen}
We have the following.
\begin{enumerate}[(i)]
\item
A characteristic class admits a universal model
if and only if it is topologically generated.
In particular, every nontrivial topologically generated
characteristic class $\cf$ satisfies $\cf=\cf_{\rm ec}$.
\item
For every topological system $(X,T)$, the system
\[
\bigl(M(X^{\mathbb N}),(T^{\times\mathbb N})_*\bigr)
\]
is a universal model for $\cf(X,T)$.
\item
If $(X,T)$ has zero topological entropy, then
\[
\cf(X,T)\subsetneq{\bf ZE}.
\]
\item
For every sequence of topological systems $(X_n,T_n)$,
$n\geq 1$, we have
\[
\bigvee_{n\geq1}\cf(X_n,T_n)
=
\cf\left(\prod_{n\geq1}X_n,\prod_{n\geq1}T_n\right).
\]
In particular, the family of characteristic classes admitting
universal models is closed under countable suprema.
\end{enumerate}
\end{IntroTh}

The following is an immediate consequence of Theorem~\ref{intro:topgen}(ii)
and the Jewett--Krieger theorem, with a finite cycle providing the
uniquely ergodic model in the periodic case.

\begin{IntroCor}
\label{intro:generated}
Let $R$ be an ergodic probability-preserving automorphism and let
$(X,T)$ be any uniquely ergodic topological model of $R$. Then
\[
\cf(R)=\cf(X,T).
\]
Moreover,
\(
\bigl(M(X^{\mathbb N}),(T^{\times\mathbb N})_*\bigr)
\)
is a universal model for $\cf(R)$.
\end{IntroCor}

The nontriviality assumption in
Theorem~\ref{intro:topgen}(i) is essential for the ec assertion.
Indeed, the characteristic class generated by the one-point
automorphism consists only of the one-point system,
whereas the associated ec-class is ${\bf ID}$.


If an ergodic $T$ has zero entropy, then
$\cf(T)\subsetneq{\bf ZE}$.
Indeed, a uniquely ergodic model of $T$ has zero topological
entropy by the variational principle, so the inclusion follows from
Corollary~\ref{intro:generated} and Theorem~\ref{intro:topgen}(iii).
If an ergodic $T$ has positive entropy, then $\cf(T)$
is the class of all automorphisms (see (\ref{krot})).





{\color{black}
The class ${\bf DISP}_{\rm ec}$ is generated by a
single nonergodic automorphism. Indeed, let
$A_{2,0}(x,z)=(x,xz)$ on $\T^2$ and
$T_0=(\T^2,\la_{\T^2},A_{2,0})$.
By Proposition~\ref{prop:DISPec-single},
\[
\cf(T_0)={\bf DISP}_{\rm ec}.
\]
{\color{black}
Since $A_{2,0}$ is a continuous group automorphism
of $\T^2$, Remark~\ref{rem:compact-group-topgen} yields
\[
\cf(T_0)=\cf(\T^2,A_{2,0}).
\]
Thus ${\bf DISP}_{\rm ec}$ is topologically generated.
While Theorem~\ref{intro:topgen}(ii) provides a universal
model for this class, Corollary~\ref{cor:A2-power-model}
gives a particularly simple one, namely}
\[
\bigl((\T^2)^\N,A_{2,0}^{\times\N}\bigr).
\]
However, this class cannot be generated by an
ergodic automorphism.\footnote{An ergodic generator
would itself have discrete spectrum, so the
characteristic class it generates would be
contained in ${\bf DISP}$, whereas
${\bf DISP}\subsetneq{\bf DISP}_{\rm ec}$.}
Nevertheless, it equals the intersection of two characteristic classes each of which is  generated by  an ergodic automorphism.
Indeed, consider now the classical algebraic Anzai skew products
$A_{2,\alpha}$ on $(\mathbb T^2, \textcolor{black}{\la_{\T^2}})$:
$$
A_{2,\alpha}(y,v)=(ye^{2\pi i\alpha}, yv) \qquad\text{($\alpha$ is an irrational number)},
$$

\begin{IntroTh}
\label{intro:skew}
\label{thm:skewshift-intersection}
\label{cor:all-irrational}

Let $\alpha,\beta$ be irrational. Then
\[
\mathcal F(A_{2,\alpha})\cap\mathcal F(A_{2,\beta})
= {\bf DISP}_{\rm ec}
=\cf(T_0)
\]
if and only if $1,\alpha,\beta$ are linearly
independent over $\mathbb Q$.
\end{IntroTh}

\begin{Remark}
The existence of a single nonergodic generator
for ${\bf DISP}_{\rm ec}$ raises a natural question:
for which Borel subgroups $\Lambda\leq\T$
is ${\bf DISP}(\Lambda)_{\rm ec}$ generated
by a single automorphism?

For uncountable Borel $\Lambda$, such a generator
must be nonergodic, since an ergodic generator
would generate a class contained in ${\bf DISP}$.
This question leads to a problem in harmonic
analysis which is solved in \cite{Ku}.
\end{Remark}
\par}

The existence of a universal model and the construction
of a model with additional structural properties are
two different issues.
While Theorem~\ref{intro:topgen} provides a general
construction, Theorems~\ref{intro:disp-model}
and~\ref{intro:lambda-model} give explicit representations
of the members of the corresponding characteristic
classes that will be useful in the arithmetic part
of the paper.

 For the MSJ automorphisms $T$, there is an explicit description of factors  for the  infinite self-joinings of $T$ \cite{Rud}.
 Based on this description, we provide an alternative universal model for $\mathcal F(T)$.

\begin{IntroTh}[MSJ-generated classes]\label{intro:msj}
If $T$ is a minimal self-joining automorphism (in the sense of Rudolph  \cite{Rud})
defined on a nonatomic space, then $\mathcal F(T)$ admits an explicit universal model
based on the structure of factors of the infinite
Cartesian power of $T$.
\end{IntroTh}
The construction is given in Section~\ref{secMSJ}.
The resulting model admits a continuous equivariant
embedding into the universal model given by
{\color{black}Corollary~\ref{intro:generated}}, but the two models
are not topologically conjugate
(see Remark~\ref{r:dwa}).

More generally, for a nontrivial characteristic class
$\cf$ admitting a universal model, the family of its
universal models is closed under nonempty finite and
countable Cartesian products, products with identity
systems, the passage from
$(X,T)$ to $(M(X),T_*)$, finite disjoint unions
and one-point compactifications of countable
disjoint unions.
See Proposition~\ref{prop:UM-closure}
for further closure properties.
%
%


\subsection*{Arithmetic motivation and the transfer principle}

We now explain the arithmetic motivation announced above.  Briefly, universal
models can reduce a class orthogonality question to
verifying the strong $\bfu$-MOMO property on a single topological system.

Let $\bfu\colon\mathbb N\to\mathbb D$, where
$\mathbb D=\{z\in\mathbb C:|z|\leq1\}$. For a topological system $(Z,R)$,
orthogonality $(Z,R)\perp \bfu$ means that
\begin{equation}\label{sarn}
 \frac1N\sum_{n<N}f(R^nz)\bfu(n)\longrightarrow0
 \qquad\text{for all }f\in C(Z),\ z\in Z.
\end{equation}
Given a characteristic class $\mathcal F$, let
$\mathcal C_{\mathcal F}$ consist of topological systems all of whose
invariant measures yield measure-theoretic systems in $\mathcal F$. In particular, if $\cf$ has a universal model, then this model belongs to $\mathcal{C}_{\mathcal{F}}$. The class orthogonality question $\mathcal C_{\mathcal F}\perp\bfu$  asks whether \eqref{sarn} holds for all systems in $\mathcal C_{\mathcal F}$. Since every nontrivial
characteristic class contains identity systems, this assertion requires
the Ces\`aro mean $M(\bfu)=\lim_{N\to\infty}\frac1N\sum_{n<N}\bfu(n)$ of $\bfu$ to vanish. Therefore, from now on we assume that $M(\bfu)=0$.
The celebrated conjecture of Sarnak \cite{Sa} is a class orthogonality problem, with $\bfu=\mob$ the M\"obius function and $\cf$ the largest proper characteristic class, i.e.\ $\cf=${\bf ZE}, cf.~\eqref{krot}. By replacing Ces\`aro averages in \eqref{sarn} by their logarithmic counterparts, we obtain logarithmic orthogonality problems: $(Z,R)\perp_{\rm log}\bfu$ and $\mathcal{C}_{\mathcal{F}}\perp_{\rm log}\bfu$.

The strong $\bfu$-MOMO property plays an important role in these orthogonality problems: $(Z,R)$ has this property if
\begin{equation}\label{momou}
\frac1{b_K}\sum_{k<K}\Big\|\sum_{b_k\leq n<b_{k+1}}\bfu(n)\cdot f\circ R^n\Big\|_{C(Z)}\to 0
\end{equation}
for all $f\in C(Z)$ and all increasing sequences $(b_k)$ satisfying $b_{k+1}-b_k\to\infty$  \cite{Ab-Ku-Le-Ru}, \cite{Go-Le-Ru1}.
Clearly, the strong $\bfu$-MOMO property implies orthogonality, but at the ec-class level the two properties are equivalent:  $\mathcal{C}_{\mathcal{F}}\perp \bfu$ if and only if all systems in $\mathcal{C}_{\mathcal{F}}$ satisfy the strong $\bfu$-MOMO property \cite{Ka-Ku-Le-Ru}.  We now have the following result.

\begin{IntroTh}[one-system transfer]\label{intro:transfer}\label{thm:transfer-single-host}\label{theorem:g}
Assume that a topological system $(X,T)$ has the strong $\bfu$-MOMO
property.  Let $(Z,R)$ be another topological system such that for every $\nu\in M^e(Z,R)$, that is, for every $R$-invariant ergodic measure $\nu$,
there exists $\nu'\in M^e(X,T)$ such that the
measure-preserving systems $(Z,\nu,R)$ and $(X,\nu',T)$ are isomorphic.
Then $(Z,R)\perp\bfu$.  If, instead, $(X,T)$ has the logarithmic strong
$\bfu$-MOMO property, then $(Z,R)\perp_{\log}\bfu$.
\end{IntroTh}

Recall that every nontrivial characteristic class
admitting a universal model is an ec-class
(Theorem~\ref{intro:obstructions}(i)).
The following theorem makes universal models effective in arithmetic orthogonality.

\begin{IntroTh}\label{intro:momo7} Assume that $\cf$ is a nontrivial characteristic class with a universal model $(X,T)$.
Then $\mathcal{C}_{\mathcal{F}}\perp\bfu$ if and only if $(X,T)$ enjoys the strong $\bfu$-MOMO property. \end{IntroTh}

For a topological system $(X,T)$,
the universal model constructed in
Theorem~\ref{intro:topgen}(ii) leads to a more concrete
criterion: if $\|\bfu\|_{u^1}=0$, then
$\mathcal C_{\cf(X,T)}\perp\bfu$ if and only if
every finite Cartesian power of $(X,T)$ has the
strong $\bfu$-MOMO property
(see Corollary~\ref{cor:topgen-momo}).

\begin{Remark}
Sarnak's conjecture is a major motivation
for the present paper.
A natural continuation concerns a different
transfer question.
Suppose that orthogonality to $\bfu$ holds
for every uniquely ergodic model of every
ergodic member of $\cf$.
For which other systems in $\mathcal C_{\cf}$
does orthogonality to $\bfu$ follow?

This question leads to the notions of
enclosedness and Markov closedness,
with connections to the classical
$\bar d$-distance.
This direction is pursued in
\cite{Aa-Da-Ku-Le2};
cf.\ the Boshernitzan problem
\cite{Co-Do-Se,Go-Le-Ru}.
\end{Remark}

\subsection*{Localized spectral criteria and further consequences}

We now establish localized spectral criteria for
classes of the form ${\bf DISP}(\Lambda)_{\rm ec}$
and apply the criterion for finite Cartesian powers
to classes generated by MSJ automorphisms.
We recall the definition of the Gowers--Host--Kra (GHK) seminorms $u^s$ in Section~\ref{sec:11}.

\begin{IntroProp}\label{intro:bridge}\label{theorem:h}
Let $\Lambda\leq\mathbb T$ be an arbitrary Borel subgroup and assume
$\|\bfu\|_{u^1}=0$.  Then the following are equivalent:
\begin{enumerate}[(i)]
\item $\mathcal C_{{\bf DISP}(\Lambda)_{\rm ec}}\perp\bfu$;
\item for every nonempty compact $C\subset\Lambda$,
\[
 \lim_{H\to\infty}\limsup_{M\to\infty}
 \frac1M\sum_{m<M}\sup_{y\in C}
 \left|\frac1H\sum_{h<H}\bfu(m+h)y^{h}\right|=0;
\]
\item  for every nonempty compact $C\subset\Lambda$,
$A_{2,0}|_{C\times\mathbb T}$ has the strong $\bfu$-MOMO property;
\item for every Furstenberg system of $\bfu$, i.e.\ for every measure-theoretic shift system $(\mathbb{D}^{\Z},\kappa,S)$, where $\kappa=\lim_{k\to\infty}\frac1{N_k}\sum_{n<N_k}\delta_{S^n\bfu}$ and $S$ is the left shift, the spectral measure of
$\pi_0:\mathbb{D}^{\Z}\to\mathbb{D}$, $\pi_0((y_k))=y_0$ has no atoms in $\Lambda$ on almost every ergodic component.
\end{enumerate}
The logarithmic version of this result also holds.
\end{IntroProp}

We note that if $\Lambda$ is sigma-compact, condition (iii) is equivalent to the strong $\bfu$-MOMO property of the universal model of the class {\bf DISP}$(\Lambda)_{\rm ec}$.
When $\Lambda=\T$, we additionally obtain a purely ergodic-theoretic proof of the equivalence (below) first proved by Tao  in \cite[Section 4]{Ta1}\footnote{We thank N. Frantzikinakis for this information.} (together with a use of \cite{Gr-Ta-Zi}), see also Frantzikinakis
\cite[Section 4.1, the remarks following Theorem~4.1]{Fr}.

\begin{IntroProp}\label{t:m1}Assume that $\|\bfu\|_{u^1}=0$. Then $\|\bfu\|_{u^2}=0$ if and only if $\bfu$ satisfies local 1-Fourier uniformity, i.e.
\beq\label{l1fu1}
\lim_{H\to\infty}\limsup_{M\to\infty}
\frac1M\sum_{m<M}\sup_{\alpha\in\R}
\Big|\frac1H\sum_{h<H}\bfu(m+h)e^{2\pi ih\alpha}\Big|=0.\eeq An analogous result holds in the logarithmic case.
\end{IntroProp}

We recall that the problem of
whether the M\"obius function satisfies local 1-Fourier uniformity
 is open (both in Ces\`aro and logarithmic case).
 However, \cite{Ka-Le-Ri-Te} establishes the logarithmic
strong $\mob$-MOMO property for $A_{2,0}|_{C\times\T}$, for every compact set
$C\subset\T$ of Lebesgue measure zero.

\begin{samepage}
\begin{IntroProp}\label{intro:mobius-proper} Let $\Lambda\subset\T$ be a Borel subgroup.
\begin{enumerate}[(i)]
\item Whenever $\Lambda$ is proper, we have $\mathcal C_{{\bf DISP}(\Lambda)_{\rm ec}}\perp_{\rm log}\mob$. Moreover, for each topological system $(Z,R)\in\mathcal{C}_{ {\bf DISP}(\Lambda)_{\rm ec}}$, there exists a subset $A\subset\N$ of full logarithmic density such that
$$
\lim_{A\ni N\to\infty}\frac1N\sum_{n<N}f(R^nz)\mob(n)=0$$
for all $f\in C(Z)$ and $z\in Z$.
\item If $\Lambda$ has packing dimension zero,\footnote{It was recently revealed that OpenAI claims 2-Chowla conjecture to be proved; OpenAI. 2026: Ordinary Two-Point Correlations of Multiplicative Functions. OpenAI Math Release preprint. https://github.com/openai/math/blob/main/preprints/
Ordinary-two-point-correlations-of-multiplicative-
functions-September-24-2026/final.pdf. From 2-Chowla conjecture  the orthogonality assertion follows for any $\Lambda$ of zero Lebesgue measure, with the same proof as in the logarithmic case.} then $\mathcal C_{{\bf DISP}(\Lambda)_{\rm ec}}\perp \mob$.
\end{enumerate}
\end{IntroProp}
\end{samepage}

As an application of the criterion for finite Cartesian
powers, we obtain the following result for MSJ automorphisms.

\begin{IntroProp}\label{intro:msj17}
Let $T$ be as in Theorem~\ref{intro:msj}.
Then $\mathcal C_{\cf(T)}\perp\bfu$ for every
multiplicative function $\bfu:\N\to\mathbb D$
($\bfu(mn)=\bfu(m)\bfu(n)$ whenever $m$ and $n$
are coprime) with $\|\bfu\|_{u^1}=0$.
In particular, every universal model of $\cf(T)$
has the strong $\bfu$-MOMO property.
\end{IntroProp}

\subsection*{Organization}
Section 2 provides the measure-theoretic preliminaries, including factors, joinings, ergodic decompositions and measurable selection arguments.
 Section 3 is devoted to the proof of Theorem~\ref{intro:obstructions}.
 In Sections 4 and 5 we construct  the universal models of Theorems~\ref{intro:disp-model} and \ref{intro:lambda-model}, respectively. Section 4 also identifies
a single generator of ${\bf DISP}_{\rm ec}$
and provides a smaller universal model
(Proposition~\ref{prop:DISPec-single}
and Corollary~\ref{cor:A2-power-model}). Section 5 establishes the necessity
of sigma-compactness for arbitrary
spectral subgroups and gives a Borel subgroup without a universal model.
Section 6 examines the subclass of automorphisms with pure discrete spectrum.
Section~7 is devoted to topologically generated characteristic
classes. We prove Theorem~\ref{intro:topgen} and
Corollary~\ref{intro:generated}, and establish several
closure properties of the family of universal models.

 Section 8 gives the explicit construction of a universal model for characteristic classes generated by MSJ automorphisms.
  Theorem~\ref{intro:msj} is proved there.


Section 9 characterizes exactly when
the intersection of the characteristic classes
generated by two irrational Anzai skew products
equals ${\bf DISP}_{\rm ec}$
(Theorem~\ref{intro:skew}).
\par

Section 10 develops the strong $\bfu$-MOMO criteria
and product constructions, proves
Theorems~\ref{intro:transfer} and~\ref{intro:momo7},
and establishes an orthogonality criterion for
topologically generated characteristic classes
in terms of finite Cartesian powers. Finally, Section 11 proves the spectral and arithmetic results: Propositions~\ref{intro:bridge}--\ref{intro:msj17}.

\section{Preliminaries}
\subsection{Basic concepts and notation}
{\color{black}We write $\Leb$ for Lebesgue measure on $[0,1]$ and
$\la_{\T^d}$ for normalized Haar measure on $\T^d$.}

By a {\it topological dynamical system} we mean a pair $(X,T)$ where $X$ is a compact metric space and $T$ is a homeomorphism of $X$.
We will denote by \(M(X)\), \(M(X,T)\) and \(M^e(X,T)\)
the spaces of probability Borel measures on $X$, $T$-invariant probability measures on $X$ and ergodic $T$-invariant measures on $X$ respectively.


Let $(X,\mathcal B,\mu)$ be a standard probability space.
Denote by Aut$(X,\mathcal B, \mu)$ (or ${\rm Aut}(X,\mu)$) the group of automorphisms (i.e.\ of $\mu$-preserving invertible transformations) of $X$.
We endow it with the weak-$\ast$
 topology. Let
$\mathcal E(X,\mu)$ denote the subset of ergodic automorphisms of $(X,\mu)$. Then $\mathcal E(X,\mu)$ is a  $G_\delta$ subset of Aut$(X,\mu)$.
It is dense in Aut$(X,\mu)$ if $\mu$ is nonatomic.
We will not distinguish between objects (subsets, functions, transformations, sub-sigma-algebras, etc.) that agree almost everywhere.
The centralizer $C(T)$ of $T$ is the group
$$
C(T):=\{S\in\operatorname{Aut}(X,\mu):ST=TS\}.
$$


We remind that given an arbitrary sub-sigma-algebra $\mathcal A\subset \mathcal B$, there is a standard probability space $(Y,\mathcal D,\nu)$ and
a measure preserving mapping $\tau\colon(X,\mathcal B,\mu)\to(Y,\mathcal D,\nu)$
such that $\mathcal A=\{\tau^{-1}(B)\colon B\in\mathcal D\}$ mod 0.
We will use sometimes the notation $(X,\mathcal B,\mu)/\mathcal A$
for $(Y,\mathcal D,\nu)$ or simply
$X/\mathcal A$ for $Y$.
Let $Y\ni y\mapsto\mu_y$ be the corresponding system of conditional measures on $X$.
This means that $\mu=\int_Y\mu_y\,d\nu(y)$ and $\mu_y(\tau^{-1}(y))=1$ at $\nu$-a.e.\ $y\in Y$.
We also note that $\int f\, d\mu_{\tau(x)}=\EE(f\mid \mathcal A)(x)$ at a.e.\ $x\in X$ for each bounded Borel function $f\colon X\to\Bbb R$.

There is a one-to-one correspondence between the sub-sigma-algebras in $\mathcal B$ and the
$*$-weakly closed unital $*$-subalgebras
of the von Neumann algebra $L^\infty(X,\mu)$ acting on $L^2(X,\mu)$ via multiplication.
We note that $L^2(\mathcal A,\mu)$ is a closed $L^\infty(\mathcal A)$-invariant subspace of $L^2(X,\mu)$.
The disintegration of $\mu$ with respect to $\nu$  yields a decomposition of $L^2(X,\mu)$ into direct integral of Hilbert spaces:
\beq\label{integral}
L^2(X,\mu)=\int_{Y}^\oplus L^2(X,\mu_y)\,d\nu(y).
\eeq
Given a sub-sigma-algebra $\mathcal G$ of $\mathcal B$,
we let $\mathcal G_y:=\{G\cap \tau^{-1}(y)\colon G\in\mathcal G\}$ for each $y\in Y$.
 Then $\mathcal G_y$ is a  sub-sigma-algebra of the fiber space $( \tau^{-1}(y),\mathcal B_y, \mu_y)$, where $\mathcal B_y=\mathcal B\cap \tau^{-1}(y)$.
 Of course, $L^2(\mathcal G_y,\mu_y)$ is a closed subspace
 of $L^2(X,\mu_y)$.
 If $\mathcal G\supset\mathcal A$, then \eqref{integral} gives the decomposition
 $$
 L^2(\mathcal G,\mu)=\int_Y^\oplus L^2(\mathcal G_y,\mu_y)\,d\nu(y).
 $$
This implies the following well-known statement.
\begin{Prop}\label{2factors}
 Let $\mathcal G$, $\mathcal G'$  be two sub-sigma-algebras
 of $\mathcal B$.
Assume  that $\mathcal G\cap\mathcal G'\supset \mathcal A$. Then  $\mathcal G=\mathcal G'$ if and only if
$\mathcal G_y=\mathcal G_y'$ for $\nu$-a.a. $y\in X/\mathcal A$.
\end{Prop}

A quadruple $(X,\mathcal B,\mu, T)$, where $T\in\text{Aut}(X,\mu)$, is called
{\it a probability preserving dynamical system}.
A {\it factor} of $(X,\mathcal B,\mu, T)$ (or simply a factor of $T$) is an invariant sub-sigma-algebra $\mathcal F$ of $\mathcal B$.
The dynamical system $X/\mathcal F:=(X,\mathcal F, \mu\restriction\mathcal F, T\restriction \mathcal F)$ is also called a factor of $T$.
The corresponding projection $X\to X/\mathcal F$ is called {\it a factor mapping}.
It is equivariant.

By {\it the Kronecker factor} of $(X,\mathcal B,\mu, T)$ we mean the factor generated by all
eigenfunctions of $T$, i.e. non-zero functions $f:X\to\Bbb C$ such that $f\circ T=\lambda f$ for some constant $\lambda\in\Bbb T$.
If the Kronecker factor of $T$ is the entire sigma-algebra then $(X,\mathcal B,\mu, T)$ is said to {\it have a pure point (or discrete) spectrum}.

Given $f\in L^2(X,\mu)$,  {\it the spectral measure} $\sigma_f$ of $f$ is the finite measure on $\Bbb T$ that is defined by the conditions
 $$
\int_\Bbb T z^n\,d\sigma_f(z)=\langle f\circ T^n,f\rangle,\qquad n\in\Bbb Z.
 $$

For a topological system $(X,T)$ and $\nu\in M(X,T)$, let
$\Lambda(T,\nu)\subset\T$ denote the point spectrum of the Koopman
operator $f\mapsto f\circ T$ on $L^2(X,\nu)$.
When the invariant measure is understood, we write $\Lambda(T)$.
We call
\[
 \Lambda(X,T):=\bigcup_{\mu\in M^e(X,T)}\Lambda(T,\mu)
\]
the \emph{measure-theoretic spectrum} of $(X,T)$.
\par


\subsection{Joinings and Markov operators}
We refer to \cite{Gl} for the theory of joinings of dynamical systems.

Let \((X_i,\mathcal B_i,\mu_i,T_i)\), \(i\in I\), be a finite or countable family of probability preserving systems.
A {\it joining} of these systems is a probability measure \(\rho\) on \(\prod_{i\in I}X_i\) that is invariant under \(\prod_{i\in I}T_i\) and whose projection onto \(X_i\) is \(\mu_i\) for every \(i\). We denote the set of joinings by \(J(T_i:i\in I)\).
The subset of ergodic joinings is denoted by \(J^e(T_i:i\in I)\). When all systems are copies of \(T\), we write \(J_k(T)\) and \(J_\infty(T)\) for the finite and countable self-joinings of $T$  respectively. Two systems \((X,\mu,T)\) and \((Y,\nu,S)\) are {\it disjoint}, written \(T\perp S\), if their only joining is \(\mu\otimes\nu\).

Given two dynamical systems $(X,\mathcal B,\mu, T)$ and $(Y,\mathcal C,\nu, S)$ and a
joining \(\rho\in J(T,S)\),
we define   an operator \(\Phi_\rho:L^2(X,\mu)\to L^2(Y,\nu)\) by setting
\[
\langle\Phi_\rho f,g\rangle
=\int_{X\times Y}f(x)\overline{g(y)}\,d\rho(x,y).
\]
This is {\it the Markov operator} associated with \(\rho\).

\subsection{Isomorphisms and factors of non-ergodic automorphisms}\label{s:ergcom}

We first recall the following classical result (see e.g.\ \cite[Theorem~18.1]{Ke}) that will be utilized repeatedly in this paper.
\begin{Th} (Jankov-von Neumann Theorem) \label{th:JvN}
Let $X,Y$ be standard Borel spaces and $f \colon X\to Y$ a Borel map. Then, $f(X)$ is analytic and there exists a measurable selector $s \colon (f(X),\ca(f(X))\to (X,\cb(X))$, $f\circ s=\text{{\rm Id}}_{f(X)}$, where $\ca(f(X))$ denotes the sigma-algebra generated by analytic sets.
\end{Th}

Assume now  that $T\in{\rm Aut}\xbm$,  and let
$\mathcal I(T)={\rm Inv}_\mu$ denote
the sigma-algebra of all measurable subsets fixed by $T$.
Denote also
$$
(\baX,\ov{\cb},\bamu):= (X,\mathcal B,\mu)/\mathcal I(T),
$$
whence $T|_{{\rm Inv}_\mu}=\text{Id}_{\baX}$.
Let
\beq\label{edecomp}
\mu=\int_{\baX}\mu_{\bax}\,d\bamu(\bax)
\eeq
stand for the corresponding disintegration.
It is called the {\em ergodic decomposition} of $\mu$.
It follows from the uniqueness of disintegration that
 the conditional measures $\mu_{\bax}$  are $T$-invariant.
Besides, they are ergodic.
A suggestive picture for the ergodic decomposition appears when we assume additionally that $T$
 is aperiodic (i.e.\ the measure of periodic points equals zero). Then there is a standard nonatomic probability space $\ycn$
and a measurable mapping $\baX\ni \bax\mapsto T_{\bax}\in {\rm Aut}\ycn$
such that:
\begin{enumerate}[(i)]
\item
$\xbm=(\baX,\ov{\cb},\bamu)\ot\ycn$,
\item
$T_{\bax}$ is ergodic for $\bamu$-a.e.\ $\bax\in \baX$, i.e.\
$\baX\ni \bax\mapsto T_{\bax}\in \mathcal{E}\ycn,$
\item
the action $T$  is isomorphic to $T(\bax,y)=(\bax,T_{\bax}\,y)$ on the product space $(\baX\times Y,\bamu\otimes\nu)$.
\end{enumerate}
In other words, $T$ is relatively ergodic over the first coordinate sigma-algebra (i.e.\ the sigma-algebra of invariant sets).
In the general case, the space $\baX$ of ergodic components is partitioned into $\baX=\baX_1\sqcup\baX_2\sqcup\ldots \sqcup \baX_\infty$, with $\baX_k$ being the set of points with (the smallest) period $k$, where the action of $T$ (represented by $T_{\bax}$) on the ergodic components for $\bax\in\baX_k$ are rotations by~1 (mod k) on the finite set $\{0,1,\ldots,k-1\}$ equipped with the equidistribution, and the aperiodic part is represented by $\baX_\infty\times Y$ as above.

Assume that $T'\in {\rm Aut}(X',\mathcal B',\mu')$ is another automorphism, and that
$$
\baX'\ni \bax'\mapsto T'_{\bax'}\in \mathcal{E}\ycn
$$
corresponds to the ergodic decomposition $\mu'=\int_{\baX'}\mu'_{\bax'}\,d\bamu'(\bax')$ of $T'$.

 \begin{Prop}\label{fields} Let $T$ and $T'$ be two automorphisms of  $(X,\mathcal B,\mu)$ and
 $(X',\mathcal B',\mu')$, respectively.
 Then $T$ and $T'$ are isomorphic if and only if there is a measure space isomorphism
 $\phi\colon(\baX,\bamu)\to (\baX',\bamu')$ 
 such that $T_{\bax}$ is isomorphic to $T_{\phi(\bax)}'$ for $\bamu$-a.a. $\bax\in \baX$.
 \end{Prop}
 \begin{proof} If $T$ and $T'$ are isomorphic then there is a measure space isomorphism $R$ of $(X,\mu)\to (X',\mu')$ that intertwines  $T$ with $T'$.
 Of course, $R$ maps  $\mathcal I(T)$ onto  $\mathcal I(T')$.
 To simplify notation,\footnote{Note that two automorphisms are isomorphic iff the aperiodic parts are isomorphic and their $k$-periodic parts so are for all $k\geq1$.}  we assume that $T$ (and hence $T'$) are aperiodic.
 By a standard ergodic theory argument (e.g.\ \cite{EiWa}), it follows that there is an isomorphism  $\phi\colon\baX\ni \bax\mapsto \phi(\bax)\in \baX'$, $\phi_\ast\bamu=\bamu'$, and a measurable mapping
 $\baX\ni \bax\mapsto R_{\bax}\in\text{Aut}(Y,\nu)$ such that
 $$
 R(\bax,y)=(\phi(\bax),R_{\bax}y).
 $$
 Note that $R^{-1}(\bax',y)=(\phi^{-1}\bax',R^{-1}_{\phi^{-1}(\bax')}y)$. Since $R^{-1}T'R=T$, it follows that $R_{\bax}^{-1}T'_{\phi(\bax)}R_{\bax}=T_{\bax}$ at $\bamu$-a.e.\ $\bax$, as desired.

 Conversely, suppose that $T'_{\phi(\bax)}$ and $T_{\bax}$ are isomorphic for $\bamu$-a.e.\ $\bax\in \baX$.
 Consider the subset
 $$
 M:=\{(\bax,Q)\in \baX\times \text{Aut}(Y,\nu) : T'_{\phi(\bax)}Q=QT_{\bax}\}.
 $$
 Passing to a subset of full measure in $\baX$, we can assume without loss of generality that $\baX$ is standard Borel and  $\phi$ is Borel.
Then $M$ is a Borel subset of $\baX\times \text{Aut}(Y,\nu)$.
 Passing to a further subset of full measure if necessarily,
we can deduce from the assumption that the projection of $M$ to the first coordinate is onto.
 Hence, by the Jankov-von Neumann selection theorem (see Theorem~\ref{th:JvN}),
 there is a universally measurable mapping
 $$
 \baX\ni \bax\mapsto D_{\bax}\in \text{Aut}(Y,\nu)
 $$
  such that $(\bax, D_{\bax})\in M$ at all $\bax$.
  It follows that $T'_{\phi(\bax)}D_{\bax}=D_{\bax}T_{\bax}$ at $\bamu$-a.e. $\bax$, so the map $(\bax,y)\mapsto (\phi(\bax),D_{\bax}y)$ yields a desired isomorphism.
 \end{proof}

\begin{Cor}\label{c:jon17}
Assume that $T\in{\rm Aut}(X,\mu)$. Assume moreover that $\bamu$-a.a.\ ergodic components are isomorphic to a certain ergodic automorphism $R$.
Then $T$ is isomorphic to $\text{{\rm Id}}_{\baX}\times R$.
\end{Cor}
 \begin{proof} Assume that $\bamu$-a.a.\ ergodic components $T_{\bax}$ of $T$ are isomorphic to $R$. Then, apply Proposition~\ref{fields} to $T$ and $T':=\text{Id}_{\baX}\times R$.
 \end{proof}

 In the following proposition we describe factors of nonergodic dynamical systems.
 It follows straightforwardly from Proposition~\ref{2factors}.

 \begin{Prop}\label{p:faktory} The only factors of $T$ containing all invariant sets (of $T$) are given by a measurable choice of factors on ergodic components, i.e.\ if $\ce\subset \ov{\mathcal{B}}\ot\mathcal{C}$ is a $T$-invariant sigma-algebra containing $\ov{\mathcal{B}}\otimes \{\emptyset,Y\}$, then there exists a measurable choice\footnote{This means that the mapping $\widebar x\mapsto\Bbb E(\cdot|\mathcal E_{\widebar x})$ is measurable in the weak operator topology.}
\beq\label{can3}\bax\mapsto \mathcal{E}_{\bax}\subset \mathcal{C}\eeq of $T_{\bax}$-invariant sub-sigma-algebras, so that for $\widetilde{A}\in\ov{\mathcal{B}}\ot\mathcal{C}$,
$$\widetilde{A}\in \mathcal{E}\text{ iff } \widetilde{A}_{\bax}\in\mathcal{E}_{\bax}\text{ a.e.}$$
\end{Prop}

We will also need a non-invertible version of the ``if'' part of Proposition~\ref{fields}.

  \begin{Prop}\label{p:faktory?}
  Let $T$ and $T'$ be two  transformations of  $(X,\mathcal B,\mu)$ and
 $(X',\mathcal B',\mu')$, respectively.
Suppose there is a measure-preserving map
\[
\phi\colon(\baX,\bamu)\to(\baX',\bamu')
\]
such that $T_{\phi(\bax)}'$ is isomorphic to a factor of $T_{\bax}$
for $\bamu$-a.a.\ $\bax\in\baX$. Then $T'$ is isomorphic to a factor of $T$.
  \end{Prop}

  \begin{proof}
    Suppose first that $T$ and $T'$ are aperiodic.
  The proof is only a slight modification of the proof of
  Proposition~\ref{fields}.
  Therefore, we will use the notation
  $$
  \baX\ni\bax\mapsto  T_{\bax}\in \text{Aut}(Y,\nu)\quad\text{
  and}\quad
  \baX'\ni\bax'\mapsto T'_{\bax'}\in\text{Aut}(Y,\nu)
  $$
   introduced there.
  Let End$(Y,\nu)$ denote the semigroup of
  $\nu$-preserving transformations of $(Y,\mathcal C,\nu)$.
  Endow it with the weak operator topology.
  Then End$(Y,\nu)$ is a semitopological semigroup.
  Replace  $M$ in the proof Proposition~\ref{fields} with the following subset
 $$
\widetilde M:= \{(\bax,Q)\in \baX\times \text{End}(Y,\nu) : T'_{\phi(\bax)}Q=QT_{\bax}\}
 $$
 and repeat  that proof almost literally to construct the factor mapping of $T$ onto $T'$.

 If $T$ and $T'$ have  periodic parts, there are partitions
 \begin{align*}
 \widebar X&=\left(\bigsqcup_{n=1}^\infty\bigsqcup_{m|n}\widebar X_{n,m}\right)\sqcup\left(\bigsqcup_{n=1}^\infty \widebar X_{\infty,n}\right)\sqcup \widebar X_{\infty,\infty}\quad\text{and}\\
  \widebar X'&=\left(\bigsqcup_{n=1}^\infty \widebar X'_n\right)\sqcup\widebar X'_\infty
 \end{align*}
 of $ \widebar X$ and $ \widebar X'$ respectively such that
 \begin{enumerate}
 \item[---]
 the $T$-ergodic component over every $\widebar x\in \widebar X_{n,m}$ consists of $n$ points,
  \item[---]
   the
 $T$-ergodic component over every $\widebar x\in \widebar X_{\infty,n}\sqcup\widebar X_{\infty,\infty}$ is nonatomic,
   \item[---]
 the $T'$-ergodic component over every $\widebar x'\in \widebar X_{n}'$ consists of $n$ points,
    \item[---]
    the
 $T'$-ergodic component over every $\widebar x\in \widebar  X'
 _\infty$ is nonatomic,
     \item[---] $\phi(\widebar X_{n,m})\subset \widebar X'_m$ for each $m|n$,
        \item[---]
        $\phi(\widebar X_{\infty,n})\subset \widebar X_n'$ for each $n$,
          \item[---]
          $\phi(\widebar X_{\infty,\infty})= \widebar X'_\infty$ and
           \item[---]
           $T'_{\phi(\widebar x)}$ is isomorphic
           to a factor of
           $T_{\widebar x}$ for each $\widebar x\in\widebar X$.
 \end{enumerate}
 On \(\widetilde X_{\infty,\infty}\), apply the aperiodic construction above.
 On \(\widetilde X_{n,m}\), identify the source and target components with the uniform cycles \(\mathbb Z/n\mathbb Z\) and \(\mathbb Z/m\mathbb Z\), respectively, and use the factor map \(j\mapsto j\bmod m\).

For \(\widetilde X_{\infty,n}\), equip the space \(\mathcal F(Y,\mathbb Z/n\mathbb Z)\) of measurable maps modulo equality almost everywhere with the topology of convergence in measure. Consider
\[
\widetilde M_n=
\left\{(\widetilde x,F):
\widetilde x\in\widetilde X_{\infty,n},\
F\circ T_{\widetilde x}=F+1\bmod n
\right\}.
\]
This is a Borel relation, and its sections are nonempty by the assumed existence of the component factor maps. The Jankov–von Neumann theorem supplies a measurable choice of \(F\), modulo the measure on the base. Each selected map sends \(\nu\) to the uniform probability on \(\mathbb Z/n\mathbb Z\), since its pushforward is invariant under addition by \(1\). Combining these component maps over the prescribed base map \(\varphi\) gives the required factor map from \(T\) onto \(T'\).
  \end{proof}


From Proposition~\ref{p:faktory?} we deduce the following.

\begin{Cor}\label{p:random-factor?}
Let $(X,\mu,T)$ be a probability preserving automorphism.
Suppose that $(Y,\nu,R)$ is an ergodic automorphism so that almost every ergodic component  of
$(X,\mu,T)$ (as in \eqref{edecomp}) is a factor of $(Y,\nu,R)$, then  $(X,\mu,T)$ is a factor of $(\baX\times Y,\widebar\mu\otimes\nu,\text{{\rm Id}}\times R)$.
\end{Cor}

\subsection{Factor maps between automorphisms having isomorphic ergodic components}

The following lemma is well known. For the completeness of our argument we provide a short proof of it.
\begin{Lemma}\label{Krieger-non-ergodic}
Let $(X,\mu, T)$ be a probability preserving dynamical system.
Then there is a topological system $(Y,S)$ and a probability measure $\nu$ on $Y$ such that $(X,\mu, T)$ is isomorphic to $(Y,S,\nu)$.
\end{Lemma}
\begin{proof}
Take a Borel one-to-one function $f \colon X\to\Bbb T$.
Define a mapping $\phi \colon X\to\Bbb T^\Bbb Z$ by setting
$$
\phi(x):=(f(T^nx))_{n\in\Bbb Z}.
$$
Let $\nu:=\mu\circ\phi^{-1}$ and let $S$ be the two-sided shift on $\Bbb T^\Bbb Z$.
Then $\phi$ is an isomorphism of $(X,\mu, T)$ onto $(\Bbb T^\Bbb Z,\nu, S)$.
\end{proof}


\begin{Prop}\label{p:claimR} Let $(X,\mu)$ and $(Y,\nu)$ be standard probability spaces and let $\pi\colon Y\to X$ be a measurable mapping such that $\mu=\nu\circ\pi^{-1}$.
Then there is a measurable mapping $\phi\colon X\times[0,1]\to Y$
such that $(\mu\otimes\textcolor{black}{\Leb})\circ\phi^{-1}=\nu$
and $\pi\circ\phi=\tau$, where $\tau\colon X\times[0,1]\to X$ is the first margin mapping.\end{Prop}
\begin{proof}
Let $\nu=\int_{X}\nu_xd\mu(x)$ be the disintegration of $\nu$ with respect to $\mu$ along $\pi$.
Since the spaces are standard, there exist measurable sets \(X_1\supseteq X_2\supseteq\cdots\) and measurable maps \(y_n:X_n\to Y\) such that, for almost every \(x\), the distinct points
\[
\{y_n(x):n\geq1,\ x\in X_n\}
\]
enumerate all atoms of \(\nu_x\).
Set
\[
m_n(x):=
\begin{cases}
\nu_x(\{y_n(x)\}),&x\in X_n,\\
0,&x\notin X_n.
\end{cases}
\]
Without loss of generality we may assume that
$m_1(x)\ge m_2(x)\ge\cdots$.
Of course,
$$
\sum_{n}m_n(x)=:d(x)\le 1.
$$
Then
there exist
a probability measure $\widetilde\mu$ on $X\times[0,1]$ and  an isomorphism $\theta$ of  $(Y,\nu)$ onto $(X\times[0,1], \widetilde\mu)$ 
such that 
\begin{itemize}
\item
$\widetilde\mu=\int_X\delta_x\otimes\mu_xd\mu(x)$,
\item
where $\mu_x:=\sum_{n=1}^\infty m_n(x)\delta_{m_1(x)+\cdots+m_n(x)}+\textcolor{black}{\Leb\restriction_{[d(x),1]}}$, and
\item
$\tau\circ\theta=\pi$.
\end{itemize}
Given $x\in X$, we put
$$
s_0(x):=0,\qquad s_k(x):=\sum_{n=1}^{k}m_n(x).
$$
We now define a mapping $\varphi_x \colon [0,1]\to[0,1]$ by setting
$$
\varphi_x(t)=
\begin{cases}
s_k(x),&s_{k-1}(x)\leq t<s_k(x),\\
t,&d(x)\leq t\leq1.
\end{cases}
$$
A straightforward verification shows that $\mu_x=\textcolor{black}{\Leb}\circ \varphi_x^{-1}$ for a.e. $x\in X$.
We now define  a mapping
$\varphi \colon X\times[0,1]\to X\times[0,1]$  by setting
$$
\varphi(x,t):=(x,\varphi_x(t)).
$$
Then $\varphi$ is a measure preserving mapping of the space $(X\times[0,1], \mu\otimes\textcolor{black}{\Leb})$ onto
$(X\times[0,1],\widetilde\mu)$.
It remains to put
$\phi:=\theta^{-1}\varphi$.
\end{proof}

Let $(X,\mu, T)$ and $(Y,\nu, S)$ be two dynamical systems.
Denote by $(\widebar X,\widebar\mu)$  and $(\widebar Y,\widebar \nu)$ the spaces of ergodic components of
 $(X,\mu, T)$ and $(Y,\nu, S)$ respectively.
 Let $\mu=\int_{\widebar X}\mu_{\widebar x}\,d\widebar\mu(\widebar x)$
 and
 $\nu=\int_{\widebar Y}\nu_{\widebar y}\,d\widebar\nu(\widebar x)$
 stand for the corresponding disintegrations.
 If $\psi \colon Y\to X$ is a factor mapping
 then $\psi$ induces a measurable map $\widebar\psi \colon (\widebar Y,\widebar \nu)\to(\widebar X,\widebar\mu)$ and
 a measurable field $\widebar Y\ni
 \widebar y\mapsto\psi_{\widebar y}$ of factor mapping $\psi_{\widebar y} \colon
 (Y,\nu_{\widebar y}, S)\to (X,\mu_{\widebar\psi(\widebar y)},T)$.


\begin{Prop}\label{p:Claim}
Let $(X,\mu, T)$ and $(Y,\nu, S)$
be two dynamical systems and let
$(\widebar X,\widebar\mu)$  and $(\widebar Y,\widebar \nu)$
stand for the spaces of their ergodic components.
Let $\widebar\psi \colon (\widebar Y,\widebar \nu)\to(\widebar X,\widebar\mu)$
be a measure preserving mapping
and
let
$$
\psi_{\widebar y} \colon
 (Y,\nu_{\widebar y}, S)\to (X,\mu_{\widebar\psi(\widebar y)},T)
 $$
 be a measurable field of isomorphisms.
 Then, there exists a measure preserving  mapping
 $\theta\colon(X\times[0,1],\mu\otimes\textcolor{black}{\Leb})\to(Y,\nu)$
 such that $\theta\circ (T\times I)=S\circ\theta$.
\end{Prop}
\begin{proof}
By Proposition~\ref{p:claimR}, there is a measurable mapping
 $$
 \phi\colon (\widebar X\times[0,1], \widebar\mu\otimes\textcolor{black}{\Leb})\to(\widebar Y,\widebar \nu)
 $$
  such that
 $\widebar\psi\circ\phi=\tau$, where $\tau\colon\widebar X\times[0,1]\to \widebar X$ is the first margin projection.
 We now set
 $$
 \theta(x,t):={\psi_{ \phi(\widebar x,t)}}^{-1}(x).
 $$
 for all $(x,t)\in X\times[0,1]$.
 Then
 $\theta(Tx,t)={\psi_{\phi(\widebar x,t)}}^{-1}(Tx)=S{\psi_{\phi(\widebar x,t)}}^{-1}(x)=
 S\theta(x,t)$.
 Let $\widebar y=\phi(\widebar x,t)$.
 Then $\widebar\psi\circ\phi(\widebar x,t)=\psi(\widebar y)$.
 Hence, $\widebar x=\widebar\psi(\widebar y)$.
 Therefore, the mapping $\psi_{\widebar y}^{-1}$ is an isomorphism of
$(X,\mu_{\widebar\psi(\widebar y)})$ onto  $(Y,\nu_{\widebar y})$.
The two spaces are fibers in $X$ and $Y$ over
$\widebar\psi(\widebar y)$ and $\widebar y$ respectively.
On the other hand,
$\widebar\mu=\widebar\nu\circ\widebar\psi^{-1}$
and  
\[
\begin{aligned}
(\mu\otimes\textcolor{black}{\Leb})(\theta^{-1}B)
&=\int_{\bar X}\int_0^1
\nu_{\varphi(\bar x,t)}(B)\,dt\,d\bar\mu(\bar x)\\
&=\int_{\bar Y}\nu_{\bar y}(B)\,d\bar\nu(\bar y)
=\nu(B).
\end{aligned}
\]
In other words,  $(\mu\otimes\textcolor{black}{\Leb})\circ \theta^{-1}=\nu$.
\end{proof}

We would like to draw attention of the reader to  the difference between Proposition~\ref{p:Claim} and Proposition~\ref{p:faktory?}: the  factor mappings defined there ``act in the opposite directions''.

\section{General obstructions}

\subsection{Lemma on the graph measures in  product spaces}
Let us recall that if $R_i$ is an automorphism of $(Z_i,\cd_i,\kappa_i)$, $i=1,2$, and if $J \colon Z_1\to Z_2$ establishes an isomorphism of $R_1$ and $R_2$, then the formula
\begin{equation}\label{eq:gr-j}
\Delta_J(D_1\times D_2):=\kappa_1(D_1\cap J^{-1}(D_2)),
\end{equation}
$D_i\in\cd_i$,
extends to a joining $\Delta_J\in J(R_1,R_2)$ called a {\em graph joining}. According to \cite{Le-Me} a joining $\rho\in J(R_1,R_2)$ is a graph joining if and only if it identifies the marginal sigma-algebras or, equivalently,
$$
L^2(Z_1,\kappa_1)\ot \raz_{Z_2}=\raz_{Z_1}\ot L^2(Z_2,\kappa_2)
$$
as   closed subspaces of $L^2(Z_1\times Z_2,\rho)$.

\begin{Lemma}\label{l:sm1} Let $(X,T)$, $(Y,S)$ be two topological systems. Then the set
\begin{multline*}
M^{\rm graph}(X\times Y,T\times S):=\big\{\rho\in M(X\times Y,T\times S)\colon \rho\text{ is a graph-joining}\\
\text{ of } (\pi_X)_\ast(\rho)\text{ and }(\pi_Y)_\ast(\rho)\big\}
\end{multline*}
is a Borel subset of $M(X\times Y,T\times S)$.
\end{Lemma}
\begin{proof}
Let $\{f_i\}_{i\geq1}$, $\{g_j\}_{j\geq1}$ be dense subsets in $C(X)$ and $C(Y)$, respectively. Given $\vep>0$, $i,j\geq1$, set
$$A_{i,j,\vep}:=\{\rho\in M(X\times Y,T\times S)\colon \|f_i\ot\raz_Y-\raz_X\ot g_j\|_{L^2(\rho)}<\vep\}.$$
Note that $A_{i,j,\vep}$ is an open set in the $*$-weak topology on $M(X\times Y,T\times S)$.\footnote{If the integral $\int_{X\times Y}|f_i\ot\raz_Y-\raz_X\ot g_j|^2\,d\rho$ is small then $\int_{X\times Y}|f_i\ot\raz_Y-\raz_X\ot g_j|^2\,d\rho'$ remains small if $\rho'$ is $*$-weakly close to $\rho$.}
Consider the set
$$
D:=\bigcap_{\Q\ni \vep>0}\bigcap_{i\geq 1}\bigcup_{j\geq1}A_{i,j,\vep}
\cap\bigcap_{\Q\ni \vep>0}\bigcap_{j\geq 1}\bigcup_{i\geq1}A_{i,j,\vep}.
$$
If we fix $i\geq1$ and $\rho\in D$ then for each $\vep>0$ the function $f_i\ot\raz_Y$ is $\vep$-close (in $L^2(\rho)$) to a certain function $\raz_X\ot g_j$, so letting $\vep\to0$, the function $f_i\ot\raz_Y$ is $\rho$-a.e.\ equal to a function of the form $\raz_X\ot g$, with $g\in L^2((\pi_Y)_\ast(\rho))$. The result now follows
since
$$
M^{\rm graph}(X\times Y,T\times S)=D.
$$
\end{proof}

\subsection{Proof of Theorem \ref{intro:obstructions}(i)}

Let a topological system $(X,T)$ be a universal model of $\cf$.
Then
\beq\label{model1}
(X,\mu,T)\in\cf \text{ for each }\mu\in M(X,T)\eeq
and for each $R\in{\rm Aut}\zdk$, $R\in\cf$,  there is $\mu\in M(X,T)$ such that
\beq\label{model2}
(X,\mu,T)\text{ and }(Z,\kappa,R)\text{ are isomorphic}.\eeq

We have to prove that
$\cf=\cf_{\text{{\rm ec}}}$.
Let $R\in {\rm Aut}\zdk$ belong to $\cf_{\rm ec}$.
By Lemma~\ref{Krieger-non-ergodic}, we may assume that $(Z,R)$ is a topological system.
We denote by $(\widebar Z,\widebar \kappa)$ the space of ergodic components of $R$ and by $\kappa=\int_{\widebar Z}\kappa_{\widebar z}d\widebar\kappa(\widebar z)$
the ergodic decomposition of $\kappa$.
Then there exists  a Borel subset $\widebar Z_0\subset\widebar Z$ with
$\widebar \kappa(\widebar Z_0)=1$ such that
$(Z,\kappa_{\widebar z}, R)\in\cf$ for all $\widebar z\in\widebar Z_0$.
Hence, thanks to~(\ref{model2}),
there is a measure $\mu_{\widebar z}\in M^e(X,T)$ such that
$(X,\mu_{\widebar z},T)$ is isomorphic to $(Z,\kappa_{\widebar z},R)$
for each $\widebar z\in\widebar Z_0$.
It follows that
$$
(\pi_Z)_*(M^{\rm graph}(X\times Z,T\times R))\supset
\{\kappa_{\widebar z}\colon \widebar z\in\widebar Z_0\}.
$$
Since the mapping
$$
(\pi_Z)_*\colon M^{\rm graph}(X\times Z,T\times R)\to M(Z,R)
$$
 is continuous,
it follows from the Jankov-von Neumann theorem (see Theorem~\ref{th:JvN})
that there is an analytic mapping
$$
\tau \colon \{\kappa_{\widebar z}\colon \widebar z\in\widebar Z_0\}\to M^{\rm graph}(X\times Z,T\times R)
$$
 such that $(\pi_Z)_*\circ\tau=\text{Id}$.
Of course, the three dynamical systems:
$(Z,\kappa_{\widebar z},R)$, $(X\times Z,\tau(\kappa_{\widebar z}), T\times R)$ and $(X,(\pi_X)_*(\tau(\kappa_{\widebar z})), T)$ are pairwise isomorphic.
The three of them are ergodic.
Let
$$
\mu:=\int_{\widebar Z}(\pi_X)_*(\tau(\kappa_{\widebar z}))\,d\widebar\kappa(\widebar z).
$$
Then $\mu\in M(X,T)$.
Consider two dynamical systems: $(X,\mu, T)$ and $(Z,\kappa, R)$ and apply Proposition~\ref{p:Claim} to them.
By that proposition, $ (Z,\kappa, R)$ is a factor of the dynamical system $(X\times[0,1],\mu\otimes\textcolor{black}{\Leb}, T\times\rm{Id})$.
It follows that $R\in \mathcal F$.
Thus, $\cf_{\rm ec}\subset\cf$.

To prove the converse inclusion, take $R\in \cf$.
Then there exists $\mu\in M(X,T)$ such that $(X,\mu,T)$ is isomorphic to $R$.
Consider the ergodic decomposition
 $\mu=\int_{M^e(X,T)}\xi\,d\PP(\xi)$.
 By (\ref{model1}),  $(X,\xi,T)\in\cf$ for each $\xi\in M^e(X,T)$.
 Thus,   all the ergodic components of $R$ are in $\cf$.
 Hence,  $R\in\cf_{\rm ec}$.
 \qed

\begin{Cor} 
There is no universal model for the class ${\rm{\bf{DISP}}}$.
\end{Cor}

\subsection{Representation of the non-atomic measures by automorphisms of \texorpdfstring{$([0,1],\textcolor{black}{\Leb})$}{([0,1], Leb)}}
Let $Z$ be  an uncountable compact Polish space and let
 $Q\colon Z\to Z$  be a homeomorphism.
Let $M(Z,Q)_*$ be the subset of $M(Z,Q)$ consisting of all
nonatomic measures.
Then  $M(Z,Q)_*$ is a $G_\delta$-subset of $M(Z,Q)$.
Hence, it is Polish in the induced topology.

\begin{Lemma}\label{Bor} For each $\lambda\in M(Z,Q)_*$, there is Borel bijection $\varphi_\lambda\colon [0,1]\to Z$ (mod $\lambda$) such that $\lambda\circ\varphi_\lambda=\textcolor{black}{\Leb}$
and the mapping
$$
\boldsymbol a_Z\colon M(Z,Q)_*\ni\lambda\mapsto \boldsymbol a_ Z(\lambda):=\varphi_\lambda^{-1} Q\varphi_\lambda\in \text{\rm Aut}([0,1],\textcolor{black}{\Leb})
$$
is Borel.
\end{Lemma}

\begin{proof} Without loss of generality we may assume that
$Z=[0,1]$.\footnote{This means that there is  a Borel isomorphism of $Z$ onto $[0,1]$.
Then
 $Q$ (or rather the corresponding copy of $Q$) is no longer a homeomorphism of $[0,1]$.
 However, this copy is a Borel isomorphism
of $[0,1]$.
Moreover, passing from $Z$ to $[0,1]$ transfers  $M_*(Z,Q)$ bijectively
onto the set of Borel non-atomic  probability measures on $[0,1]$ that are invariant under the corresponding (to $Q$) transformation of $[0,1]$.
This mapping is  Borel if we endow the latter set with the usual Borel structure which does not depend on the choice of compact topology generating it.}
Take a probability $\lambda\in M(Z,Q)_*$.
Since $\lambda$ is nonatomic,
the $\lambda$-distribution mapping
$$
\psi_\lambda\colon [0,1]\ni u\mapsto\psi_\lambda(u):=\lambda([0,u])\in [0,1]
$$
is continuous, non-decreasing, $\psi_\lambda(0)=0$
and $\psi_\lambda(1)=1$.
Hence, the pseudo-inverse  to $\psi_\lambda$ mapping
$$
[0,1]\ni t\mapsto\varphi_\lambda(t):=\min\{u\colon \psi_\lambda(u)\ge t\}
$$
is well defined and Borel.
It is well known that
$\psi_\lambda$ is an isomorphism (mod 0) of   $([0,1],\lambda)$ onto $([0,1], \textcolor{black}{\Leb})$.
Moreover, $\varphi_\lambda=\psi_\lambda^{-1}$ mod 0.
Then, of course, $\varphi_\lambda^{-1} Q\varphi_\lambda\in \text{\rm Aut}([0,1],\textcolor{black}{\Leb})$ for each $\lambda\in M(Z,Q)_*$.
It remains to show that for all Borel subsets $A,B\subset[0,1]$, the mapping
\beq\label{rural}
M(Z,Q)_*\ni\lambda\mapsto\textcolor{black}{\Leb}( \varphi_\lambda^{-1} Q^{-1}\varphi_\lambda A\cap B)
\eeq
is Borel.
We note that
 the mappings
\begin{align*}
M(Z,Q)_*\times [0,1]\ni(\lambda, t)\mapsto \psi_\lambda(t)\in[0,1]\\
M(Z,Q)_*\times [0,1]\ni(\lambda, t)\mapsto \varphi_\lambda(t)\in[0,1]\\
\end{align*}
are Borel.
So is the composition $(\lambda,t)\mapsto\psi_\lambda Q\varphi_\lambda(t)$.
As
\begin{align*}
\textcolor{black}{\Leb}( \varphi_\lambda^{-1} Q^{-1}\varphi_\lambda A\cap B)
&=
\int_0^1 1_A(\varphi_\lambda^{-1} Q\varphi_\lambda( t))1_B(t)\,dt\\
&=
\int_0^1 1_A(\psi_\lambda Q\varphi_\lambda( t))1_B(t)\,dt,
\end{align*}
it follows that the mapping (\ref{rural}) is Borel, as desired.
\end{proof}

\subsection{Proof of Theorem \ref{intro:obstructions}(ii)}

Suppose  that $\mathcal F$ has a universal model $(X,T)$.
In view of Lemma~\ref{Bor}, there is
a Borel mapping
$$
\boldsymbol a:M(X,T)_*\to \text{Aut}([0,1],\textcolor{black}{\Leb})
$$
such that  $(X,\nu,T)$ is isomorphic to $([0,1],\textcolor{black}{\Leb}, a(\nu))$ for each $\nu\in M(X,T)_*$.
It follows that $\boldsymbol a(M(X,T)_*)$ is an analytic subset of  $\text{Aut}([0,1],\textcolor{black}{\Leb})$.
Then, the set
$$
A:=\{RSR^{-1}\colon R\in\text{Aut}([0,1],\textcolor{black}{\Leb}), \,S\in  \boldsymbol a(M(X,T)_*)\}
$$
is the set of all  automorphisms of $([0,1],\textcolor{black}{\Leb})$ that belong to $\mathcal F$.
Since $\boldsymbol a(M(X,T)_*)$ is analytic,
$A$ is also  analytic.
Thus, we have proved that
 the set
$$
\{S\in \text{Aut}([0,1],\textcolor{black}{\Leb})\colon S \text{ is  isomorphic to some element of $\mathcal F$}\}
$$
is analytic, as desired.
\qed


\begin{Cor}\label{c:DISTno}
The characteristic class {\bf DIST}  of distal systems does not have any universal model.\end{Cor}
\begin{proof} We recall that by \cite{Bo-Fo}, the set of  distal automorphisms of $([0,1],\textcolor{black}{\Leb})$
is complete coanalytic, hence, it is not analytic.
It suffices now to apply Theorem~\ref{intro:obstructions}(ii).
\end{proof}

\begin{Cor}\label{c:nonLeb}
\textcolor{black}{Let $\Lambda\leq\T$ be non-analytic.}
Then ${\rm {\bf DISP}}(\Lambda)_{\mathrm{ec}}$ has no universal model.
\end{Cor}

\begin{proof}
{\color{black}
For $z\in\T$, let $R_z(w)=zw$. The map
\[
R\colon\T\ni z\longmapsto R_z\in\operatorname{Aut}(\T,\la_{\T})
\]
is continuous.}
Let
\[
D_\Lambda=
\{S\in\operatorname{Aut}(\mathbb T,\textcolor{black}{\la_{\T}}):
S\in{\rm {\bf DISP}}(\Lambda)_{\mathrm{ec}}\}.
\]
We claim that $R^{-1}(D_\Lambda)=\Lambda$.
Indeed,
\[
R_z\in{\rm {\bf DISP}}(\Lambda)_{\mathrm{ec}}
\quad\iff\quad
\langle z\rangle\subseteq\Lambda
\quad\Longleftrightarrow\quad
z\in\Lambda.
\]
Suppose now that ${\rm {\bf DISP}}(\Lambda)_{\mathrm{ec}}$ has a universal model.
By Theorem~\ref{intro:obstructions}(ii), \(D_\Lambda\) is analytic.
Since $R$ is continuous, \(\Lambda=R^{-1}(D_\Lambda)\) is also analytic, a contradiction.
\end{proof}

\subsection{Proof of Theorem \ref{intro:obstructions}(iii)}

\begin{Lemma}[Sigma-compactness of the measure-theoretic spectrum]
\label{lem:A1-sigma-spectrum}
For every topological system $(X,T)$,
\[
 \Lambda(X,T)=\bigcup_{\nu\in M^e(X,T)}\Lambda(T,\nu)
 =\bigcup_{\nu\in M(X,T)}\Lambda(T,\nu),
\]
and this set is sigma-compact.
\end{Lemma}
\begin{proof}
For $f\in L^2(X,\nu)$, let $\sigma_{f,\nu}$ be its spectral
measure for unitary operator $U_\nu f=f\circ T$, so its  Fourier coefficients are \textcolor{black}{given }by
\[
 \widehat{\sigma}_{f,\nu}(n)
 =\int_X(f\circ T^n)\overline f\,d\nu,
 \qquad n\in\Z.
\]
Fix $f\in C(X)$. The map $\nu\mapsto\sigma_{f,\nu}$
is weak-star continuous. Indeed, its Fourier coefficients
depend continuously on $\nu$, and its total mass is bounded
by $\|f\|_{C(X)}^2$. Uniform approximation by trigonometric
polynomials therefore gives weak-star continuity.
Moreover, the function
\[
 \Phi_f(\nu,z):=\sigma_{f,\nu}(\{z\}),
 \qquad (\nu,z)\in M(X,T)\times\T,
\]
is upper semicontinuous. Indeed, suppose that
$(\nu_j,z_j)\to(\nu,z)$. For every $r>0$, eventually
$z_j\in\overline B(z,r)$, so the Portmanteau Theorem gives
\[
 \begin{aligned}
 \limsup_{j\to\infty}\sigma_{f,\nu_j}(\{z_j\})
 &\leq
 \limsup_{j\to\infty}\sigma_{f,\nu_j}(\overline B(z,r))\\
 &\leq \sigma_{f,\nu}(\overline B(z,r)).
 \end{aligned}
\]
Letting $r\downarrow0$ proves the claim.

Choose a countable dense subset $\{f_i\}_{i\geq1}$ of $C(X)$
(in the supremum norm) and put
\[
 K_i:=\bigl\{(\nu,z)\in M(X,T)\times\T:
             \sigma_{f_i,\nu}(\{z\})\geq\tfrac14\bigr\},
 \qquad P_i:=\pi_\T(K_i).
\]
Since $\Phi_f$ is upper semicontinuous, each $K_i$ is closed in the compact space $M(X,T)\times\T$.
Thus both $K_i$ and $P_i$ are compact.
We claim that
\[
 \bigcup_{\nu\in M(X,T)}\Lambda(T,\nu)
 =\bigcup_{i\geq1}P_i.
\]
Take $z\in\Lambda(T,\nu)$ and choose a unit eigenfunction
$g\in L^2(X,\nu)$ with $U_\nu g=zg$.
Since $C(X)$ is dense in $L^2(X,\nu)$ and $\{f_i\}$ is dense
in $C(X)$, there is $i$ such that $\|f_i-g\|_2<1/2$.
Let $Q_z$ be the orthogonal projection onto the
$z$-eigenspace of $U_\nu$. Since $Q_zg=g$ and $\|g\|_{L^2(\nu)}=1$, we obtain
\[
 \sigma_{f_i,\nu}(\{z\})= \sigma_{Q_zf_i,\nu}(\{z\})= \sigma_{Q_zf_i,\nu}(\T)
 =\|Q_zf_i\|_2^2
 \geq \bigl(1-\|f_i-g\|_2\bigr)^2
 >\tfrac14.
\]
Hence $(\nu,z)\in K_i$ and $z\in P_i$.
Conversely, if $(\nu,z)\in K_i$, then
$\sigma_{f_i,\nu}(\{z\})>0$, so the $z$-eigenspace
of $U_\nu$ is nonzero. This proves the claimed equality.

We will show now that every $z\in P_i$ belongs to $\Lambda(X,T)$.
Choose $\nu\in M(X,T)$ such that
$\sigma_{f_i,\nu}(\{z\})\geq1/4$, and write
\[
 \nu=\int_{M^e(X,T)}\mu\,dP_\nu(\mu)
\]
for its ergodic decomposition. Comparing Fourier coefficients, yields
\[
 \sigma_{f_i,\nu}
 =\int_{M^e(X,T)}\sigma_{f_i,\mu}\,dP_\nu(\mu).
\]
The map $\mu\mapsto\sigma_{f_i,\mu}(\{z\})$ is Borel,
since $\Phi_{f_i}$ is upper semicontinuous. Hence,
\[
 \tfrac14
 \leq \sigma_{f_i,\nu}(\{z\})
 =\int_{M^e(X,T)}
       \sigma_{f_i,\mu}(\{z\})\,dP_\nu(\mu).
\]
Consequently $\sigma_{f_i,\mu}(\{z\})>0$ for some
$\mu\in M^e(X,T)$. Thus
$z\in\Lambda(T,\mu)\subseteq\Lambda(X,T)$.

\smallskip
This gives
\[
 \Lambda(X,T)
 =\bigcup_{\nu\in M(X,T)}\Lambda(T,\nu)
 =\bigcup_{i\geq1}P_i,
\]
and since each $P_i$ is compact, $\Lambda(X,T)$ is sigma-compact.
\end{proof}

\begin{Remark}\label{re:also}
The proof also shows that the eigenvalue relation
\[
 \mathcal R(X,T)
 :=\{(\nu,z)\in M(X,T)\times\T:
                 z\in\Lambda(T,\nu)\}
\]
is sigma-compact in $M(X,T)\times\T$.
Indeed, it is the union of the compact sets $K_i$
constructed above.
\end{Remark}
\par

The measure-theoretic spectrum $\Lambda(X,T)$ is also considered in
\cite[Section~4, Lemma~4.2]{Aa-Da-Ku-Le2}, where the eigenvalue relation
over ergodic measures is shown to be Borel.
Lemma~\ref{lem:A1-sigma-spectrum} gives a sigma-compact extension of
that relation to all invariant measures and shows that its projection
$\Lambda(X,T)$ is sigma-compact.
\par

\begin{proof}[Proof of Theorem~\ref{intro:obstructions}(iii)]
Let $(X,T)$ be a universal model of $\mathcal F$.  Universality gives both directions of the correspondence, up to
measure-theoretic isomorphism, between members of $\mathcal F$ and
$(X,\nu,T)$, $\nu\in M(X,T)$.  Thus
\[
 \bigcup_{R\in\mathcal F}\Lambda(R)=\bigcup_{\nu\in M(X,T)}\Lambda(T,\nu)=\Lambda(X,T),
\]
which is sigma-compact by Lemma~\ref{lem:A1-sigma-spectrum}.
It is a subgroup: $1$ is always an eigenvalue, complex conjugation
gives inverses, and if $z_1,z_2$ occur for systems in $\mathcal F$, then
$z_1z_2$ occurs in their Cartesian product system.
\end{proof}
\par

\section{\texorpdfstring{Universal model for ${\bf DISP}_{\text{ec}}$}{Universal model for DISP-ec}}

\subsection{Algebraic preparations} \label{s:model}
Assume that $G$ is a compact abelian Polish group\textcolor{black}{, written multiplicatively,} with Haar measure $\la_G$. We consider the space $M(G)$ of all Borel probability measures on $G$ endowed with the weak$^\ast$-topology. Given $g\in G$, set $K(g):=\textcolor{black}{\overline{\{g^n\colon n\in\Z\}}}$. Then the map
\begin{equation}\label{eq:canonical}
G\ni g\mapsto  \la_{K(g)}\in M(G)
\end{equation}
 is measurable.
Indeed, for each character $\chi\in \widehat{G}$, the map $J_\chi\colon g\mapsto \int \chi\,d\la_{K(g)}$ is measurable as it takes only two values $0,1$ and
$$
\{g\in G\colon J_\chi(g)=1\}=\{g\in G\colon \chi(g)=1\}.
$$
 We consider (\ref{eq:canonical}) as a {\em canonical system of ergodic conditional measures on the fibers}.
We let $\ov{G}:=G\times G\times G$ and define $A \colon \ov{G}\to \ov{G}$
by setting
$$
A(g_1,g_2,g_3):=(g_1,g_2,\textcolor{black}{g_1g_3})$$
for all $(g_1,g_2,g_3)\in\ov{G}$. Then $A$ is a continuous group automorphism of $\ov{G}$. Now, given $\eta\in M(G\times G)$, we can define a probability $\widetilde{\eta}\in M(\ov{G})$ by setting
\beq\label{wzorm}\widetilde{\eta}=\int_{G\times G}\delta_{(g_1,g_2)}\otimes \la_{K(g_1)}\,d\eta(g_1,g_2).\eeq
Note that $\widetilde{\eta}$ is $A$-invariant because translation
by $g_1$ preserves Haar measure on $K(g_1)$.
The powers of $g_1$ are dense in $K(g_1)$, so this rotation is
ergodic and \eqref{wzorm} is the ergodic decomposition of
$\widetilde{\eta}$.
Moreover, $\mathcal{I}(A)=\mathcal{B}_{G\times G}\ot\mathcal{N}_{G}$ since the fiber over $(g_1,g_2)$ is $K({g_1})$ with the corresponding Haar measure which in turn is ergodic for the rotation by $g_1$.
As usual, $\mathcal I(A)$ stands for the sigma-algebra of $A$-invariant subsets,
$\mathcal B_{G}$ for the entire Borel sigma-algebra on $G$, and $\mathcal N_G$ for the trivial sigma-algebra on $G$.
Note that if we set $F:=\chi_1\ot\chi_2\ot\chi_3$ then
\beq\label{ee1}
F\circ A (g_1,g_2,g_3)=\chi_3(g_1)F(g_1,g_2,g_3).\eeq
It follows that for each $n\in\Z$,
\beq\label{wzors}
\widehat{\sigma}_{F,A,\widetilde{\eta}}(n)=
\Big((\chi_3)_\ast(\eta|_G)\Big)\widehat{}(n),
\eeq
that is, the spectral measure of $F$ (for $(A,\widetilde{\eta})$) is the $\chi_3$ image of the projection of $\eta$ to the first coordinate.

A particular case arises, when we consider $G=\T^{\N}$.
If we write $y\in G$ as a sequence $(y_n)_{n\in\Bbb N}$ with $y_n\in\Bbb T$
for each $n$, then
$K_y$ is the dual group to the countable discrete Abelian group generated by set $\{y_n\colon n\in\Bbb N\}\subset\Bbb T$.

 Given $n\in\Bbb N$ and $m\in\Bbb Z$,
 we define a function $f_{n,m} \colon (\Bbb T^\Bbb N)^3\to\Bbb T$ by setting
 $f_{n,m}(y,v,z):=z_n^m$ for all $y=(y_n)_{n=1}^\infty$, $v=(v_n)_{n=1}^\infty$, $z=(z_n)_{n=1}^\infty\in \Bbb T^\Bbb N$.
 Then $f_{n,m}\in\widehat{(\T^{\N})^3}$, and \eqref{ee1} reads as
 $$
 f_{n,m}(A(y,v,z))=y_n^mf_{n,m}(y,v,z).
 $$

 \textcolor{black}{For $h\in G$, write $R_h(g)=hg$ for the translation by $h$.}
 We will also need the following.

 \begin{Lemma}\label{l:sama1}
 Assume that $G$ is a compact abelian group  and $H\subset G$ is its closed subgroup. Let $\kappa\in M(G/H)$. Then there exists a unique $\widetilde{\kappa}\in M(G)$ satisfying:
 \begin{enumerate}[(i)]
\item $\widetilde{\kappa}$ is invariant under  rotations $R$ by the elements from $H$: $\widetilde{\kappa}\circ R_h^{-1}=\widetilde{\kappa}$ for each $h\in H$ and
\item
  $\pi_\ast(\widetilde{\kappa})=\kappa$, where $\pi \colon G\to G/H$ is the canonical quotient map.
 \end{enumerate}
 \end{Lemma}
 \begin{proof} Let $s \colon G/H\to G$ be a Borel selector of $\pi$ and set
 \begin{equation}\label{eq:*}
 \widetilde{\kappa}:=\int_{G/H}\la_H\circ R_{s(gH)}^{-1}\,d\kappa(gH).
 \end{equation}
 Note that since $gH=s(gH)H$,
 the measure $\la_H\circ R_{s(gH)}^{-1}$ is supported on the coset $gH$ which
 is $\pi^{-1}(gH)$.
 Moreover,
 $$
 \pi_*(\widetilde\kappa)=\int_{G/H}\pi_*(\la_H\circ R_{s(gH)}^{-1})\,d\kappa(gH)
= \int_{G/H}\delta_{gH}\,d\kappa(gH)=\kappa.
 $$
 This means that (\ref{eq:*}) is the disintegration of $ \widetilde{\kappa}$ over $\kappa$
 along $\pi$.
 In particular,~(ii) holds.
 We also observe that
 $\la_H\circ R_{s(gH)}^{-1}\circ R_h^{-1}=\la_H\circ R_{s(gH)}^{-1}$
 for each $h\in H$ which reads as  (i).

On the other hand, let a measure $\xi\in M(G)$ satisfy (i) and (ii), i.e.
$\xi\circ R_h^{-1}=\xi$ for each $h\in H$ and
$\pi_*(\xi)=\kappa$.
Using (ii), we disintegrate
 $\xi$ over $\kappa$ along $\pi$:
 \begin{equation}\label{eq:decor}
\xi=\int_{G/H}{\xi}_{gH}\,d\kappa(gH).
\end{equation}
Then ${\xi}_{gH}$ is a probability measure supported on  $\pi^{-1}(gH)=gH\subset G$ for every point $gH\in G/H$.
Using (i),
we obtain that
\begin{equation}\label{eq:**}
 \xi=\xi\circ R_h^{-1}=\int_{G/H}\xi_{gH}\circ R_h^{-1}\,d\kappa(gH)\end{equation}
 for each $h\in H$.
 However, since $\xi_{gH}$ is supported on $gH$, it follows that
 the measure $\xi_{gH}\circ R_h^{-1}$ is also
 supported on  $gH$.
 This means that (\ref{eq:**}) is also a disintegration of $\xi$ over $\kappa$ along $\pi$.
 By the uniqueness of the disintegrations, we deduce from (\ref{eq:decor}) and $(\ref{eq:**})$ that
 $\xi_{gH}\circ R_h^{-1}=\xi_{gH}$  at $\kappa$-a.e. $gH$ for every $h\in H$.
 Hence, $\xi_{gH}=\lambda_H\circ R_g^{-1}$ for $\kappa$-a.e. $gH$
 by the uniqueness of Haar measure on $H$.
 Thus, we obtain that   $\xi=\widetilde\kappa$.
 \end{proof}

 \begin{Lemma}\label{l:sama2} Let $\xi\in M(G, (R_h)_{h\in H})$. 
 Then
 $$
 \xi=\int_{G}\la_H\circ R_{g}^{-1}\,d\xi (g).
 $$
\end{Lemma}
 \begin{proof}
 We will utilize Lemma~\ref{l:sama1}.
 First, we note that the two measures $ \xi$ and  $\int_{G}\la_H\circ R_{g}^{-1}\,d\xi (g)$
 are invariant under $R_h$ for each $h\in H$.
 It remains to verify that both of them have the same pushforward onto $G/H$. Indeed, we have
 $$
 \begin{aligned}
 \pi_\ast\left(\int_{G}\la_H\circ R_{g}^{-1}\,d\xi (g)\right)&=
 \int_{G}\pi_*(\la_H\circ R_{g}^{-1})\,d\xi(g)\\
  &=\int_{G/H}\pi_*(\la_H\circ R_{s(gH)}^{-1})\,d\pi_*(\xi)(gH)\\
 &=
 \int_{G/H}\delta_{gH}\,d\pi_*(\xi)(gH)\\
 &=\pi_*(\xi),
 \end{aligned}
 $$
where the second equality follows from the fact that given $f$ on $G$ which is well defined on $G/H$ (i.e. $f(gh)=f(g)$ for each $h\in H$), we have that $\int_Gf(g)\,d\xi(g)=\int_{G/H}\widetilde{f}(gH)\,d\pi_\ast(\xi)(gH)$.
 \end{proof}

\begin{Th}\label{th:Kurat}
 Let $G$ be a compact abelian Polish group and put
$
K(g):=\overline{\{{g^n\mid n\in\mathbb Z}\}}
$
for each $g\in G$.
There exists a Borel mapping $r: G\times G\to G$ such that
$
r(g,z)\in zK(g)
$
and
$
r(g,zh)=r(g,z)$
 for all
$g,z\in G$ and  $h\in K(g)).
$
The set
$$
L:=\{(g,z)\in G\times G : r(g,z)=z\}
$$
is Borel, and, for every $g\in G$, the  $g$-section
$
L_g:=\{z\in G:(g,z)\in L\}
$
consists of  exactly one representative of each coset of $K(g)$.
\end{Th}
\begin{proof}
Let $\mathscr F(G)$ denote the space of nonempty closed subsets of $G$, equipped with the Effros Borel structure, generated by the sets
$$
[U]:=\{F\in\mathscr F(G): F\cap U\ne\varnothing\},
$$
where $U\subseteq G$ is open.
Consider the mapping
$$
C:G\times G\to\mathscr F(G),
\qquad C(g,z)=zK(g).
$$
For every open  subset $U\subseteq G$,
$$
\begin{aligned}
C^{-1}([U])
&=\{(g,z): C(g,z) \cap U\ne\varnothing\}\
&=\bigcup_{n\in\mathbb Z}\{(g,z): zg^n\in U\}.
\end{aligned}
$$
The second equality follows from the density of the set $\{zg^n : n\in\mathbb Z\}$ in the coset $zK(g)$.
 Each set in the union is open, so $C$ is Borel.
 By the Kuratowski–Ryll-Nardzewski selection theorem \cite[Theorem 12.13]{Ke}, there exists a Borel map
$
c:\mathscr F(G)\to G
$
such that $c(F)\in F$ for every $F\in\mathscr F(G)$.
 Define
$
r(g,z):=c(zK(g)).
$
Then $r$ is Borel and $r(g,z)\in zK(g)$.
 Moreover, if $h\in K(g)$, then $zhK(g)=zK(g)$, and hence $r(g,zh)=r(g,z)$.

Since $r$ is Borel, the set $L$ is Borel.
To check the cross-section property, fix an arbitrary coset $C_0=zK(g)$ and put $v:=c(C_0)$.
 Since $v\in C_0$, we have $vK(g)=C_0$, and therefore
$
r(g,v)=c(vK(g))=c(C_0)=v.
$
Thus $v\in L_g\cap C_0$.
 Conversely, if $w\in L_g\cap C_0$, then
$
w=r(g,w)=c(wK(g))=c(C_0)=v.
$
Hence $L_g$ meets each coset in exactly one point.
\end{proof}

\subsection{Relatively discrete spectrum over  identity}
The concept of relatively discrete spectrum with respect to a factor is fundamental in ergodic theory \cite{Fu}, \cite{Zi}. However, in almost all results on this subject it is assumed that the factor relative to which we examine a given automorphism is ergodic. In particular, the Halmos-von Neumann theorem has been proved  \cite{Zi}, \cite{Le-Th-We} under such assumption.  In this section, we will consider exactly the opposite case, namely we study the relatively discrete spectrum over the sigma-algebra of invariant sets.\footnote{In this situation the whole automorphism is relatively ergodic over the factor.}

We start with recalling necessary definitions. Let $T\in{\rm Aut}\xbm$ and let $\ca\subset\cb$ be a factor. We say that a measurable map $f \colon X/\ca\to U(n)$  (where $U(n)$ stands for the group of unitary matrices of degree $n$) is a {\em relative eigenvalue} if there exists a measurable non-zero $F \colon X\to \C^n$ such that:
\beq\label{ltw1}f(\ov{x})F(x)=F(Tx)
\eeq
for $\mu$-a.e.\ $x\in X$, where $x\mapsto \ov{x}$
is the factor map
$$
(X,\cb,\mu,T)\to (X/\ca,\ca,\ov{\mu},\ov{T}).
$$
Then $F=(F_1,\ldots,F_n)$ is a {\em relative
eigenvector}.
Note that by \eqref{ltw1},
$$
\bigg(\sum_{j}|F_j(x)|^2\bigg)^{1/2}=\|F(x)\|=\|F(Tx)\|,
$$
 so we can assume without loss of generality that $F$ is bounded by truncating $F$ (say, $\tilde{F}(x)=F(x)$ when $\|F(x\|\leq M$ and $\tilde{F}(x)=0$ otherwise).
Note that the scalar functions $F_j$ generate a finite dimensional  $L^\infty(\ca)$-module which is $T$-invariant.

\begin{Def}
 $T$ is said {\em to have relative discrete spectrum over} $T|_{\ca}$ if $L^2(X,\mu)$ is generated by the coordinate (scalar) functions of relative eigenfunctions.
\end{Def}
This  is equivalent, see \cite{Fu0}, \cite{Le-Th-We}, to the fact that  $L^2(X,\mu)$ is generated by the $T$-invariant finite dimensional $L^\infty(\ca)$-modules.
Note also that if $f$ is a relative eigenvalue and $\eta \colon X/\ca\to U(n)$ is measurable then
\beq\label{coh1}f'(\ov{x}):=\eta(\ov{T}\ov{x})f(\ov{x})\eta(\ov{x})^{-1}
\eeq
is also a relative eigenvalue with the corresponding relative eigenvector $\eta\cdot F$. Furthermore, the
$L^\infty(\ca)$-modules generated by $F$ and $\eta \cdot F$ are the same. It follows that if we want to check whether $T$ has relatively discrete spectrum over $\ca$, it is enough to choose relative eigenvalues up to cohomology~\eqref{coh1}.

We are now interested in $\ca=\mathcal I(T)$, i.e. $\ca$
is the the sigma-algebra of $T$-invariant subsets.
In other words, $\mathcal  I(T)$ is the maximal factor of $T$ on which $T$ acts as the identity.
 In this case, we claim, we can restrict ourselves to $n=1$.
  Indeed, given a relative eigenvalue $\la$, we can find
   measurable\footnote{This requires a proof:
Let $\mathcal D_n$ denote the compact space of diagonal unitary matrices.
 Consider a subset
$\mathcal C
=\{(U,D,V)\in U(n)\times\mathcal D_n\times U(n):U=VDV^{-1}\}.
$
It is compact, and every section of $\mathcal C$ over \(U\) is nonempty.
Choosing  Borel selections from the compact sections  we obtain  Borel maps
$
U\mapsto D(U)$ and $U\mapsto V(U),
$
with \(U=V(U)D(U)V(U)^{-1}\).
Composing with \(\bar x\mapsto\lambda(\bar x)\) we obtain \(D\) and \(\eta\).}
maps $D \colon X/{\mathcal I(T)}\to {\rm Diag}(n)\cap U(n)$ and $\eta \colon X/\mathcal I(T)\to U(n)$ such that
$$
\la(\ov{x})=\eta(\ov{x})D(\ov{x}) \eta(\ov{x})^{-1}\qquad\text{at a.e. }\ov{x}.
$$
Thus $G(x)=\eta(\ov{x})^{-1}F(x)$ is a relative eigenvector for $D$.
In coordinates,
$$  d_{jj}(\ov{x})G_j(x)=G_j(Tx),$$
where $D$ is the diagonal matrix with $d_{jj}$'s on the diagonal ($j=1,\ldots,n$). Since, as we have already noticed, the modules generated by $G$ and $F$ are the same, we have proved the following:\footnote{\label{f:chards} In \cite{Ka-Ku-Le-Ru} it was proved that $T\to \text{Id}$ has relatively discrete spectrum if and only if  (a.a.) fiber automorphisms (from~\eqref{edecomp}) $T_{\bax}$ have discrete spectrum.}

\begin{Prop}\label{p:m1} The factor mapping $T\to T|_{\mathcal I(T)}=\text{{\rm Id}}_{\mathcal I(T)}$ has relatively discrete spectrum if and only if the set of bounded measurable functions $F \colon X\to \C$ such that $F(Tx)=f(\ov{x})F(x)$ for some measurable $f \colon X/{\mathcal I(T)}\to\Bbb T$ is linearly dense (total) in $L^2(X,\mu)$.
\end{Prop}

\begin{Remark} \label{r:alge} Note that the linear space generated by the functions $F \colon X\to \C$ such that $F(Tx)=f(\ov{x})F(x)$, is an algebra of functions.\end{Remark}

\begin{Remark}\label{r:kiedy} If $F\in L^\infty(X,\mu)$ satisfies the equation $F(Tx)=f(\ov{x})F(x)$ for some measurable $f \colon X/\mathcal I(T)\to\Bbb T$ then the set $[F=0]$ is $T$-invariant.
Hence, we can assume  that $|F|=1$ on the remaining part (otherwise replace $F$ by a new function $\tilde{F}(x):=F(x)/|F(x)|$, which  is also a $\mathcal I(T)$-relative eigenfunction corresponding to $f$).
Then, for each $n\in\Z$,
$$
\int_XF(T^nx)\ov{F(x)}\,d\mu(x)=\int_{[F\neq0]}
f(\ov{x})^n\,d\ov\mu(\ov{x}).$$
It follows that the spectral measure of $F$ equals to
 the image of the measure $\ov\mu|_{[F\neq 0]}$ under the map $f$.
 \end{Remark}

For example, take a probability measure $
\sigma$ on $\Bbb T$ and consider the transformataion $(x,y)\mapsto (x,xy)$ of the torus $\Bbb T^2$ furnished with the product measure $\sigma\ot \textcolor{black}{\la_{\T}}$.
This transformation has relatively discrete spectrum (over the sigma-algebra corresponding to the first coordinate).
If $F(x,y)=y$ then $F$ is a relative eigenfunction corresponding to $f(x)=x$, and the spectral measure of $F$ equals $\sigma$.


\subsection{\texorpdfstring{Relatively Kronecker factors over identity and ${\bf DISP}_{\text{ec}}$}{Relatively Kronecker factors over identity and DISP-ec}}
Let $(X,\mu,T)$ be  a dynamical system.
Let $\mu=\int_{\widebar X}\mu_{\widebar x}\,d\widebar \mu(\widebar x)$ stand for the ergodic decomposition of $\mu$ and
let $\pi \colon X\to\widebar X$ denote the corresponding factor mapping.
Then we obtain a corresponding decomposition of $L^2(X,\mu)$:
$$
L^2(X,\mu)=\int^{\oplus}_{\widebar X}L^2(X,\mu_{\widebar x})\,d\widebar\mu(\widebar x).
$$
Denote by $\mathcal K_{\rm rel}=\mathcal{K}_{\rm rel}(T)$ the $\mathcal I(T)$-relative Kronecker factor of $T$, i.e.
 the factor generated by the $\mathcal I(T)$-relative eigenfunctions of $T$.
Since  $\mathcal K_{\rm rel}\supset\mathcal I(T)$, the $\mathcal I(T)$-relative Kronecker factor is determined uniquely by the corresponding measurable
field $\widebar X\ni\widebar x\mapsto \mathcal K_{\widebar x}$ of factors $K_{\widebar x}$ of the fiber systems $(X,\mu_{\widebar x}, T)$, where
$\mathcal K_{\widebar x}=\mathcal K_{\rm rel}\cap\pi^{-1}(\widebar x)$.
Then $L^2(\mathcal K_{\rm rel},\mu)$ is a closed subspace of $L^2(X,\mu)$ and $L^2(\mathcal K_{\widebar x}, \mu_{\widebar x})$ is a closed subspace of $L^2(X,\mu_{\widebar x})$ generated by some genuine eigenfunctions (restrictions of relative eigenfunction to the fibers), and
\beq\label{rugu}
L^2(\mathcal K_{\rm rel},\mu)=\int^{\oplus}_{\widebar X}L^2(\mathcal K_{\widebar x},\mu_{\widebar x})\,d\widebar\mu(\widebar x).
\eeq

\begin{Lemma}\label{pr:giraf} $\mathcal K_{\widebar x}$ is the Kronecker factor of the (ergodic) system
$(X,\mu_{\widebar x}, T)$ for a.e. $\widebar x\in\widebar X$.
\end{Lemma}

\begin{proof}
For each $\widebar x\in\widebar X$, denote by
$\mathcal L_{\widebar x}$  the Kronecker factor of the (ergodic) system
$(X,\mu_{\widebar x}, T)$.
Then the system $(X,\mathcal L_{\widebar x},\mu_{\widebar x}|\mathcal L_{\widebar x},T)$ is ergodic with pure point spectrum.
Denote this spectrum by $\Lambda_{\widebar x}$.
Then the subset
$$
\Lambda:=\bigsqcup_{{\widebar x}\in{\widebar X}}\{\widebar x\}\times\Lambda_{\widebar x}
$$
is  a measurable subset of ${\widebar X}\times\Bbb T$.
Since $\Lambda_{\widebar x}$ is countable for each $\widebar x\in\widebar X$, there exist a countable family of functions
$f_n \colon \widebar X\to\Bbb T$ such that $\Lambda$ is exhausted by the graphs of $f_n$, $n\in\Bbb N$.
It follows that
$\Lambda_{\widebar x}=\bigcup_{n\in\Bbb N}f_n(\widebar x)$
at $\widebar\mu$-a.e. $\widebar x\in \widebar X$.
For each $n$, we can find a measurable
field $\widebar X\ni\widebar x\mapsto \widehat F_{n,\widebar x}$
of functions $\widehat F_ {n,\widebar x}\in L^2(\mathcal L_{\widebar x},\mu_{\widebar x}|\mathcal L_{\widebar x})$ such that
$$
\widehat F_{n,\widebar x}\circ T=f_n(\widebar x) \widehat F_n\quad\text{ and }\quad|\widehat F_{n,\widebar x}|=1.
$$
Of course, the linear span of $\{\widehat F_{n,\widebar x}\colon n\in\Bbb N\}$ is dense in
$L^2(\mathcal L_{\widebar x},\mu_{\widebar x}|\mathcal L_{\widebar x})$ for a.e. $\widebar x$ because it contains all the eigenfunctions of $(X,\mu_{\widebar x}, T)$.
We now let $F_n(x):=\widehat F_{n,\pi(x)}(x)$ for all $x\in X$.
Then $F_n$ is a measurable map from $X$ to $\Bbb T$
and $F_n\circ T=f_n\circ \pi \cdot F_n$.
 Thus, $F_n$ is  a relative eigenfunction  of $T$ with respect to $\mathcal I(T)$.
The family $\{F_{n}\colon n\in\Bbb N\}$ jointly with the family $\{D\circ \pi\colon D\in L^2(\widebar X,\widebar\mu)\}$
 generate a factor $\mathcal L$ of $(X,\mu, T)$.
 Of course, $\mathcal K_{\rm rel}\supset\mathcal L\supset\mathcal I(T)$ and hence
 \beq\label{guru}
L^2(\mathcal K_{\rm rel},\mu)\supset L^2(\mathcal L,\mu)=\int^{\oplus}_{\widebar X}L^2(\mathcal L_{\widebar x},\mu_{\widebar x})\,d\widebar\mu(\widebar x).
\eeq
 Since $\mathcal K_{\widebar x}\subset \mathcal L_{\widebar x}$ and, hence,
 $L^2(\mathcal K_{\widebar x},\mu_{\widebar x})\subset L^2(\mathcal L_{\widebar x},\mu_{\widebar x})$, we deduce from~(\ref{rugu}) and (\ref{guru}) that
 $L^2(\mathcal K_{\widebar x},\mu_{\widebar x})= L^2(\mathcal L_{\widebar x},\mu_{\widebar x})$, i.e.\
 $\mathcal K_{\widebar x}= \mathcal L_{\widebar x}$
 at $\widebar\mu$-a.e. $\widebar x$, as desired.
 \end{proof}

Denote by $\bf R$ the family of automorphisms which have  relatively discrete spectrum over the sigma-algebra of invariant subsets.
Given a characteristic class $\mathcal F$, we denote by $\ca_{\mathcal F}(T)$
 the largest factor of \(T\) belonging to \(\mathcal F\)  \cite{Ka-Ku-Le-Ru}.

\begin{Prop}\label{re:mrak}  We have
${\bf R}={\bf DISP}_\text{{\rm ec}}$.
Hence, for each automorphism $T$, we have $\mathcal{K}_{\rm rel}(T)=
\ca_{{\rm {\bf DISP}}_{\rm ec}}(T).$
\end{Prop}

\begin{proof}
Take a system
 $(X, \mu,T)\in {\bf R}$.
 Let $\mu=\int_{\widebar X}\mu_{\widebar x}\,d\widebar\mu(\widebar x)$ stand for the ergodic disintegration of $\mu$.
 It follows from Lemma~\ref{pr:giraf}
 that  $(X,\mu_{\widebar x}, T)$ has pure point spectrum.
 Thus, $(X,\mu,T)\in {\bf DISP}_\text{ec}$.

Conversely, take a dynamical system
 $(X,\mathcal B,\mu,T)\in {\bf DISP}_\text{ec}$.
 Let $\mathcal K$ be the $\mathcal I(T)$-relative Kronecker factor of $(X,\mu,T)$.
As above,  $\mu=\int_{\widebar X}\mu_{\widebar x}d\widebar \mu(\widebar x)$ stands for the ergodic disintegration of $\mu$.
Then by Lemma~\ref{pr:giraf}, $\mathcal K_{\widebar x}$ is the Kronecker factor
of the fiber system $(X,\mu_{\widebar x}, T)$.
As   $(X,\mu,T)\in {\bf DISP}_\text{ec}$, this Kronecker factor is
 the entire
system $(X,\mu_{\widebar x}, T)$.
Thus, $\mathcal K_{\widebar x}=\mathcal B_{\widebar x}$ at a.e. $\widebar x\in\widebar X$.
It follows from Proposition~\ref{2factors} that $\mathcal K=\mathcal B$,
 i.e.
$(X,\mathcal B,\mu, T)\in\bf R$.
\end{proof}

\subsection{Proof of Theorem \ref{intro:disp-model}}
Let $(X,\mathcal  B,\mu)$ be a standard probability space and let $T\in {\rm Aut}(X,\mu)$.
 In Proposition~\ref{p:m1}, we showed that $T$ has relative discrete spectrum over $\mathcal{I}(T)$ if and only if  the liner span of all $\mathcal I(T)$-relative eigenfunctions of $T$ is dense in $L^2(X,\mu)$.
Note that if $f$ is an $\mathcal I(T)$-relative eigenfunction of $T$ then $|f|\circ T=|f|$.
Hence, the mapping $X\ni x\mapsto |f(x)|\in \Bbb R$ is $\mathcal  I(T)$-measurable. Therefore, if $\tau \colon X\to X/{\mathcal{I}(T)}$ is the (natural) factor map, $\tau(x)=\bax$, then $|f(x)|=|f(y)|$ whenever $\bax=\ov{y}$.

\begin{Th}\label{discr} Let $T\in {\rm Aut}(X,\mathcal B,\mu)$ have an $\mathcal I(T)$-relatively discrete spectrum.
Then there is  a probability $\eta$ on $\Bbb T^\Bbb N\times \Bbb T^\Bbb N$
such that  $(X,\mu,T)$ is isomorphic to  $(\Bbb T^\Bbb N\times \Bbb T^\Bbb N\times \Bbb T^\Bbb N,\widetilde\eta, A)$, where
\[
\begin{aligned}
A(y,v,z)&=(y,v,yz),\\
\widetilde\eta&=\int_{\Bbb T^\Bbb N\times\Bbb T^\Bbb N}
\delta_{y,v}\otimes\lambda_{K(y)}\,d\eta(y,v),\\
\mathcal I(A)&=\mathcal B_{\Bbb T^\Bbb N\times\Bbb T^\Bbb N}
\otimes\mathcal N_{\Bbb T^\Bbb N}.
\end{aligned}
\]
\end{Th}
\begin{proof}
We  note that the $*$-weak closure $\mathcal S$  of the linear space generated  by all bounded $\mathcal I(T)$-relative eigenfunctions of $T$ is
a $T$-invariant $*$-subalgebra in $L^\infty(X,\mu)$.
It contains $L^\infty\big(X,\mathcal I(T),\mu|_{\mathcal{I}(T)}\big)$ and therefore, there is a $T$-factor $\mathcal F\subset\mathcal B$ such that $\mathcal F
\supset\mathcal I(T)$ and
$\mathcal S=L^\infty(X,\mathcal F,\mu)$.
But  each $\mathcal  I(T)$-relative eigenfunction of $T$ is a limit  (in $L^2(X,\mu)$) of a sequence of bounded $\mathcal  I(T)$-relative eigenfunctions of $T$, so
since $T$ has an
$\mathcal  I(T)$-relatively discrete spectrum, it follows that $L^\infty(X, \mathcal F,\mu)$ is dense in $L^2(X,\mu)$.
This yields that $\mathcal F=\mathcal B$.
Hence, there exists a countable family
$\{f_n\}_{n=2}^\infty$ of $\mathcal I(T)$-relative eigenfunctions of $T$ such that the smallest sigma-algebra making all of $f_n$ measurable is equal to $\mathcal B$. It follows that
$\{f_n\}_{n=2}^\infty$ separate points of $X$ \cite[Section 12.A]{Ke}. 
We have  that $f_n(Tx)=a_n(\bax)f_n(x)$ $\mu$-a.e.\ (with $|a_n|=1$).
For each $n>1$ and $x\in X$, we set
\[
\widetilde f_n(x)=
\begin{cases}
f_n(x)/|f_n(x)|, &\text{if $f_n(x)\ne 0$},\\
1, &\text{if $f_n(x)=0$},
\end{cases}
\qquad
\widetilde a_n(x)=
\begin{cases}
a_n(\bax), &\text{if $f_n(x)\ne 0$},\\
1, &\text{if $f_n(x)=0$}.
\end{cases}
\]
Let ${f}_1 \colon X/\mathcal{I}(T)\to\Bbb T$ be a one-to-one Borel  mapping and let $\widetilde f_1:=f_1\circ\tau$
and
$\widetilde a_1:=1$.
Then,  $\widetilde f_n\circ T=\widetilde a_n\widetilde f_n$ for each
$n\ge 1$.

For $x\in X$, let
$a(\bax):=(\widetilde a_n(\bax))_{n=1}^\infty\in  \Bbb T^\Bbb N$ and
$f(x):=(\widetilde f_n(x))_{n\in\Bbb N})\in \Bbb T^\Bbb N$.
We now consider the mapping
$$
\Phi \colon X\ni x\mapsto\Phi(x):=(a(\bax), f(x))\in \Bbb T^\Bbb N \times \Bbb T^\Bbb N.
$$
We claim that  $\Phi$ is one-to-one.
Indeed, let $x,y\in X$ and $x\ne y$.
If there is a subset $B\in\mathcal I(T)$ such that $x\in B$ but $y\not\in B$
then $\bax\neq\ov{y}$, whence $\widetilde f_1(x)={f}_1(\bax)\ne
{f}_1(\ov{y})=\widetilde f_1(y)$.
Otherwise, 
$\bax=\ov{y}$ and there is $n>1$ such that $ f_n(x)\ne  f_n(y)$.
Since  $|f_n|$ is $\mathcal I(T)$-measurable, it follows that $| f_n(x)|=|  f_n(y)|$.
Of course, $| f_n(x)|\ne 0$ (otherwise, $0=f_n(x)=f_n(y)$).
Hence,
$\widetilde f_n(x)\ne \widetilde f_n(y)$.
Thus, if $x\ne y$ then $f(x)\ne f(y)$.
This, in turn, implies that $\Phi(x)\ne \Phi(y)$.
Hence, $\Phi$ is one-to-one, as claimed.

Set $B \colon \T^{\N}\times \T^{\N}\to\T^{\N}\times\T^{\N}$, $B(y,z):=(y,yz)$. It is straightforward to verify that $\Phi \circ T=B\circ \Phi$.
Then $\Phi$ is an isomorphism of $(X,\mu,T)$ onto $(\Bbb T^\Bbb N\times \Bbb T^\Bbb N,\mu\circ \Phi^{-1},B)$.
We denote the push-forward of $\mu\circ \Phi^{-1}$ onto the first coordinate $Y=\Bbb T^\Bbb N$ by $\eta^*$.
Consider the disintegration
$$
\mu\circ \Phi^{-1}=\int_{\Bbb T^\Bbb N}\delta_y\otimes\eta_y\,d\eta^*(y)
$$
of $\mu\circ \Phi^{-1}$ with respect to $\eta^*$.
Then
 the mapping $Y\ni y\mapsto\eta_y\in {M}( \Bbb T^\Bbb N)$ is measurable.
 For each $y
 \in  \Bbb T^\Bbb N$, denote by $R_y$ the $y$-rotation on $ \Bbb T^\Bbb N$.
Of course,  $\eta_y$  is invariant  under $R_y$.
Since the powers of $y$ are dense in $K(y)$,  we obtain that $\eta_y$ is invariant under every $R_h$, $h\in K(y)$, by the $*$-weak continuity of translations.
Hence,
it follows from Lemma~\ref{l:sama2} that
\beq\label{sasza18}
\eta_y=\int_{\Bbb T^{\Bbb N}}\lambda_{K(y)}\circ R_z^{-1}\,d\eta_y(z).\eeq

We now apply Theorem~\ref{th:Kurat}
 with $G=\mathbb T^{\mathbb N}$.
Let $r:G\times G\to G$ be the Borel  map supplied by that theorem.
 Define a mapping $\Psi:G\times G\to G\times G\times G$ by setting
$$
\Psi_y(z):=\bigl(r(y,z),r(y,z)^{-1}z\bigr),
\qquad
\Psi(y,z):=\bigl(y,\Psi_y(z)\bigr).
$$
Then $\Psi$ is Borel and maps $G\times G$ bijectively onto
a set
$$
D:=\{(y,v,k):(y,v)\in L,\ k\in K(y)\},
$$
where $L$ was defined in Theorem~\ref{th:Kurat}.
The inverse mapping to $\Psi$ is the following:
$$
(y,v,k)\mapsto(y,vk).
$$
Indeed, $r(y,vk)=v$ whenever $v\in L_y$ and $k\in K(y)$.
 In particular, $\Psi$ is a Borel isomorphism onto its image.
Let
$
\bar\eta_y:=r(y,\cdot)_*\eta_y.
$
Then for every Borel subset $E\subseteq G$,
$$
\bar\eta_y(E)=\int_G\mathbf1_E(r(y,z))\,d\eta_y(z).
$$
Hence the mapping $y\mapsto \bar\eta_y(E)$ is Borel.
For $\eta^*$-almost every $y$, equation~(\ref{sasza18}) yields
$$
\eta_y=\int_G {\lambda_{K(y)}}\circ R_z^{-1}\,d\eta_y(z).
$$
On the coset $zK(y)$, the first coordinate of $\Psi_y$ is the constant $r(y,z)$.
The second coordinate of $\Psi_y$ sends the Haar measure on that coset to the Haar measure on $K(y)$, because $r(y,z)^{-1}z\in K(y)$.
 Consequently,
$$
\begin{aligned}
\eta_y\circ (\Psi_y)^{-1}
&=\int_G
\bigl(\delta_{r(y,z)}\otimes\lambda_{K(y)}\bigr)\,d\eta_y(z)\\
&=\bar\eta_y\otimes\lambda_{K(y)}.
\end{aligned}
$$
Define
$$
\eta:=\int_G\delta_y\otimes\bar\eta_y,d\eta^*(y).
$$
It follows that
$$
\mu\circ(\Psi\Phi)^{-1}
=\int_G
\delta_y\otimes\bar\eta_y\otimes\lambda_{K(y)}
\,d\eta^*(y)\
=\int_{G\times G}
\delta_{(y,v)}\otimes\lambda_{K(y)}\,d\eta(y,v)
=\widetilde\eta.
$$
Finally, $yzK(y)=zK(y)$, so $r(y,yz)=r(y,z)$.
 Therefore
$
\Psi B=A\Psi,
$
and hence
$
(\Psi\Phi)T=A(\Psi\Phi).
$
Thus, $\Psi\Phi$ is the required measure-theoretic isomorphism.
Since the rotation by $y$ on $(K(y),\lambda_{K(y)})$ is ergodic, the invariant sigma-algebra of $A$, modulo $\widetilde\eta$, is
$
\mathcal B_{G\times G}\otimes\mathcal N_G.
$
\end{proof}

We call the dynamical system $( \Bbb T^\Bbb N\times \Bbb T^\Bbb N\times \Bbb T^\Bbb N,\widetilde \eta,A)$ {\it a continuous  algebraic model of $(X,\mu,T)$}.
Of course, $( \Bbb T^\Bbb N\times \Bbb T^\Bbb N\times \Bbb T^\Bbb N,\widetilde \eta,A)$ has
a $(\mathcal B_{\Bbb T^\Bbb N\times \Bbb T^\Bbb N}\otimes \mathcal N_{\Bbb T^{\Bbb N}})$-relatively discrete spectrum.

\begin{Remark}\label{Respect} It is easy to see that given an $A$-invariant probability measure $\nu$ on
$\Bbb T^\Bbb N\times \Bbb T^\Bbb N\times \Bbb T^\Bbb N$, the dynamical system
$(\Bbb T^\Bbb N\times \Bbb T^\Bbb N\times \Bbb T^\Bbb N,\nu, A)$ has a $\mathcal I(A)$-relatively discrete spectrum.
Indeed, each character of $\Bbb T^\Bbb N\times \Bbb T^\Bbb N\times \Bbb T^\Bbb N$ is an $\mathcal I(A)$-relative eigenfunction of $A$.
It remains to note that the set of all characters is total in $L^2(\Bbb T^\Bbb N\times \Bbb T^\Bbb N\times \Bbb T^\Bbb N,\nu)$.
\end{Remark}
From Theorem~\ref{discr}, Proposition~\ref{re:mrak}  and  {Remark}~\ref{Respect} we deduce the main result of this subsection.

\begin{Cor}\label{cor:DISP-mod}
The topological  system
$( \Bbb T^\Bbb N\times \Bbb T^\Bbb N\times \Bbb T^\Bbb N,A)$
is a universal model for the
 characteristic class {\bf DISP}$_\text{ec}$.
\end{Cor}

To prove our next result, we use the following standard observation,
whose proof we include for completeness.
\begin{Lemma}
\label{lem:haar-randomization}
Let $K$ be a compact metrizable group and let $R$ be
a continuous group automorphism of $K$.
For every $\nu\in M(K,R)$, the system $(K,\nu,R)$
is a factor of a two-fold self-joining of
$(K,\la_K,R)$.
\end{Lemma}

\begin{proof}
Define
$\Theta(g,h)=(g,gh)$, and let
$\rho:=\Theta_*(\la_K\otimes\nu)$.
Since $R$ is a group automorphism, $\Theta$ commutes
with $R\times R$. Thus, $\rho$ is invariant under
$R\times R$. Its first marginal is $\la_K$, and so
is its second marginal, by the invariance of Haar
measure under right translations. Hence, $\rho$ is
a two-fold self-joining of $(K,\la_K,R)$.
Now, the map $D(g_0,g_1)=g_0^{-1}g_1$ satisfies
$D_*\rho=\nu$ and
$D\circ(R\times R)=R\circ D$.
It is therefore the required factor map.
\end{proof}
\par

\begin{Prop}[A single nonergodic generator]
\label{prop:DISPec-single}
Let $T_0=(\T^2,\la_{\T^2},A_{2,0})$. Then
\[
\cf(T_0)={\bf DISP}_{\rm ec}.
\]
\end{Prop}
\par

\begin{proof}
The first coordinate of $A_{2,0}$ is fixed.
For $\la_{\T}$-almost every $x\in\T$, the rotation
$z\mapsto xz$ is ergodic and has discrete spectrum.
Since the ergodic decomposition of $T_0$ is given
by the Haar measures on the fibers
$\{x\}\times\T$, it follows that
$T_0\in{\bf DISP}_{\rm ec}$.
As ${\bf DISP}_{\rm ec}$ is characteristic,
we obtain
\[
\cf(T_0)\subseteq{\bf DISP}_{\rm ec}.
\]

For the reverse inclusion, let $S\in{\bf DISP}_{\rm ec}$.
By Theorem~\ref{intro:disp-model}, there exists
$\nu\in M(G^3,A)$ such that
$S$ is isomorphic to $(G^3,\nu,A)$.
Since $A$ is a continuous group automorphism,
Lemma~\ref{lem:haar-randomization} implies that
$(G^3,\nu,A)$ is a factor of a two-fold
self-joining $(G^3\times G^3,\rho,A\times A)$
of $(G^3,\la_{G^3},A)$.

It remains to realize this self-joining as a factor
of a countable self-joining of $T_0$.

Put $Z=(\T^2)^\N$,
$m_Z=\la_{\T^2}^{\otimes\N}$, and
$B=A_{2,0}^{\times\N}$.
Define
\begin{equation}\label{eq:haar-factor-q}
\begin{split}
q:Z&\longrightarrow G^3,\\
q\bigl((x_j,z_j)_{j\geq1}\bigr)
&:=\bigl((x_{2j-1})_{j\geq1},
         (x_{2j})_{j\geq1},
         (z_{2j-1})_{j\geq1}\bigr).
\end{split}
\end{equation}
This is a continuous surjective group homomorphism,
and
\[
q\circ B=A\circ q,\qquad
q_*m_Z=\la_{G^3}.
\]
Indeed, the first two target coordinates remain
fixed, while the third is multiplied coordinatewise
by the first. The assertion about Haar measure
follows from surjectivity.
Thus
\[
q:(Z,m_Z,B)\longrightarrow(G^3,\la_{G^3},A)
\]
is a factor map.

Let $\widetilde\rho$ be the relatively independent
lift of $\rho$ through $q\times q$.
Then $\widetilde\rho$ is a two-fold self-joining
of $(Z,m_Z,B)$ and
\[
(q\times q)_*\widetilde\rho=\rho.
\]
We therefore have the following factor maps:
\[
\begin{tikzcd}[row sep=2.6em]
(Z\times Z,\widetilde\rho,B\times B)
    \arrow[d,"q\times q"'] \\
(G^3\times G^3,\rho,A\times A)
    \arrow[d,"D"'] \\
(G^3,\nu,A)\cong S.
\end{tikzcd}
\]
In particular, the composition
$\pi:=D\circ(q\times q)$ is a factor map.

Since $\widetilde\rho$ is a two-fold self-joining
of $(Z,m_Z,B)$, and $(Z,m_Z,B)$ is the countable
Cartesian product of copies of $T_0$,
the system
$(Z\times Z,\widetilde\rho,B\times B)$
is a countable self-joining of $T_0$.
Consequently, $S\in\cf(T_0)$.
\end{proof}
\par

\begin{Cor}[A smaller universal model]
\label{cor:A2-power-model}
The topological system
\[
\bigl((\T^2)^\N,A_{2,0}^{\times\N}\bigr)
\]
is a universal model for ${\bf DISP}_{\rm ec}$.
\end{Cor}
\par

\begin{proof}
Let $\omega\in M^e\bigl((\T^2)^\N,A_{2,0}^{\times\N}\bigr)$.
Then all first coordinates \(x_j\) are invariant, hence constant $x_j=a_j$ and then the action on the second coordinates is the rotation
$$
(z_j)_{j\ge1}\longmapsto(a_jz_j)_{j\ge1}
$$ which has discrete spectrum.


Conversely, let $S\in{\bf DISP}_{\rm ec}$.
By Theorem~\ref{intro:disp-model},
there exists $\nu\in M(G^3,A)$ such that
$S$ is isomorphic to $(G^3,\nu,A)$.

Define \( \iota\colon G^3\longrightarrow Z\) via
\[
\iota(y,v,k)=\bigl((y_1,k_1),(1,v_1),
        (y_2,k_2),(1,v_2),\ldots\bigr).
\]
The map $\iota$ is continuous and injective,
hence a homeomorphism onto its image.
Moreover,
\[
B\circ\iota=\iota\circ A,
\]
since $A_{2,0}(1,v_j)=(1,v_j)$.
Thus $\iota_*\nu$ is $B$-invariant, and
\[
(Z,\iota_*\nu,B)\cong(G^3,\nu,A)\cong S.
\]
This proves the universality of $(Z,B)$.
\end{proof}
\par

\subsection{ Corollaries from Theorem \ref{intro:disp-model}:  relative Halmos-von Neumann theorem, etc.}

The following statement can be considered as a non-ergodic version of  the Halmos-von Neumann isomorphism theorem.
It follows from
Theorem~\ref{discr}, Proposition~\ref{fields} and the classical Halmos-von Neumann theorem on isomorphism of ergodic transformations with pure discrete spectrum.

\begin{Th}\label{HvN} Let $T\in {\rm Aut}(X,\mu)$ be an automorphism with $\mathcal I(T)$-relatively discrete spectrum
and let $T'\in {\rm Aut}(X',\mu')$ be another automorphism with $\mathcal I(T')$-relatively discrete spectrum.
Denote by $\Lambda_{\bax}$ the group  of eigenvalues of $T_{\bax}$ (and use similar notation for $\Lambda_{\bax'}$).
 Then, $T$ and $T'$ are isomorphic if and only if there is a measure theoretical isomorphism
$\phi \colon (\baX,\bamu)\to(\baX',\bamu')$
such that $\Lambda_{\phi(\bax)}=\Lambda_{\bax}$ for $\bamu$-a.e. $\bax\in\baX$.
\end{Th}

The following result explains when an automorphism with a relative discrete spectrum (over the identity) has the smallest possible Kronecker factor.

\begin{Prop} \label{p:RelKroMax}
Assume that  $T\in {\rm {\bf{DISP}}}_{\rm ec}$.
Then  the  Kronecker factor of $T$ (which always contains $\mathcal I(T)$) is equal to $\mathcal I(T)$
if and only if $T_{\bax}\perp T_{\bax'}$ for $\bamu\ot\bamu$-a.a.\ $(\bax,\bax')\in \baX\times \baX$.
\end{Prop}
\begin{proof}
Let  \(\Lambda_{\bar x}\) be  the eigenvalue group of the ergodic component \(T_{\bar x}\).
We put
$$
E_\zeta:=\{\bar x:\zeta\in\Lambda_{\bar x}\}.
$$
Then
$$
\mathcal K(T)=\mathcal I(T)
\quad\Longleftrightarrow\quad
\bar\mu(E_\zeta)=0
\quad\text{for every }\zeta\in\Bbb T\setminus\{1\}.
$$
We note that two ergodic discrete-spectrum systems are disjoint
if and only if  their eigenvalue groups intersect only at \(1\).
If $\bar\mu(E_\zeta)=0$ for each $\zeta\ne 1$ then for every $\bar x$,
\[
\bar\mu(\{\bar x':\Lambda_{\bar x}\cap\Lambda_{\bar x'}\ne\{1\}\})
=
\bar\mu\left(
\bigcup_{\zeta\in\Lambda_{\bar x}\setminus\{1\}}E_\zeta
\right)=0.
\]
Since the set
\[
\{(\bar x,\bar x'):
\Lambda_{\bar x}\cap\Lambda_{\bar x'}\ne\{1\}\}
=
\bigcup_{n,m}
\{(\bar x,\bar x'):
f_n(\bar x)=f_m(\bar x')\ne1\}
\]
is measurable, it
 follows from the Fubini theorem that
$T_{\bax}\perp T_{\bax'}$ for $\bamu\ot\bamu$-a.a.\ $(\bax,\bax')\in \baX\times \baX$.
Here, $(f_n)_n$ are the eigenvalue functions constructed in the proof  of  Lemma~\ref{pr:giraf}.

Conversely,
if \(\bar\mu(E_\zeta)>0\) for some \(\zeta\ne1\) then
for each  pair  \((\bax,\bax')\in E_\zeta\times E_\zeta\),   we have that
$T_{\bax}\not\perp T_{\bax'}$.
 \end{proof}




\section{\texorpdfstring{Universal model for ${\rm{\bf{DISP}}}(\Lambda)_{\rm ec}$}{Universal model for DISP(Lambda)-ec}}

\subsection{\texorpdfstring{$\Lambda$-Kronecker factor and ${\bf DISP}(\Lambda)_{\rm ec}$}{Lambda-Kronecker factor and DISP(Lambda)-ec}}

Let $T$ be an automorphism of $\xbm$.
As above, let  $(\widebar X,\widebar\mu)$, $\pi \colon X\to\widebar X$ and $\mu=\int_{\widebar X}\mu_{\widebar x}\,d\widebar \mu(\widebar x)$ denote the space of ergodic components of $T$, the corresponding factor mapping and the corresponding disintegration of $\mu$ respectively.
Note that if
 $\{F_n\}_{n=1}^\infty$ is a total family of $\mathcal I(T)$-relative eigenfunctions in $L^2(\mathcal K_{\rm rel}(T),\mu)$ and $F_{n,\widebar x}:=F_n\restriction \pi^{-1}(\widebar x)$
 then
 $(F_{n,\widebar x})_{n=1}^\infty$
is a total 
family in $L^2(\mathcal K_{\widebar x},\mu_{\widebar x})$ (some elements of this family can be 0).
Hence,
\beq\label{slon}
L^2(\mathcal K_{\rm rel},\mu)=\int_{\widebar X}^{\oplus}L^2(\mathcal K_{\widebar x},\mu_{\widebar x})\,d\widebar \mu(\widebar x).
\eeq
Let $\Lambda$ be a Borel subgroup  in $\Bbb T$.
Denote by $\mathcal K_{\rm rel}^\Lambda=\mathcal K_{\rm rel}^\Lambda(T)$ the $T$-factor generated by
the algebra of $\mathcal I(T)$-relative eigenfunctions $F$ of $T$ such that
$F\circ T=(a\circ\pi)\cdot F$  $\mu$-almost everywhere with $a$ taking values in $\Lambda$. We call it {\em relative $\Lambda$-Kronecker factor} of $T$.\footnote{Note that $\mathcal{K}_{\rm rel}^\Lambda(T)\supset\mathcal{I}(T)$ and the relative $\Lambda$-Kronecker factor has relatively discrete spectrum over $\mathcal{I}(T)$.}
In a similar way, let
$\mathcal L^\Lambda_{\widebar x}$ be the factor of
$(X,\mu_{\widebar x},T)$ generated by
the   eigenfunctions whose eigenvalues
belong to  $\Lambda$.

The following statement is a $\Lambda$-analogue of Lemma~\ref{pr:giraf}.

\begin{Lemma}\label{kapitan}
$(\mathcal K^\Lambda)_{\widebar x}=\mathcal L^\Lambda_{\widebar x}$
for a.a. $\widebar x\in\widebar X$.
\end{Lemma}

\begin{proof}

Let
$
F_n\circ T=(a_n\circ\pi)F_n
$
for a measurable map $a_n:\bar X\to\Bbb T$.
For almost every \(\bar x\), let \(P_{\bar x}^{\Lambda}\) be the orthogonal projection of
\(L^2(\mathcal K_{\bar x},\mu_{\bar x})\) onto \(L^2(\mathcal L_{\bar x}^{\Lambda},\mu_{\bar x})\). 
This projection preserves \(F_{n,\bar x}\) when its eigenvalue belongs to \(\Lambda\), and maps  \(F_{n,\bar x}\) to zero otherwise.
Hence,
\beq\label{eq:total}
P_{\bar x}^{\Lambda}F_{n,\bar x}
=
1_{\Lambda}(a_n(\bar x))F_{n,\bar x}.
\eeq
This identity also holds if \(F_{n,\bar x}=0\).
Since \(\Lambda\) is Borel, the right-hand side of~(\ref{eq:total}) is a measurable field for every \(n\). The functions \(F_{n,\bar x}\) form a total family in almost every fiber, and the projections have norm at most one.
 Therefore, these projections form a measurable field of operators.
 Their direct integral defines an orthogonal projection on \(L^2(\mathcal K_{\mathrm{rel}},\mu)\):
\[
P^\Lambda
=
\int_{\bar X}^{\oplus}
P_{\bar x}^{\Lambda}\,d\bar\mu(\bar x).
\]
In particular, thanks to (\ref{eq:total}),
\[
P^\Lambda F_n
=
(1_{\Lambda}\circ a_n\circ\pi)F_n.
\]
 Hence, \(P^\Lambda F_n\in L^2(\mathcal K_{\mathrm{rel}}^\Lambda,\mu)\).
 Since the family \((F_n)_n\) is total, the range of \(P^\Lambda\) is contained in
 $L^2(\mathcal K_{\mathrm{rel}}^\Lambda,\mu)$.

Conversely, the restriction of every $\mathcal I(T)$-relative \(\Lambda\)-eigenfunction $F$ to almost every ergodic component is either  zero or  an eigenfunction whose eigenvalue belongs to \(\Lambda\).
Therefore, \(P^\Lambda F=F\).
Since \(\Lambda\) is a subgroup, the bounded relative \(\Lambda\)-eigenfunctions are closed under products and complex conjugation.
 Therefore, their linear span is dense in \(L^2(\mathcal K_{\mathrm{rel}}^\Lambda,\mu)\).
 We conclude that
\[
P^\Lambda L^2(\mathcal K_{\mathrm{rel}},\mu)
=
L^2(\mathcal K_{\mathrm{rel}}^\Lambda,\mu).
\]
Applying this to (\ref{slon}), we obtain
$$
L^2(\mathcal K_{\rm rel}^\Lambda,\mu)=\int_{\widebar X}^{\oplus}P^\Lambda_{\widebar x}L^2(\mathcal K_{\widebar x},\mu_{\widebar x})\,d\widebar \mu(\widebar x)
=\int_{\widebar X}^{\oplus}L^2(\mathcal L_{\widebar x}^\Lambda,\mu_{\widebar x})\,d\widebar \mu(\widebar x).
$$
Since
$L^2(\mathcal K_{\rm rel}^\Lambda,\mu)=\int_{\widebar X}^{\oplus}
L^2((\mathcal K^\Lambda)_{\widebar x},\mu_{\widebar x})\,d\widebar \mu(\widebar x),
$
it follows that the closed subspaces $L^2((\mathcal K^\Lambda)_{\widebar x},\mu_{\widebar x})$ and $L^2(\mathcal L^\Lambda_{\widebar x},\mu_{\widebar x})$ of  $L^2(\mu_{\widebar x})$ are equal.
Hence, $\mathcal K^\Lambda_{\widebar x}=\mathcal L^\Lambda_{\widebar x}$,
as desired.
\end{proof}

Denote by ${\bf R}^\Lambda$ the class of  automorphisms that admit
a total family of relative eigenfunctions (over the invariant sigma-algebra) with \(\Lambda\)-valued eigenvalue functions.
By {\bf DISP}$(\Lambda)_{\text{ec}}$ we mean those automorphisms whose ergodic components have pure point spectrum and this spectrum is contained in $\Lambda$. To exhibit concrete automorphisms in
${\bf DISP}(\Lambda)_{\rm ec}$ when
$\Lambda$ is uncountable, recall that
$\Lambda$ is Borel and hence Borel
isomorphic to $\mathbb T$.
Consequently, there exists a nonatomic
probability measure $\sigma$ on $\mathbb T$
with $\sigma(\Lambda)=1$.
Consider then the automorphism
$A_{2,0}$ acting on
$(\T\times\T,\sigma\ot\textcolor{black}{\la_{\T}})$
as $A_{2,0}(x,y):=(x,xy)$.
Then
$(A_{2,0},
\sigma\ot\textcolor{black}{\la_{\T}})
\in {\rm {\bf{DISP}}}(\Lambda)_{\rm ec}$.
\footnote{We also note that
$A_{2,0}$
has continuous spectrum in the orthocomplement
to space of functions depending on the first
coordinate.
The maximal spectral type in the orthocomplement
equals to
$\sum_{m\in\Z\setminus\{0\}}
\frac1{2^{|m|}}\sigma^{(m)}$,
where $\sigma^{(m)}$ is the image of $\sigma$
via the map $z\mapsto z^m$.
This measure is also supported on $\Lambda$.}

The following corollary is proved in the same way as Proposition~\ref{re:mrak}
but with reference to Lemma~\ref{kapitan} instead of Lemma~\ref{pr:giraf}.
We leave details to the reader.

\begin{Cor}\label{rabit}
${\bf R}^\Lambda={\text{{\bf{DISP}}}(\Lambda)}_{\text{{\rm ec}}}$.
\end{Cor}

From now on we will assume that
 $\Lambda$ is a {\bf sigma-compact} subgroup of $\Bbb T$.
The class of such groups includes all
\begin{enumerate}
\item[---]  countable subgroups of $\Bbb T$,
\item[---]  $L^\infty$-spectra of  ergodic conservative nonsingular automorphisms,
\item[---] compactly generated subgroups of $\Bbb T$ (in particular, the group generated by $\{z_n\colon n\geq1\}$ for any $z_n\to 1$),
\item[---] $H_\alpha$-subgroups, i.e.\ subgroups of the form
$$
\left\{z\in\Bbb T\colon\sum_{j=1}^{+\infty}a_j|z^{n_j}-1|^\alpha<\infty\right\}
$$
 for any strictly increasing sequence $(n_j)_{n=1}^\infty$ of natural numbers, a sequence   $(a_j)_{j=1}^\infty$ of non-negative  reals and $\alpha>0$.
\end{enumerate}
In the latter three cases $\Lambda$ can be a proper uncountable subgroup of $\Bbb T$.
For instance, this happens if $\Lambda$ is generated by an uncountable Kronecker subset of $\Bbb T$,
      or if $\Lambda$ is an $H_2$-group with $\sum_{j=1}^\infty a_j=\infty$
and $\sum_{j=1}^\infty a_j\big(\frac{n_j}{n_{j+1}}\big)^2<\infty$
(see \cite{Ho-Me-Pa} and references therein).


\subsection{Proof of Theorem \ref{intro:lambda-model}}

Assume first that $\Lambda\leq\T$ is sigma-compact.
Our purpose  is  to construct a continuous universal model for ${\rm{\bf{DISP}}}(\Lambda)_{\rm ec}$.
To this end, fix  a sequence of compact subsets $\Lambda_n$ in $\Lambda$ such that
\beq\label{incr}
\{1\}\subset\Lambda_1\subset \Lambda_2\subset
\cdots\qquad\text{and}\qquad
 \bigcup_n\Lambda_n=\Lambda.
\eeq
Let $\Lambda_\infty:=\Lambda_1\times\Lambda_2\times\cdots$.
Endow this set with the infinite product topology.
Define a continuous transformation $A_\Lambda$ of the compact space $\Lambda_\infty\times\Bbb T^\Bbb N\times\Bbb T^\Bbb N$ by setting
$$
A_\Lambda(y,v,z):=(y,v, yz).
$$
If $\nu$ is an $A_\Lambda$-invariant measure, we denote by $\nu^*$ the projection of $\nu$ onto the first two coordinates.
Then we disintegrate $\nu$ with respect to $\nu^*$:
$$
\nu:=\int_{\Lambda_\infty\times\Bbb T^\Bbb N}\delta_{y,v}\otimes\nu_{y,v}\,d\nu^*(y,v).
$$
Then the probability measure $\nu_{y,v}$ on $\Bbb T^\Bbb N$ is invariant under $R_y$ for $\nu^*$-a.e. $(y,v)$.
Take $y=(y_1,y_2,\dots)\in\Lambda_\infty$.
Denote by $\Lambda(y)$ the group generated by $y_1,y_2,\dots$.
Of course, $\Lambda(y)\subset \Lambda$ and each ergodic component of the rotation $(\Bbb T^\Bbb N,\nu_{y,v},R_y)$ is isomorphic to the transformation with pure discrete spectrum
$\Lambda(y)$.
It follows that $(\Lambda_\infty\times\Bbb T^\Bbb N\times\Bbb T^\Bbb N,\nu, A_\Lambda)\in {\rm{\bf{DISP}}}(\Lambda)_{\rm ec}$.

\begin{Th}\label{displambda} Let $(X,\mathcal B,\mu,T)\in {\rm{\bf{DISP}}}(\Lambda)_{\rm ec}$.
There is a probability measure $\eta$ on
$\Lambda_\infty\times\Bbb T^\Bbb N\times\Bbb T^\Bbb N$ invariant under $A_\Lambda$
such that $(X,\mathcal B,\mu,T)$ is measure theoretically isomorphic to
$(\Lambda_\infty\times\Bbb T^\Bbb N\times\Bbb T^\Bbb N,\eta, A_\Lambda)$
and $\mathcal I(A_\Lambda)=\mathcal B_{\Lambda_\infty\times\Bbb T^\Bbb N}\otimes\mathcal N_{\Bbb T^\Bbb N}.$
\end{Th}
\begin{proof}
By Corollary~\ref{rabit},
 $(X,\mathcal B,\mu,T)\in {\rm{\bf{DISP}}}(\Lambda)_{\rm ec}$ if and only if there exist  functions
$f_n \colon X\to\Bbb T$ and $a_n \colon X\to\Lambda$ such that
$a_n$ is $\mathcal I(T)$-measurable, $f_n\circ T=a_nf_n$ for each $n\in\Bbb N$
and $(f_n)_{n=1}^\infty$ generate the entire Borel sigma-algebra on $X$.
For every \(n,m\), put
$$
E_{n,m}:=\{x:a_n(x)\in\Lambda_m\},
$$
and define
$$
f_{n,m}(x):=
\begin{cases}
f_n(x),&x\in E_{n,m},\\
1,&x\notin E_{n,m},
\end{cases}
\qquad
a_{n,m}(x):=
\begin{cases}
a_n(x),&x\in E_{n,m},\\
1,&x\notin E_{n,m}.
\end{cases}
$$
Since the set \(E_{n,m}\) is invariant under $T$, it follows that
\[
f_{n,m}\circ T=a_{n,m}f_{n,m},
\qquad
a_{n,m}(X)\subset\Lambda_m.
\]
Moreover, \(E_{n,m}\uparrow X\) (mod 0).
Therefore,
\[
f_{n,m}(x)\to f_n(x)\qquad\text{as $m\to\infty$}
\]
for each \(n\), almost everywhere. Consequently, the countable family \((f_{n,m})_{n,m}\) still generates \(\mathcal B\).
Enumerate the pairs  $(a_{n,m},f_{n,m})_{n,m}$ as \((b_j,g_j)_j\), with \(b_j(X)\subset\Lambda_{\ell_j}\) for
some sequence $(\ell_j)_j$.
Without loss of generality, we may assume that $\ell_1<\ell_2<\cdots$.

We now define $\Phi \colon X\to \Lambda_\infty\times\Bbb T^\Bbb N$
by setting
$$
\Phi(x)_k:=
\begin{cases}
(b_j(x),g_j(x))\in \Lambda_{\ell_j}\times\Bbb T &\text{if $k=\ell_j$ for some $j$},\\
(1,1)\in\Lambda_k\times\Bbb T &\text{otherwise}
\end{cases}
$$
and $\Phi(x):=(\Phi(x)_k)_{k=1}^\infty$.
Then $\Phi$ is an isomorphism of $(X,\mathcal B,\mu, T)$ onto
$(\Lambda_\infty\times\Bbb T^\Bbb N, \mu\circ\Phi^{-1}, A'_\Lambda)$,
where the transformation $A_\Lambda'$ is given by
$A_\Lambda'(y,z):=(y,yz)$.
Then, as in the proof of Theorem~\ref{discr}, we  construct
a mapping
$$
\Psi \colon  \Lambda_\infty\times\Bbb T^\Bbb N\to\Lambda_\infty\times\Bbb T^\Bbb N\times\Bbb T^\Bbb N
$$
 that intertwines $A'_\Lambda$ with $A_\Lambda$.
\end{proof}

\begin{Cor}\label{c:Fsigma}
If $\Lambda$ is  sigma-compact subgroup of $\Bbb T$ then
$(\Lambda_\infty\times\Bbb T^\Bbb N\times\Bbb T^\Bbb N, A_\Lambda)$ is a universal model for ${\rm {\bf{DISP}}}(\Lambda)_{\rm ec}$.
\end{Cor}

Moreover, the following holds.

\begin{Lemma}
\label{thm:A1-borel-iff}
Let $\Lambda\leq\T$ be any subgroup of $\T$.
  Then, for every universal model
$(X,T)$ of ${\bf DISP}(\Lambda)_{\mathrm{ec}}$, we have
$\Lambda(X,T)=\Lambda$.
\end{Lemma}
\begin{proof}
Suppose that $(X,T)$ is a universal model of
${\bf DISP}(\Lambda)_{\mathrm{ec}}$.
If $\mu\in M^{\mathrm{e}}(X,T)$, then we have
$(X,\mu,T)\in{\bf DISP}(\Lambda)_{\mathrm{ec}}$. But
since $\mu$ is ergodic,
$(X,\mu,T)\in{\bf DISP}(\Lambda)$ and therefore
$\Lambda(T,\mu)\subset\Lambda$. Taking the union over $\mu$
gives $\Lambda(X,T)\subset\Lambda$.

Conversely,
fix $z\in\Lambda$ and consider the rotation
\[
 R_z:\T\to\T,\qquad w\longmapsto zw,
\]
with normalized Haar measure $m$.
Its ergodic components are rotations on cosets of
$H:=\overline{\langle z\rangle}$.  The eigenvalue group of each
component is $\langle z\rangle\subset\Lambda$; therefore
$(\T,m,R_z)\in{\bf DISP}(\Lambda)_{\mathrm{ec}}$.
On the other hand $z$ is an eigenvalue of $R_z$, with eigenfunction
$w\mapsto w$.  By universality there is $\nu\in M(X,T)$ such that
$(X,\nu,T)$ is isomorphic to $(\T,m,R_z)$.  Consequently
$z\in\Lambda(T,\nu)\subset \Lambda(X,T)$, where the inclusion uses
Lemma~\ref{lem:A1-sigma-spectrum} (that is, the equality of the unions over
all invariant and ergodic measures).
Thus, $\Lambda(X,T)=\Lambda$.
\end{proof}
\par

\begin{proof}[Proof of Theorem~\ref{intro:lambda-model}]
Combine Corollary~\ref{c:Fsigma} with Lemmas~\ref{thm:A1-borel-iff}
and~\ref{lem:A1-sigma-spectrum}.
\end{proof}

\begin{Example}[A Borel subgroup without a universal model]
\label{ex:A1-factorial}
Let
\[
 \Lambda_!:=\{z\in\T:z^{n!}\longrightarrow1\}.
\]
We claim that $\Lambda_!$ is a dense proper $F_{\sigma\delta}$
subgroup of $\T$ which is not sigma-compact. In particular,
${\bf DISP}(\Lambda_!)_{\mathrm{ec}}$ admits no universal model.

{\color{black}
Indeed, since $z\mapsto z^{n!}$ is continuous for every $n$, the
convergence condition defines an $F_{\sigma\delta}$ set.
It is preserved under products and inverses, so $\Lambda_!$
is a subgroup. It contains every root of unity and is therefore dense.}

Taking $a_n=n+2$ in Gabriyelyan's result \cite[Lemma~30]{Gab2015}
gives $u_n=\prod_{k=0}^n a_k=(n+2)!$ and shows that $\Lambda_!$
is not an $F_\sigma$ subset of $\T$, since the index shift leaves
the convergence condition unchanged.
Since a subset of the compact circle is sigma-compact if and only if
it is $F_\sigma$, $\Lambda_!$ is not sigma-compact and in particular
$\Lambda_!\ne\T$.  The assertion about universal
models follows from Theorem~\ref{intro:lambda-model}.
\end{Example}
\par

\begin{Remark} By changing (closed, increasing) $\Lambda_i$ satisfying~\eqref{incr}, we obtain different universal models of $A_{\Lambda}$.
In particular, this is  applied to $\Lambda=\T$  and  $A$.
\end{Remark}

\section{Automorphisms with pure discrete  spectrum}

Let $T$ be
an automorphism of a standard probability space $(X,\mathcal B,\mu)$.
As above, we denote by $\Lambda(T)\subset\Bbb T$ the set of eigenvalues of $T$.
Then $\Lambda(T)$ is a countable subset of $\Bbb T$.
Let $(\widebar X,\widebar \mu)$ stand for the space of ergodic components of $T$.
Write $\Lambda_{\widebar x}(T)$ for the eigenvalues of the component indexed by $\widebar x$.

\begin{Remark}
We note that $\Lambda(T)$ is not necessarily a group.
 However,   if $\lambda\in\Lambda(T)$ then $\lambda^n\in\Lambda(T)$ for each $n\in\Bbb Z$.
Thus, $\Lambda(T)$ is a union of countably many cyclic groups.
\end{Remark}

\begin{Prop}\label{eigen}
Let
$T\in {\bf DISP}$.
Let  $f\in L^2(X,\mu)$  be an  $\mathcal I(T)$-relative eigenfunction, $|f(x)|\in\{0,1\}$ at a.e. $x\in X$,
and $f\circ T=af$
for a
$\mathcal I(T)$-measurable function $a \colon X\to \Bbb T$.
Then $a(x)\in\Lambda(T)$ at a.e. $x\in \text{\rm{supp\,}} f$.
Hence, $\Lambda_{\widebar x}(T)\subset\Lambda(T)$
for a.e. $\widebar x$.
\end{Prop}
\begin{proof}
Denote by $U_T$ the Koopman operator generated by $T$.
Denote by $\sigma_f$ the $U_T$-spectral measure of the vector $f$.
Let $B$ stand for the support of $f$.
For each $n\in\Bbb Z$,
\begin{align*}
\int_\T z^n\,d\sigma_f(z)
  &=\langle U_T^nf,f\rangle=\langle a^nf,f\rangle\\
  &=\int_B a(x)^n\,d\mu(x)
    =\int_\T z^n\,d((1_B\mu)\circ a^{-1})(z).
\end{align*}
Hence, $\sigma_f=(1_{B}\mu)\circ a^{-1}$.
Since $T$ has pure discrete spectrum, $\sigma_f$ is supported on $\Lambda(T)$.
 The first assertion of the proposition follows.
 To prove the second assertion, take the eigenvalue functions \(f_n\) and the corresponding relative eigenfunctions \(F_n\), with \(|F_n|=1\), constructed in the proof of Lemma~\ref{pr:giraf}.
 Applying the first assertion to each \(F_n\), we obtain \(f_n(\bar x)\in\Lambda(T)\) for almost every \(\bar x\).
 By countability, these inclusions hold simultaneously for all \(n\) on a common set of full measure.
 Since the values \((f_n(\bar x))_n\) exhaust \(\Lambda_{\bar x}(T)\), we obtain \(\Lambda_{\bar x}(T)\subseteq\Lambda(T)\) almost everywhere.
\end{proof}

This implies the following corollary.

\begin{Prop}\label{c:m2} Assume that $T\in
{\bf DISP}_{{\rm ec}}$.
Then $T\in
{\bf DISP}$ if and only if the $\mathcal I(T)$-relative eigenfunctions have discrete spectral measures.
 \end{Prop}
\begin{proof}
If \(T\) has pure discrete spectrum, every function in \(L^2(X,\mu)\) has a discrete spectral measure, so the necessary implication is immediate.

Conversely, assume that every \(\mathcal I(T)\)-relative eigenfunction has a discrete spectral measure.
Let \(f\in L^2(X,\mu)\) satisfy
\[
f\circ T=af,
\]
where the function \(a:X\to\mathbb T\) is \(\mathcal I(T)\)-measurable.
The same calculation as in Proposition~\ref{eigen},
yields that
\[
\sigma_f=a_*(|f|^2\mu).
\]
Let \(S\) be the countable set of atoms of \(\sigma_f\). Since \(\sigma_f\) is discrete,
\[
\int_{\{x\colon a(x)\notin S\}}|f|^2\,d\mu=0.
\]
For each \(\lambda\in S\), put
$$
f_\lambda:=1_{\{x\colon a(x)=\lambda\}}f.
$$
The set \(\{x\colon a(x)=\lambda\}\) is \(T\)-invariant, and therefore
$
f_\lambda\circ T=\lambda f_\lambda.
$
Moreover,
\[
\|f_\lambda\|_2^2=\sigma_f(\{\lambda\})>0,
\]
so \(f_\lambda\) is an ordinary eigenfunction of \(T\). These functions have disjoint supports, and
\[
f=\sum_{\lambda\in S}f_\lambda
\quad\text{with convergence in }L^2(X,\mu).
\]
Thus, every relative eigenfunction belongs to the closed linear span of the ordinary eigenfunctions.
By Propositions~\ref{re:mrak} and \ref{p:m1}, the assumption \(T\in{\bf DISP}_{ec}\) implies that the relative eigenfunctions have dense linear span in \(L^2(X,\mu)\). Hence the ordinary eigenfunctions also have dense linear span, proving that \(T\in{\bf DISP}\).
\end{proof}

Of course,  ${\bf DISP}\subset {\bf DISP}_{\text{ec}}$.
Therefore, if $T$ has pure point spectrum,
we can apply Theorem~\ref{discr} about
continuous  algebraic models for transformations from
${\bf DISP}_{\text{ec}}$.
According to this theorem,
there is  a probability $\eta$ on $\Bbb T^\Bbb N\times \Bbb T^\Bbb N$
such that
 $(X,\mu,T)$ is isomorphic to
$( \Bbb T^\Bbb N\times \Bbb T^\Bbb N\times \Bbb T^\Bbb N,\widetilde \eta,A)$.
It follows from the construction of the algebraic model (see the proof of Theorem~\ref{discr}) and Proposition~\ref{eigen} that
$\eta(\Lambda(T)^\Bbb N\times  \Bbb T^\Bbb N)=1$.
Thus, we obtain the following  refinement of Theorem~\ref{discr} for the automorphisms with pure discrete spectrum.

\begin{Prop}\label{katrin}
Let $(X,\mu,T)\in {\bf DISP}$.
Then there is
 a probability  $\eta$ on
$\Lambda(T)^\Bbb N\times \Bbb T^\Bbb N$ such that
 $(X,\mu,T)$ is isomorphic to
$( \Lambda(T)^\Bbb N\times \Bbb T^\Bbb N\times \Bbb T^\Bbb N,\widetilde \eta,A)$,
where
$$
\widetilde\eta=\int_{\Lambda(T)^\Bbb N\times \Bbb T^\Bbb N}\delta_{y,v}\otimes\lambda_{K(y)}\,d\eta(y,v)
$$
\end{Prop}

 This proposition combined with   Proposition \ref{p:faktory?}  imply, in turn, the following result (that has been proved in \cite{Ed} using different methods).

\begin{Cor}\label{pds}
A  transformation $T$ has pure discrete spectrum if and only if there is a probability measure $\nu$ on $\Bbb T$ such that $T$ is isomorphic to a factor of the direct product $I\times R$, where $I$ is the identity on $(\Bbb T,\nu)$ and $R$ is an ergodic transformation with a pure discrete spectrum and $\Lambda(R)$ is the group \rm{gr}($\Lambda(T))$ generated by $\Lambda(T)$.
\end{Cor}

 Let $T_n$ be an ergodic transformation with pure discrete spectrum.
 Let $I_n$ be an identity transformation of a Lebesgue space.
 Then $T:=\bigsqcup_n (I_n\times T_n)$ is  a transformation with pure discrete spectrum and
 $\Lambda(T)=\bigcup_{n}\Lambda(T_n)$.
 It may seem that each transformation with pure discrete spectrum has such a structure.
 That is not true.
 See, e.g,  the example below. 


\begin{Example}\label{e:przyklad1}
 Let
 $
\lambda_n=e^{2\pi i\alpha_n},
$
where \(1,\alpha_1,\alpha_2,\ldots\) are linearly independent over \(\mathbb Q\).
 \textcolor{black}{Let $\Lambda\leq\T$ be the countable subgroup generated by
the elements $\lambda_n$, $n\in\N$.}
 Let $\Omega:=\{0,1\}^\Bbb N$ and $\nu:=\bigotimes_{n\in\Bbb N} (0.5,0.5)$.
 Define a  mapping
 $$
 f \colon \Omega\ni\omega\mapsto f_\omega=(f_\omega(n))_{n
 \in\Bbb N}\in \Bbb T^{\Bbb N}
 $$
  by setting:
  $$
 f_\omega(n):=\lambda_n^{\omega_n},\quad n\in\Bbb N.
 $$
 Of course, $f$ is continuous.
 \textcolor{black}{Let $R_\omega(z)=f_\omega z$ on $\T^{\N}$,
with multiplication taken coordinatewise.}
 Consider a  transformation
 $$
 T \colon \Omega\times \Bbb T^\Bbb N\ni
  (\omega, z)\mapsto (\omega, R_\omega z)\in\Omega\times
  \Bbb T^\Bbb N
 $$
 of $\Omega\times \Bbb T^\Bbb N$.
 Then $T$ is a homeomorphism.
 Denote by $K_\omega$ the compact (monotetic) subgroup of $\Bbb T^\Bbb N$ that is generated by $f_\omega$, i.e.
 \[
K_\omega=\overline{\{f_\omega^k:k\in\mathbb Z\}}.
\]
 Let $\chi_{K_\omega}$ be the Haar measure on $K_\omega$.
We define a probability on $\Omega\times \Bbb T^\Bbb N$ by setting
$$
\mu=\int_\Omega\delta_\omega\otimes\chi_{K_\omega}\,d\nu(\omega).
$$
 Then $\mu$ projects onto $\nu$ and $\mu\circ T=\mu$.
 The dynamical system
 $( \Bbb T^\Bbb N,\chi_{K_\omega}, R_\omega)$
 is ergodic with a pure discrete spectrum and $\Lambda(R_\omega)$
 is a group  generated by the set $\{\lambda_n^{\omega_n}\mid n\in\Bbb N\}$.
 We note that that  $\Lambda(R_\omega)=\Lambda(R_{\omega'})$
 if and only if $\omega=\omega'$.
Therefore, the    ``fiber'' dynamical systems
$( \Bbb T^\Bbb N,\chi_{K_\omega}, R_\omega)$ and
$( \Bbb T^\Bbb N,\chi_{K_{\omega'}}, R_{\omega'})$
are  isomorphic if and only if $\omega=\omega'$.
Hence, for each
measurable mapping   $\Omega\ni\omega\mapsto D_\omega\in\text{Aut}(Z,\kappa)$ and a transformation
$Q\in\text{Aut}(Z,\kappa)$, we have that
$$
\nu(\{\omega\in\Omega\mid D_\omega T_\omega D_\omega ^{-1}=Q\})=0.
$$
Hence, for any subset $A\subset\Omega$ of positive measure and any ergodic transformation
$Q\in\text{Aut}(Z,\kappa)$, the restriction of $T$ to $A\times\Bbb T^\Bbb N$ is not measure theoretically isomorphic to $\text{Id}_A\times Q$.


On the other hand,   $T_\omega$ is a factor of the ergodic transformation
with pure point spectrum $\Lambda$ for each $\omega$.
It follows from Corollary~\ref{pds}
that $T$ has pure point spectrum.


\end{Example}

\section{Topologically generated characteristic classes}

\begin{proof}[Proof of Theorem~\ref{intro:topgen}]
\noindent\textit{(ii).} Put $K=X^{\mathbb N}$ and $R=T^{\times\mathbb N}$. We first note
that $\cf(X,T)$ consists precisely of the factors of systems
$(K,\rho,R)$ with $\rho\in M(K,R)$. Indeed, each such $\rho$ is a
countable joining of its one-coordinate marginals, so every such
factor belongs to $\cf(X,T)$. Conversely, the family of these
factors contains every $(X,\nu,T)$ with $\nu\in M(X,T)$, by using the
diagonal embedding of $X$ in $K$, and is closed under factors.
To see closure under countable joinings, disintegrate each source
measure over its factor and integrate the product of the conditional
measures against the joining of the factors. This lifts the joining
to an invariant measure on $(K^{\mathbb N},R^{\times\mathbb N})$.
Reindexing the coordinates identifies this system with $(K,R)$.

Let $(Y,\nu,S)\in\cf(X,T)$. Choose $\rho\in M(K,R)$ and a factor map
$p:(K,\rho,R)\to(Y,\nu,S)$. Disintegrate $\rho$ over $p$ as
\[
\rho=\int_Y \rho_y\,d\nu(y).
\]
On an $S$-invariant conull Borel subset of $Y$, we have
$p_*\rho_y=\delta_y$ and $\rho_{Sy}=R_*\rho_y$, by the defining
properties and uniqueness of disintegration. Hence
$\pi:y\mapsto \rho_y$ is Borel, injective and equivariant on that set.
It gives an isomorphism between $(Y,\nu,S)$ and
$(M(K),\pi_*\nu,R_*)$.

Conversely, let $\eta\in M(M(K),R_*)$ and define
\[
\Lambda=\int_{M(K)}\omega^{\otimes\mathbb N}\,d\eta(\omega).
\]
Since $(R^{\times\mathbb N})_*(\omega^{\otimes\mathbb N})
=(R_*\omega)^{\otimes\mathbb N}$, the measure $\Lambda$ is
$R^{\times\mathbb N}$-invariant. Thus
$(K^{\mathbb N},\Lambda,R^{\times\mathbb N})$ belongs to $\cf(X,T)$
by the same reindexing.

For $z=(z_i)_{i\geq 1}\in K^{\mathbb N}$, put
\[
D_N(z)=\frac{1}{N}\sum_{i=1}^N\delta_{z_i}.
\]
Let $D$ be the set on which $(D_N(z))$ converges in the
weak-$*$ topology. The Cauchy criterion shows that $D$ is Borel,
and the limit map $f(z)=\lim_{N\to\infty}D_N(z)$ is Borel on $D$.
For each $\omega\in M(K)$, the strong law of large numbers applied to
a countable dense subset of $C(K,\mathbb R)$ shows that
$\omega^{\otimes\mathbb N}(D)=1$ and
$f_*(\omega^{\otimes\mathbb N})=\delta_\omega$.
Integrating these identities gives $\Lambda(D)=1$ and
$f_*\Lambda=\eta$. Moreover,
\[
D_N(R^{\times\mathbb N}z)=R_*D_N(z).
\]
Since $R_*$ is a homeomorphism, $D$ is invariant and passing to the
limit gives $f\circ R^{\times\mathbb N}=R_*\circ f$ on $D$.
Thus $(M(K),\eta,R_*)$ is a factor of
$(K^{\mathbb N},\Lambda,R^{\times\mathbb N})$ and belongs to
$\cf(X,T)$.

\par\medskip
\noindent\textit{(i).}
If $(X,T)$ is a universal model for $\cf$,
then every invariant measure on $(X,T)$
yields a member of $\cf$, and every member
of $\cf$ is realized by such a measure.
Consequently, $\cf=\cf(X,T)$.
The converse follows from (ii).

{\color{black}
If $\cf$ is nontrivial and topologically generated, then (ii)
gives a universal model, so $\cf=\cf_{\rm ec}$ by
Theorem~\ref{intro:obstructions}(i).
\par}

\par\medskip
{\color{black}
\noindent\textit{(iii).}
The variational principle gives zero entropy
for every invariant measure on $(X,T)$.
Since zero entropy is preserved under factors and
countable joinings, $\cf(X,T)\subseteq{\bf ZE}$.
Equality would give a universal model for ${\bf ZE}$
by (ii), contrary to Serafin's theorem~\cite{Se}.
\par}

\medskip
{\noindent\textit{\textcolor{black}{(iv).}}
Put
\[
Y=\prod_{n\geq1}X_n,\qquad
S=\prod_{n\geq1}T_n,\qquad
\mathcal G=\bigvee_{n\geq1}\cf(X_n,T_n).
\]
Every $\rho\in M(Y,S)$ is a countable
joining of its marginals, each of which
belongs to the corresponding class $\cf(X_n,T_n)$.
Hence $\cf(Y,S)\subseteq\mathcal G$.

Conversely, fix $n\geq1$ and
$\nu\in M(X_n,T_n)$.
Choose $\xi_m\in M(X_m,T_m)$ for each $m\ne n$
and put $\xi_n=\nu$.
The product measure
\[
\bigotimes_{m\geq1}\xi_m
\]
is $S$-invariant, and $(X_n,\nu,T_n)$
is a factor of the resulting system on $Y$.
Hence $\cf(X_n,T_n)\subseteq\cf(Y,S)$ for every $n$.
Thus $\mathcal G\subseteq\cf(Y,S)$,
which proves the equality.
The final assertion follows from (i).
\par}
\end{proof}

\begin{Remark}
The second part of the proof of
Theorem~\ref{intro:topgen}(ii) can also be deduced
from Proposition~4 in \cite{Gl-Le-We}.
Indeed, writing $K=X^{\mathbb N}$ and
$R=T^{\times\mathbb N}$, each $\eta\in M(M(K),R_*)$
defines a quasi-factor of $(K,\overline\eta,R)$,
where
\[
\overline\eta=\int_{M(K)}\omega\,d\eta(\omega)
\]
is the barycenter of $\eta$.
By the aforementioned proposition, this quasi-factor
is a factor of a countable self-joining of
$(K,\overline\eta,R)$.
\end{Remark}

\begin{Remark}
Countability cannot be omitted in the closure assertion
of {\color{black}Theorem~\ref{intro:topgen}(iv)}.
Indeed, consider the subgroup
\[
\Lambda_!=\{z\in\T:z^{n!}\to1\},
\]
which is not sigma-compact by
Example~\ref{ex:A1-factorial}.

{\color{black}
Let $E$ be the set of elements of infinite order in $\Lambda_!$.
It is nonempty, since $\Lambda_!$ is uncountable and the roots
of unity form a countable set. For each $z\in E$, let $R_z(w)=zw$
on $(\T,\la_\T)$.}
By {\color{black}Corollary~\ref{intro:generated}},
each $\cf(R_z)$ admits a universal model.
However, the characteristic class
\[
\cf=\bigvee_{z\in\textcolor{black}{E}}
\cf(R_z)
\]
has point spectrum $\Lambda(\cf)=\Lambda_!$:
one inclusion follows from
$\cf\subseteq\mathbf{DISP}(\Lambda_!)_{\rm ec}$,
and the other from {\color{black}the fact that $E$ generates $\Lambda_!$.
Indeed, if $w\in E$ and $z\in\Lambda_!$ has finite order, then
$zw\in E$ and $z=(zw)w^{-1}$.}
Consequently, $\cf$ has no universal model
by Theorem~\ref{intro:obstructions}(iii).
\end{Remark}

{\color{black}
\begin{proof}[Proof of Corollary~\ref{intro:generated}]
The unique invariant measure of $(X,T)$ realizes $R$,
so $\cf(X,T)=\cf(R)$.
The universal model assertion now follows from
Theorem~\ref{intro:topgen}(ii).
\end{proof}
\par}

%

\begin{Remark}\label{rem:compact-group-topgen}
Let $K$ be a nontrivial compact metrizable
group, $R$ a continuous group automorphism,
and $\la_K$ the Haar measure.
By Lemma~\ref{lem:haar-randomization},
every system $(K,\nu,R)$,
$\nu\in M(K,R)$, belongs to
$\cf((K,\la_K,R))$.
Consequently,
\[
\cf((K,\la_K,R))=\cf{(K,R)}.
\]
By Theorem~\ref{intro:topgen}(ii),
this characteristic class admits a
universal model, regardless of whether
$(K,\la_K,R)$ is ergodic.
In particular, it is an ec-class by
Theorem~\ref{intro:obstructions}(i).
\end{Remark}

We record some closure properties of the family of universal models.
Write $\mathrm{UM}(\cf)$ for the family of universal topological models of
$\cf$, and recall that $\mathcal C_{\cf}$ consists of the topological
systems all of whose invariant measures yield systems in $\cf$.

\begin{Prop}\label{prop:UM-closure}
Let $\cf$ be a nontrivial characteristic class admitting a universal model.
Then $\mathrm{UM}(\cf)$ is closed under the following constructions:
\begin{enumerate}[(i)]
\item nonempty finite and countable Cartesian products;
\item products with a system in $\mathcal C_{\cf}$ having a fixed point;
      in particular, products with $(K,\mathrm{Id})$ for any nonempty
      compact metric space $K$;
\item passage from $(X,T)$ to $(M(X),T_*)$;
\item quotients $(X^r/G,\overline{T^{\times r}})$, where
      $G\leq\mathfrak S_r$ acts by coordinate permutations, and finite
      hyperspaces
      $\mathcal K_{\leq r}(X)=\{A\subset X:1\leq |A|\leq r\}$
      with the Vietoris topology and the induced action, $r\geq1$;
\item finite disjoint unions, one-point compactifications of countable
      disjoint unions (with the added fixed point).
\end{enumerate}
\end{Prop}

\begin{proof}
Every universal model has a fixed point, since it realizes the one-point
automorphism. Membership in $\mathcal C_{\cf}$ passes to closed invariant
subsystems, topological factors and countable products: invariant measures
on a factor have invariant lifts, obtained by averaging a lift, and a
measure on a product is a joining of its marginals. Moreover, a system in
$\mathcal C_{\cf}$ containing a universal model as a closed invariant
subsystem is itself universal.

Thus (i)--(ii) follow by retaining one universal factor and fixing the other
coordinates.
For (iii), the Dirac embedding $x\mapsto\delta_x$
and the embedding induced by the diagonal map
$X\to X^{\mathbb N}$ yield
\[
\mathcal F(X,T)
\subseteq \mathcal F(M(X),T_*)
\subseteq
\mathcal F(M(X^{\mathbb N}),
          (T^{\times\mathbb N})_*).
\]
By Theorem~\ref{intro:topgen}(ii), the last class equals
$\mathcal F(X,T)$, so both inclusions are equalities.
Since $(X,T)$ is a universal model for $\mathcal F$,
the Dirac embedding also ensures that
$(M(X),T_*)$ is a universal model for
$\mathcal F$.

For (iv), both constructions are topological factors of $X^r$ and contain
a copy of $X$, given by the diagonal or by $x\mapsto\{x\}$.

For (v), Theorem~\ref{intro:obstructions} gives $\cf=\cf_{\mathrm{ec}}$. Every ergodic invariant
measure on a disjoint union or its one-point compactification is supported
on one component or on the added fixed point, so these compact systems
belong to $\mathcal C_{\cf}$ and retain the original models.
\end{proof}

\section{An explicit universal model for the characteristic class generated by an MSJ automorphism}\label{secMSJ}

Assume that $T\in {\rm Aut}\xbm$ is an MSJ automorphism.
This means that $T$ is ergodic and
 for every $k\ge 2$, and each $\nu\in J^e_k(T)$, there exists a partition of
the coordinate set of \(X^{k}\)
 into independent blocks, such that $\nu$ splits into the direct product of the projections on these blocks
\(\nu =\nu _{1}\otimes  \dots \otimes \nu _{m}\)
and each
factor measure \(\nu _{i}\) is off-diagonal, i.e. the image of $\mu$ under the mapping
$X\ni x\mapsto
(x, T^{j_{1}}x,\dots ,T^{j_{r-1}}x)\in X^r$
for some integers \(j_1, \dots, j_{r-1}\).

Our standing assumption is  that $\mu$ is nonatomic.
This implies that $T$ is weakly mixing.
We are interested in properties of the  infinite Cartesian product $T^{\times\infty}$ of $T$.

\subsection{Characteristic class for simple automorphisms}
Recall that, following \cite{Ka-Ku-Le-Ru}, given an automorphism $T$, the smallest characteristic class $\cf(T)$ containing $T$ consists of all factors of all infinite self-joinings of $T$.

Assume that $T\in{\rm Aut}\xbm$ is a simple automorphism\footnote{The definition of simplicity is similar to the MSJ property with the difference that instead of off-diagonal measures, we consider images of $\mu$ under the maps
$x\mapsto (x,S_1x,S_2x,\ldots, S_{r-1})\in X^r$, where all $S_j$ are in the centralizer $C(T)$ of $T$.}(\cite{Ju-Ru}, \cite{Ve}). We recall that all ergodic discrete spectrum are simple. However, if a simple automorphism has no purely discrete spectrum, it has to be weakly mixing.

\begin{Prop}\label{p:simfac} Assume that $T$ is simple and weakly mixing\footnote{If $T$ is ergodic and has discrete spectrum then, by Corollary~\ref{pds}, $\cf(T)$ consists of all factors of $({\rm Id}_{[0,1]}\times T, \textcolor{black}{\Leb}\times \mu)$.}. Then $\cf(T)$ is equal to the family of all factors of the automorphism ${\rm Id}_{[0,1]}\times T^{\times\infty}$ considered on
 $([0,1]\times X^\infty,\textcolor{black}{\Leb}\otimes\mu^{\otimes \infty})$.
\end{Prop}
\begin{proof} Note that ${\rm Id}_{[0,1]}\in\cf(T)$ (as each non-trivial characteristic class contains all identities \cite{Ka-Ku-Le-Ru}), and $T^{\times \infty}$ is also in $\cf(T)$. Hence, ${\rm Id}_{[0,1]}\times T^{\times \infty}\in \cf(T)$ and therefore all factors of ${\rm Id}_{[0,1]}\times T^{\times \infty}$ belong to $\cf(T)$.

Let now $R\in\cf(T)$, where $R\in{\rm Aut}\zdk$. Since $\cf(T)$ consists of all factors of infinite self-joinings of $T$, up to isomorphism, we have
$$
\cd\subset (\cb^{\otimes\infty},\la), \text{ where }\la\in J_\infty(T).$$
Let $\la=\int_{J^e_\infty(T)}\rho\,dQ(\rho)$ be the ergodic decomposition of $\la$. Then
\beq\label{jm18}
\la|_{\cd}=\int_{J^e_\infty(T)}\rho|_{\cd}\,dQ(\rho).\eeq
Here, $\rho|_{\cd}$ represents a factor of the ergodic automorphism $(T^{\times \infty},\rho)$. By the simplicity of $T$, it follows that $(T^{\times \infty},\rho)$ is a factor of $(T^{\times \infty},\mu^{\ot\infty})$. By
Corollary~\ref{p:random-factor?} and \eqref{jm18}, it follows that $R$ (identified with $\la|_{\cd}$) is a factor of $Id_{[0,1]}\times T^{\times \infty},\textcolor{black}{\Leb}\otimes \mu^{\otimes\infty})$.
\end{proof}

\subsection{\texorpdfstring{Compact subgroups of the centralizer $C(T^{\times\infty})$ of $T^{\times\infty}$}{Compact subgroups of the centralizer of the infinite power of T}}

Let $D$
be a countable (or finite) set.
Denote by $\Sigma(D)$ the group of all permutations of $D$.
Endow $\Sigma(D)$ with the natural Polish topology of pointwise convergence.
Then $\Sigma(D)$ is a Polish 0-dimensional group acting continuously on $D$.
Fix a discrete countable torsion free group $G$.
Then $\Sigma(D)$ acts naturally on $G^D$ by permutation of coordinates.
Denote by $G^D\rtimes\Sigma(D)$ the corresponding semidirect product.
We remind that the multiplication law in $G^D\rtimes\Sigma(D)$
is given by the formula:
$$
(h,\alpha)(l,\beta):=(h\cdot (l\circ\alpha^{-1}), \alpha\beta),\quad\text{for all $h,l
\in G^D$ and  $\alpha,\beta\in\Sigma(D)$.}
$$
Let $p\colon G^D\rtimes\Sigma(D)\to\Sigma(D)$ stand for the canonical projection.

Fix a compact subgroup $K$ of $G^D\rtimes\Sigma(D)$.
Then $p(K)$ is a compact subgroup of $\Sigma(D)$.
Consider the finest   partition  $D=\bigsqcup_iD_i$ of $D$ into  $p(K)$-invariant subsets $D_i$.
In other words, each $D_i$ is a $p(K)$-orbit.
Since $p(K)$ is compact, $D_i$ is finite for each $i$.
Then
$p(K)\subset\bigotimes_i\Sigma(D_i)$.
Denote by $p_i$
the projection of $p(K)$ to $\Sigma(D_i)$.
Let $K_i:=p_i(p(K))$.
Then
\begin{itemize}
\item
$K_i$ is a transitive group of permutations on $D_i$ for each $i$ and
\item
$p(K)\subset\bigotimes_iK_i$.
\end{itemize}
Since $G^D\rtimes\big(\bigotimes_iK_i\big)=\bigotimes_i(G^{D_i}\rtimes K_i)$,
we obtain that
$$
K\subset\bigotimes_i \big(G^{D_i}\rtimes K_i\big).
$$
Let \(q_i\) denote the projection of $K$ onto \(G^{D_i}\rtimes K_i\).
We  put \(H_i:=q_i(K)\).
Since \(D_i\) and \(K_i\) are finite and \(G\) is discrete, \(G^{D_i}\rtimes K_i\) is discrete.
Hence, the compact subgroup \(H_i\)  of \(G^{D_i}\rtimes K_i\) is finite.
The kernel of the projection \(H_i\to K_i\) is a finite subgroup of the
torsion-free group \(G^{D_i}\), so the kernel  is trivial.
This projection is also surjective. Consequently, there is a unique function \(l_i:K_i\to G^{D_i}\) such that
$$
H_i=\{(l_i(k),k):k\in K_i\}.
$$
Since \(H_i\) is a subgroup, \(l_i\) satisfies
$$
l_i(kh)=l_i(k)\bigl(l_i(h)\circ k^{-1}\bigr).
$$
Therefore,
$$
K\subset\prod_i\{(l_i(k),k):k\in K_i\}.
$$

\begin{Example}
Given $d\in\Bbb N$, let
 $D:=\{1,\dots,d\}$ and let $\sigma$ stand for the cycle $(1,\dots, d)$.
Denote by $\Sigma$ the (finite, cyclic) group generated by $\sigma$.
It is clear that a skew homomorphism  $l\colon \Sigma\to G^D$ is completely determined by
a single value $l(\sigma)\in G^D$.
This value is a sequence $l(\sigma)[i]\in G$, $i\in D$.
Since
$$
1=l(\text{id})=l(\sigma^d)=l(\sigma)\cdot (l(\sigma)\circ\sigma^{-1})\cdot\ldots\cdot (l(\sigma)\circ\sigma^{-d+1}),
$$
 we obtain that   $l(\sigma)[d]\cdots l(\sigma)[1]=1$.
Conversely,\footnote{Use an obvious observation that $s_1\cdots s_d=1$ in $G$ implies $s_ds_1\cdots s_{d-1}=1$.} each sequence $a:=(a[i])_{i\in D}$ of $G$-elements such that $a[d]\cdots a[1]=1$ determines a unique skew homomorphism  $l\colon \Sigma\to G^D$ such that
$l(\sigma)=a$.

\end{Example}

Thus, we have proved the following proposition.

\begin{Prop}\label{structure of subgroups} For each compact subgroup $K$ of $ G^D\rtimes\Sigma(D)$, there exist
a partition $D=\bigsqcup_{i}D_i$ of $D$ into finite subsets $D_i$, transitive subgroups $K_i\subset\Sigma(D_i)$ and skew homomorphisms $l_i\colon K_i\to G^{D_i}$
such that $$
K\subset \bigotimes_{i} \{(l_i(k),k)\colon k\in K_i\}.
$$
If $p$ is the natural projection $K\to\Sigma(D)$ and $p_i$ is the natural projection $\bigotimes_i\Sigma(D_i)\to \Sigma(D_i)$ then
 $K_i=p_i\circ p(K)$ for each $i$.

\end{Prop}

Suppose that $(X,\mathcal B,\mu, T)$ is a measure preserving system with MSJ.
Consider the infinite product $(X^\Bbb N,\mu^{\otimes \Bbb N}, T^{\times\infty})$.
Then the Polish group $\Bbb Z^\Bbb N\rtimes \Sigma(\Bbb N)$ embeds naturally into the centralizer $C(T^{\times\infty})$ of $T^{\times\infty}$: for each $x=(x_n)_{n\in N}\in X^\Bbb N$, $k=(k_n)_{n\in \Bbb N}\in\Bbb Z^\Bbb N$, $\sigma\in \Sigma(\Bbb N)$ and $m\in\Bbb N$,
\begin{equation}\label{action}
\big((k,\sigma)x\big)_m:= T^{k_m}x_{\sigma^{-1}(m)}.
\end{equation}
Moreover, this embedding is a topological isomorphism of  $\Bbb Z^\Bbb N\rtimes \Sigma(\Bbb N)$ onto its image furnished with the weak-$\ast$ topology.
It was shown in \cite{Rud} that 
this image equals the entire $C(T^{\times\infty})$.

\subsection{Semisimplicity and factors of the infinite power of MSJ automorphisms}
The notion of semisimplicity has been introduced in \cite{Ju-Le-Me}.
An ergodic automorphism $S$ acting on $\ycn$ is called {\it semisimple} if for each self-joining $\rho\in J_2^e(S)$, the two factor mappings $(Y\times Y,\rho,S\times S)\to (Y,\nu,S)$ are relatively weakly mixing.\footnote{\label{f:relp}Recall that given  an ergodic automorphism $R$ of $\zdk$ with a factor $\ce\subset\cd$ and the (corresponding to $\ce$) disintegration $\kappa=\int_{\widebar Z}\kappa_{\widebar{z}}\,d\widebar\kappa(\widebar z)$ of $\kappa$,
we say that $R$ is {\em relatively weakly mixing over} $\ce$   if the measure
$$
\kappa\otimes_{\ce}\kappa:=\int_{\widebar Z} \kappa_{\widebar z}\otimes\kappa_{\widebar z}\,d\widebar\kappa(\widebar z)
$$
is $(R\times R)$-ergodic.
}

\begin{Lemma}\label{l:msj1}
If $T$ has MSJ, then $(T^{\times\infty},\mu^{\otimes\N})$ is semisimple.
 \end{Lemma}
\begin{proof} Let $\la\in J^e_2(T^{\times\infty})$. It follows from  the definition of MSJ that
 there exist a subset $P\subset\N$, a one-to-one mapping $\sigma\colon P\to \Bbb N$ and
 a mapping $l\colon P\to\Bbb Z$ such that for all subsets $A=\prod_{i\in\Bbb N} A_i\subset X^{\Bbb N}$ and
 $B=\prod_{i\in\Bbb N} B_i\subset X^\Bbb N$ such that $A_i=B_i=X$ eventually in $i$,
 \beq\label{2-joi}
 \la(A\times B)=\Pi_{i\not\in P}\mu(A_i)\cdot \Pi_{i\in P}\mu(A_i\cap T^{l(i)}B_{\sigma(i)})\cdot \Pi_{i\not\in\sigma(P)}\mu(B_i).
 \eeq
 Disintegrating $\lambda$ with respect to the projection  $\pi_1\colon X^{\Bbb N}\times X^{\Bbb N}\to X^{\Bbb N}$ to the first coordinate,
 we obtain that
 $$
 \begin{aligned}
 \lambda&=\int_{X^{\Bbb N}}\delta_{x}\otimes \bigotimes_{j\in\Bbb N}\eta_{j,x}\,d\mu^{\otimes\N}(x),
 \end{aligned}
 $$
 where
 $$
\eta_{j,x}=
\begin{cases}
\delta_{\,T^{-l(\sigma^{-1}(j))}x_{\sigma^{-1}(j)}},
&j\in\sigma(P),\\[2mm]
\mu,&j\notin\sigma(P).
\end{cases}
$$
 Of course, we have  assumed  here that $x=(x_i)_{i\in \Bbb N}\in X^{\Bbb N}$.
Consider the mapping
$$
 \tau\colon X^{\Bbb N}\times X^{\Bbb N}\ni(x,y)\mapsto (x, (y_i)_{i\in\Bbb N\setminus\sigma(P)})\in X^{\Bbb N}\times X^{\Bbb N\setminus\sigma(P)}.
 $$
Then $\tau$ is an isomorphism of the dynamical system
$(X^{\Bbb N}\times X^{\Bbb N},\lambda, T^{\times\infty}\times T^{\times\infty})$ with the direct product
$(X^{\Bbb N},\mu^{\otimes\Bbb N}, T^{\times\infty}) \otimes (X^{\Bbb N\setminus\sigma(P)},\mu^{\otimes( \Bbb N\setminus\sigma(P))}, T^{\times(\Bbb N\setminus\sigma(P))})$
such that $\pi_1\circ\tau^{-1}$ is the projection of this direct product onto the first
coordinate.
 Since $T$ is weakly mixing, it follows that $\pi_1$ is relatively weakly mixing.
 In a similar way one can show that $\pi_2$ (i.e.\ the projection to the second coordinate in $X^\Bbb N\times X^{\Bbb N}$) is relatively weakly mixing.
\end{proof}

\begin{Lemma}\label{l:msj2}Let $T$ be an MSJ automorphism and let $\ca\subset\cb(X^{\N})$ be a factor such that $(T^{\times\infty},\mu^{\otimes\N})$ is relatively weakly mixing over $\ca$. Then, there exists $P\subset \N$ such that (up to a natural identification) $\ca=\cb(X^P)$.
\end{Lemma}
\begin{proof} Consider the $\mathcal A$-relatively independent product
$\la= \mu^{\otimes\N}\ot_{\ca}\mu^{\otimes\N}\in J^e_2(T^{\times\infty})$, cf.\ Footnote~\ref{f:relp}.
Let $\cb_1(\la)$ denote the largest factor of $\cb(X^{\N})\ot\{\emptyset,X^\infty\}$ identified with a factor $\cb_2(\la)$ ``sitting'' on the second coordinate
$\{\emptyset,X^\infty\}\ot \cb(X^{\N})$.
In view of a general property of the relative product (see, e.g.\ \cite{Le-Pa}):
$$
\cb_1(\mu^{\ot\Bbb N}\ot_{\ca}\mu^{\ot\Bbb N})=\ca=
\cb_2(\mu^{\ot\Bbb N}\ot_{\ca}\mu^{\ot\Bbb N})  \mod\la,
$$
that is, the  Markov operator $\Phi_\lambda\colon L^2(X^\Bbb N,\mu^{\otimes\Bbb N})\to
L^2(X^\Bbb N,\mu^{\otimes\Bbb N})$ corresponding to $\lambda$ is isometric only on the elements of $L^2(\ca)$.
Moreover, $\Phi_\lambda f=f$ for each $f\in L^2(\ca)$.

On the other hand, as $T$ has MSJ, $\lambda$ is of the form (\ref{2-joi}).
It follows from~(\ref{2-joi}) that $\cb_1(\la)=\mathcal B^{\otimes P}$,
$\cb_2(\la)=\mathcal B^{\otimes \sigma(P)}$
and
$$
\Phi_\lambda\Bigg(\bigotimes_{i\in P}f_i\Bigg)=\bigotimes_{i\in \sigma(P)}f_{\sigma^{-1}(i)}\circ T^{l(\sigma^{-1}(i))}
$$
 for all $f_i\in L^2(X,\mu)$\footnote{It is assumed that all but finitely many $f_i$ in the tensor product equal $1$.}.
Therefore, $\sigma(P)=P$, $\sigma(i)=i$  and $l(i)=0$ for each $i\in P$.
The result follows.
\end{proof}

Given a  factor $\ca\subset \cb(X^\Bbb N)$ of $T^{\times\infty}$, there exists the smallest factor $\widehat{\ca}$ of $T^{\times\infty}$ such that $\widehat{\ca}\supset\ca$ and
$T^\infty$ is $\widehat{\ca}$-relatively weakly mixing \cite{Ju-Le-Me}.
By Lemma~\ref{l:msj2},
$\widehat{\ca}=\cb(X^{P})$ for some subset $P=P(\ca)\subset \N$.
 We note that $P$ is the smallest subset of $\Bbb N$ such  that
 ${\ca}\subset (\bigotimes_{i\in P}{\mathcal B})\otimes\{\emptyset, X^{\Bbb N\setminus P}\}$.
 We can now apply the main result of \cite{Ju-Le-Me} about  the  factors of semisimple automorphisms
 (a generalization of  the Veech theorem \cite{Ve} and \cite{Ju-Ru}) to obtain a full description for the factors
 of $(T^{\times\infty},\mu^{\ot\N})$.

\begin{Prop}\label{p:msj1} Let $T$ be an MSJ automorphism. Let $\ca\subset \cb(X^\infty)$ be a factor of $T^{\times\infty}$.
Then there exists a subset $F=F(\ca)\subset\N$ and a compact subgroup $K={K}(\ca)\subset C(T^{\times F},\mu^{\otimes F})$ such that $\ca$ is the sigma-algebra $\mathcal I( K)$ of subsets fixed by all elements of ${K}$.
\end{Prop}


\subsection{The characteristic class generated by an MSJ automorphism.
Proof of Theorem \ref{intro:msj}}\label{subs:MSJ}


As above,  the dynamical system  $(X,\mu,T)$ has  the MSJ property and $\mu$ is continuous (hence, $T$ is weakly mixing).
By the Jewett-Krieger theorem, we can assume that $T$ is a uniquely ergodic homeomorphism acting on a compact metric space $X$ and $\mu$ is the unique $T$-invariant probability
measure on $X$.
Then $T$ has no periodic orbits.

Denote by $\mathcal R$ the set of all triplets $(D,K,l)$, where $D$ is a non-empty finite subset of $\Bbb N$, $K$ is a transitive subgroup of $\Sigma(D)$ and $l\colon K\to \Bbb Z^D$ is a skew homomorphism. {\color{black}
Thus
\[
l(\sigma\tau)=l(\sigma)+l(\tau)\circ\sigma^{-1}
\qquad(\sigma,\tau\in K).
\]}
Of course, $\mathcal R$ is countable.
Given $(D,K,l)\in \mathcal R$, we let
$$
C_{D,K,l}:=\{(l(\sigma), \sigma)\colon \sigma\in K\}.
$$
Then $C_{D,K,l}$ is a subgroup of $\Bbb Z^D\rtimes K$.
This subgroup acts continuously on $X^D$ by the formula
\beq\label{mavpa}
(l(\sigma), \sigma)(x_d)_{d\in D}:=(T^{l(\sigma)_d}x_{\sigma^{-1}(d)})_{d\in D}\quad\text{for each $(x_d)_{d\in D}\in X^D$}.
\eeq

Denote by $\mathcal R\mathcal R$ the set of all pairs $P=((D_n,K_n,l_n)_{n=1}^N, H)$ consisting of a finite sequence of triplets $(D_n,K_n,l_n)\in\mathcal R$ and a
subgroup $H\subset \bigotimes_{n=1}^NC_{D_n,K_n,l_n}$
such that the projection of $H$ to the second coordinate of the $n$-th marginal
is $K_n$ for each $n$.
Of course, $H$ acts continuously on $\bigotimes_{n=1}^N X^{D_n}$ (see (\ref{mavpa})).
This action commutes with the homeomorphism $\bigotimes_{n=1}^N T^{\times D_n}$.
Let
$$
Y_P:=\bigg(\bigotimes_{n=1}^N X^{D_n}\bigg)/H
$$
stand for  the corresponding quotient space, i.e. the space of $H$-orbits furnished with the quotient topology.
Let $\pi_{P}\colon \bigotimes_{n=1}^N X^{D_n}\to Y_{P}$ denote the corresponding projection.
Then $Y_{P}$ is a compact metric space, $\pi_{P}$ is continuous and there exists a homeomorphism $S_{P}$ of
$Y_{P}$ such that
 $$
 \pi_P\circ \bigotimes_{n=1}^NT^{\times D_n}= S_{P}\circ \pi_P.
 $$
Let
$$
Y:=\bigotimes_{P\in\mathcal R\mathcal R}(Y_P\sqcup\{*\}).
$$
Endow $Y$  with the product topology.
 Then $Y$ is a compact metric space.
 Given $P\in\mathcal R\mathcal R
 $, we extend $S_{P}$ to a homeomorphism of $Y_{P}\sqcup \{*\}$ by setting
 $S_{P}*:=*$.
 Let
 $$
 S:=\bigotimes_{P\in \mathcal R\mathcal R}S_{P}.
 $$
 Then $S$ is a homeomorphism of $Y$.
 It has a unique fixed point.
 All other points have infinite orbits.
 Hence, $S$ has a unique one-atomic invariant measure.
 It is ergodic.
 All the other ergodic  invariant measures are continuous.

We first show that
 the ergodic systems realized by invariant measures on \(Y\) are, up to isomorphism, exactly the factors of \((X^{\mathbb N},\mu^{\otimes\mathbb N},T^{\times\mathbb N})\).

\begin{Prop}\label{ergodic case}
\begin{enumerate}[(i)]
\item
For each factor $\mathcal A$  of  $(X^\Bbb N,\mu^{\otimes \Bbb N},T^{\times\infty})$
there is an $S$-invariant measure $\alpha$ on $Y$ such that the dynamical system
$(Y,\alpha, S)$ is isomorphic to $T^{\times\infty}|_{\mathcal A}$.
\item
For each ergodic $S$-invariant measure $\beta$ on $Y$, the system
$(Y,\beta, S)$ is isomorphic to a factor of $(X^\Bbb N,\mu^{\otimes \Bbb N},T^{\times\infty})$.

\end{enumerate}
\end{Prop}
\begin{proof}
\noindent\textit{(i).}
The unique one-atomic $S$-invariant measure on $Y$ realizes the trivial factor.
Suppose now that $\mathcal A$ is nontrivial.
 It follows from Propositions~\ref{p:msj1}, \ref{structure of subgroups}  and \cite{Rud} that there exists
 a countable (or finite) sequence $(D_n,K_n,l_n)\in \mathcal R$
 and a compact subgroup $H\subset \bigotimes_n C_{D_n,K_n,l_n}$
 such that $\mathcal A$ is isomorphic to   the factor $\mathcal I(H)$
 of the product system $\bigotimes_n(X^{D_n}, \mu^{\otimes D_n}, T^{\times D_n})$.
 We remind that  $H$ (and the entire $\bigotimes_n C_{D_n,K_n,l_n}$) is contained in the centralizer of  $\bigotimes_n T^{\times D_n}$.
 If the sequence is finite, of length $M$, let
 $$
 P=((D_n,K_n,l_n)_{n=1}^{M},H).
 $$
 Put the image of \(\bigotimes_{n=1}^{M}\mu^{\otimes D_n}\) under \(\pi_P\) on the $P$-coordinate of $Y$ and $\delta_*$ on every other coordinate.
 This gives the required measure $\alpha$.
  We therefore assume below that the sequence  $(D_n,K_n,l_n)$ is infinite.

 Given $N$, we denote by $H_N$ the image of $H$ in $\bigotimes_{n=1}^N C_{D_n,K_n,l_n}$
 along the natural projection
 $$
 \bigotimes_{n} C_{D_n,K_n,l_n}\to \bigotimes_{n=1}^N C_{D_n,K_n,l_n}.
 $$
 Then  the pair
 $$
 P_N:=((D_n,K_n,l_n)_{n=1}^N, H_N)
 $$
  belongs to $\mathcal R\mathcal R$.
 We let $\xi_{P_N}:=\bigotimes_{n=1}^N\big(\mu^{\otimes D_n}\big)\circ\pi_{P_N}^{-1}$.
Then we obtain an ``inverse'' sequence
$$
(Y_{P_1},\xi_{P_1}, S_{P_1})\leftarrow (Y_{P_2},\xi_{P_2}, S_{P_2})\leftarrow\cdots
$$
of measure preserving dynamical systems.
All the arrows are equivariant mappings.
Hence, the inverse  limit $(\widetilde Y,\widetilde\xi, \widetilde S)$  of this sequence is well defined.
 Of course, $(Y_{P_N},\xi_{P_N}, S_{P_N})$
 is isomorphic to $\mathcal I(H_N)$ of the product system $\bigotimes_{n=1}^N(X^{D_n}, \mu^{\otimes D_n}, T^{\times D_n})$ for each $N$.
Hence, $(\widetilde Y,\widetilde\xi, \widetilde S)$ is isomorphic to $\mathcal I(H)$ and, hence, to $\mathcal A$.

To define a measure on $Y$, we first note that
the inverse  limit $\widetilde Y$ of compact spaces $Y_{P_N}$ embeds canonically into the Cartesian product
$\bigotimes_N Y_{P_N}$.
We use this embedding to transfer the measure $\widetilde\xi$ to $\bigotimes_N Y_{P_N}$.
Thus, we obtain an $\bigotimes_N S_{P_N}$-invariant probability measure on $\bigotimes_N Y_{P_N}$.
In turn, $\bigotimes_N Y_{P_N}$ embeds  naturally  into  $\bigotimes_N (Y_{P_N}\sqcup\{*\})$
as an $\bigotimes_N S_{P_N}$-invariant compact subset.
Hence,
 we obtain an $\bigotimes_N S_{P_N}$-invariant measure on $\bigotimes_N (Y_{P_N}\sqcup\{*\})$.
Denote it by $\xi$.
Let $\mathcal R\mathcal R':=\mathcal R\mathcal R\setminus\{P_1,P_2,\dots\}$.
 We now define a  measure $\alpha$ on $Y=\bigotimes_N(Y_{P_N}\sqcup\{*\})\otimes \bigotimes_{Q\in \mathcal R\mathcal R'}(Y_{Q}\sqcup\{*\})$ by setting
 $$
 \alpha:=\xi\otimes\bigotimes_{Q\in \mathcal R\mathcal R'}\delta_{*}.
  $$
Then $\alpha$ is invariant under $S$ and $(Y,\alpha, S)$ is isomorphic to $\mathcal A$, as desired.

\noindent\textit{(ii).}
 Conversely, let $\beta$ be an ergodic $S$-invariant measure on
 $Y$.
 For each  $P\in\mathcal R\mathcal R$, let $\beta_{ P}$
denote the projection of $\beta$  onto the $P$-coordinate of $Y$, i.e. to the compact set $Y_{P}\sqcup\{*\}$.
Then $\beta_{ P}$ is an ergodic $S_{P}$-invariant probability on this set.
Hence, either $\beta_{ P}(\{*\})=0$ or $\beta_{P}(\{*\})=1$.
If $\beta_{P}(\{*\})=1$ for all $P$, the corresponding system is the trivial factor, and the assertion is immediate.
Henceforth we assume that the following set is non-empty:
$$
\mathcal R\mathcal R_\beta:=\{P\in\mathcal R\mathcal R\colon \beta_{ P}(\{*\})=0\}.
$$
Then $\beta$ is supported on the closed $S$-invariant subset
$$
Y_\beta:=\left(\bigotimes_{P\in\mathcal R\mathcal R_\beta}Y_{P}\right)\times
\bigotimes_{P\not\in\mathcal R\mathcal R_\beta}\{*\}\subset Y.
$$
We now set
 $$
 X_\beta:=\bigotimes_{ \mathcal R\mathcal R_\beta\,\ni \,P=\big((D_n,\dots)_{n=1}^N,H\big)}\bigotimes_{n=1}^N X^{D_n}\quad\text{and}\quad \pi^\beta:=\bigotimes_{P\in \mathcal R\mathcal R_\beta}\pi_{P}.
 $$
 Then $\pi^\beta$ is an equivariant continuous mapping from the topological system
 $\Big(X_\beta, \bigotimes_{(D_n,\dots)_{n=1}^N\in \mathcal R\mathcal R_\beta}
 \bigotimes_{n=1}^NT^{\times D_n}\Big)$ onto $(Y_\beta, S)$.
 Since the former system is a compact extension of the latter one, we can
 choose an ergodic  $\bigotimes_{(D_n,\dots)_{n=1}^N\in \mathcal R\mathcal R_\beta}
 \bigotimes_{n=1}^NT^{\times D_n}$-invariant measure $\alpha$
 on $X_\beta$ that projects onto $\beta$ under $\pi^\beta$.
 As $T$ is uniquely ergodic, $\alpha$ is an ergodic ``multiple'' self-joining of $T$.
 Without loss of generality, we may assume that $\alpha$ is an infinite self-joining of $T$.
 Thus, we showed that $(Y,\beta, S)$ is a factor of  $(X^{\times\Bbb N}, \mu^{\otimes\Bbb N}, T^{\times\infty})$,
as desired.
\end{proof}

{\color{black}
\begin{Th}\label{t:universalMSJ}
Let $(X,\mu,T)$ be as above, with $\mu$ nonatomic.
Then the system
$([0,1]\times Y,\mathrm{Id}\times S)$
constructed above is a universal model for the
characteristic class $\cf(T)$.
\end{Th}
}

\begin{proof}[\textcolor{black}{Proof of Theorems~\ref{intro:msj} and~\ref{t:universalMSJ}}]
First,  it follows from Proposition~\ref{ergodic case}(ii) and Corollary~\ref{p:random-factor?} that for each $(\text{Id}\times S)$-invariant
probability measure $\omega$ on the space $[0,1]\times Y$, the corresponding dynamical system
$([0,1]\times Y, \omega, \text{Id}\times S)$ is a factor of the product  $([0,1]\times X^\Bbb N,\textcolor{black}{\Leb}\otimes\mu^{\ot\infty}, \text{Id}\times T^{\times \Bbb N})$.
Thus, $([0,1]\times Y, \omega, \text{Id}\times S)\in \mathcal F(T)$.\footnote{
Indeed, the ergodic decomposition of $({\rm Id}\times S,\omega)$ is given by a choice of measure on the set of ${\rm Id}\times S$-ergodic measures on $[0,1]\times Y$. All such ergodic measures are of the form $\delta_t\otimes\omega'$, where $\omega'$ is an $S$-ergodic measure on $Y$. Hence, each such ergodic measure determines an ergodic system $(Y,\omega',S)$ which is isomorphic to a factor of $(T^{\times\infty},\mu^{\ot\N})$ and therefore Corollary~\ref{p:random-factor?} applies.
}

Conversely, let \((Z,\nu,R)\in\mathcal F(T)\).
By Lemma~\ref{Krieger-non-ergodic}, we may assume that \(Z\) is compact metric and \(R\) is a homeomorphism of $Z$.
Identify the space of ergodic components of $(Z,\nu,R)$ with \(([0,1],\kappa)\), and write
\[
\nu=\int_{[0,1]}\nu_t\,d\kappa(t),
\]
where the mapping \(t\mapsto\nu_t\) is Borel.
It follows from Proposition~\ref{p:simfac} that  almost every ergodic component \((Z,\nu_t,R)\) is isomorphic to a factor of
\[
(X^{\mathbb N},\mu^{\otimes\mathbb N},T^{\times\mathbb N}).
\]
By Proposition~\ref{ergodic case}(i), this factor is isomorphic to \((Y,\xi,S)\) for an ergodic $S$-invariant measure $\xi$.
Consider
\[
\mathcal H:=
\left\{
(t,\rho):
\rho\in M^{\mathrm{graph}}(Z\times Y,R\times S),
\quad(\pi_Z)_*\rho=\nu_t
\right\}.
\]
Since  \(t\mapsto\nu_t\) is Borel,  Lemma~\ref{l:sm1}  implies that $\mathcal H$ is Borel.
As we have showed above, for \(\kappa\)-almost every \(t\in[0,1]\), the fiber of $\mathcal H$ over $t$
is nonempty.
 The Jankov–von Neumann theorem therefore yields a
Borel selection \(t\mapsto\rho_t\)  modulo \(\kappa\).
Set
\[
\beta_t:=\rho_t\circ\pi_Y^{-1},
\qquad
\omega:=\int_{[0,1]}\delta_t\otimes\beta_t\,d\kappa(t).
\]
Each \(\beta_t\) is ergodic, and the graph joining \(\rho_t\) establishes an isomorphism between \((Z,\nu_t,R)\) and \((Y,\beta_t,S)\). Thus \(\omega\) is invariant under \(\mathrm{Id}\times S\), and the corresponding ergodic components of the
 two systems (over the same base \(([0,1],\kappa)\))  are isomorphic.
  Proposition~\ref{fields} now yields
\[
(Z,\nu,R)\cong
([0,1]\times Y,\omega,\mathrm{Id}\times S).
\]
This proves the converse and completes the proof.
\end{proof}

\begin{Remark}\label{r:dwa} For a uniquely ergodic model $(X_0,T_0)$ (the unique invariant measure  denoted by $\mu_0)$) of $T$ having MSJ property we have obtained two different universal models of the characteristic class $\cf(T)$. The first model $\mathcal{M}_1$ is of the form $([0,1]\times Y, Id\times S)$, where $Y=\bigotimes_{P\in\mathcal{P}} (Y_P \sqcup \{\ast\})$ with $Y_P=X_0^{d(P)}/H_P$ ($\mathcal{P}$ being a countable set of parameters, $d(P)\in\N$
and $H_P$ being a finite subgroup of $C(T^{\times d(P)})$). {\color{black}
The second model $\mathcal{M}_2$, given by
Corollary~\ref{intro:generated}, is
$(M(X_{0}^{\N}),(T_0^{\times\N})_\ast)$.} Note that $\mathcal{M}_2$ acts on a connected space (it is even arcwise connected), while the first model acts on a space which is not connected (for a fixed $P_0\in\mathcal{P}$, the set $\{(t,(y_P)_{P\in \mathcal{P}})\in [0,1]\times Y\colon y_{p_0}=\ast\}$ is clopen). Therefore, these two universal models are not topologically conjugated. On the other hand, $\mathcal{M}_1$ can be continuously embedded into $\mathcal{M}_2$. Indeed, an  embedding $E$ is given by the formula:
$$
E(t,(y_P)_{P\in\mathcal{P}}):=\kappa_t\ot \bigotimes_{P\in\mathcal{P}}j_P(y_P) \in M(X_0^2\otimes \bigotimes_{P\in\mathcal{P}} X_0^{d(P)})\approx M(X_0^{\N})
$$
with $\kappa_t=(1-t)\mu_0\ot\mu_0+t\Delta_\mu$, $j_P([x])=\frac1{|H_P|}\sum_{h\in H_P}\delta_{hx}$ and $j_P(\ast)=\mu_0^{\ot d(P)}$.
\end{Remark}

\section{On the characteristic classes generated by \texorpdfstring{$A_{2,\alpha}$}{Anzai skew products}
}

\subsection[Characteristic classes of Anzai skew products]{$\cf(A_{2,\alpha})\supset {\rm {\bf{DISP}}}_{\rm ec}$ but  $A_{2,\beta}\notin\cf(A_{2,\alpha})$ for rationally independent $\alpha$ and $\beta$}
{\color{black}
In this section, we write $\T_{\rm add}:=\R/\Z$
when using additive coordinates, while $\T$
denotes the multiplicative unit circle.
In additive coordinates, the maps $A_{2,\alpha}$,
$\alpha\in\R$, are given by
\[
A_{2,\alpha}(x,y)=(x+\alpha,x+y)
\quad\text{on }\T_{\rm add}^2.
\]
For irrational $\alpha$, the system
$(\T_{\rm add}^2,A_{2,\alpha})$ is uniquely ergodic,
with $\la_{\T_{\rm add}^2}$ as its unique invariant
measure.}
However,
\beq\label{topfacalfa}
\mbox{$A_{2,0}$ is a {\bf topological}
factor of $A_{2,\alpha}\times A_{2,\alpha}$}
\eeq
(indeed,  the map $\Psi \colon \T_{\rm add}^2\times\T_{\rm add}^2\to\T_{\rm add}^2$,
$((x_1,y_1),(x_2,y_2))\mapsto (x_2-x_1,y_2-y_1)$ settles a relevant factor map).
Furthermore, though the set of invariant measures for the Cartesian square seems to be restricted as all such measures are self-joinings of $A_{2,\alpha}$, among them, for each $\beta\in\R$, we have a measure
$$
\rho_\beta
=
\int_{\T_{\rm add}^3}
\delta_x\otimes\delta_y\otimes\delta_{x+\beta}\otimes\delta_z
\,dx\,dy\,dz.
$$
The function
\[
H(x_1,y_1,x_2,y_2)=e^{2\pi i(y_2-y_1)}
\]
satisfies
\[
H\circ(A_{2,\alpha}\times A_{2,\alpha})
=e^{2\pi i\beta}H
\qquad \rho_\beta\text{-almost everywhere}.
\]
Thus, the dynamical system $(\T_{\rm add}^4,\rho_\beta, A_{2,\alpha}\times A_{2,\alpha})$
has $e^{2\pi i\beta}$ as an eigenvalue.
It follows that all rotations are in $\cf(A_{2,\alpha})$.
Hence (by taking products with all identities,  using the Halmos-von Neumann theorem and applying Corollary~\ref{pds}), we see that
$\text{{\bf DISP}}\subset \cf(A_{2,\alpha})$.








\begin{Prop} \label{p:gaj1} For each irrational $\alpha\in\R$ we have
\beq\label{aff12} \cf(A_{2,\alpha})\supset {\rm {\bf{DISP}}}_{\rm ec}.\eeq
\end{Prop}
\begin{proof}


The difference map $\Psi$ defined after
\eqref{topfacalfa} is a continuous surjective
group homomorphism and hence pushes product
Haar measure to Haar measure.
Thus $T_0$ is a factor of the independent
two-fold self-joining of $A_{2,\alpha}$.
By Proposition~\ref{prop:DISPec-single},
\[
{\bf DISP}_{\rm ec}=\cf(T_0)
\subseteq\cf(A_{2,\alpha}).
\]
\end{proof}

\begin{Lemma}\label{l:gaj2}
If\, $1$, $\beta$ and $\alpha$ are rationally independent  then $A_{2,\beta}\notin\cf(A_{2,\alpha})$.
\end{Lemma}
\begin{proof}
Suppose that $A_{2,\beta}\in\mathcal F(A_{2,\alpha})$.
Then $A_{2,\beta}$ is a factor of a countable
self-joining of $A_{2,\alpha}$. Since $A_{2,\beta}$
is ergodic, it is a factor of almost every ergodic
component of this self-joining. Thus, we can choose
$\lambda\in J_\infty^e(A_{2,\alpha})$ such that
$A_{2,\beta}$ is a factor of
$((\T_{\rm add}^2)^{\mathbb N},\lambda,
A_{2,\alpha}^{\times\infty})$.

The differences $x_i-x_1$ are invariant under
$A_{2,\alpha}^{\times\infty}$ and hence are $\lambda$-a.e.\
equal to constants $\gamma_i$. In the coordinates
$(x_1,(y_i)_{i\geq1})$, the self-joining is therefore
isomorphic to $(\mathbb T_{\rm add}\times K,\nu,T_\theta)$, where
$K=\mathbb T_{\rm add}^{\mathbb N}$ and
\[
T_\theta(x,\mathbf y)=(Tx,\mathbf y+\theta(x)),
\qquad Tx=x+\alpha,\qquad
\theta(x)=(x+\gamma_i)_{i\geq1}.
\]
The measure $\nu$ is ergodic and has first marginal $\textcolor{black}{\la_{\T_{\rm add}}}$.
By \cite[Lemma~5]{Le-Me}, this system is isomorphic to
the ergodic system $(\T_{\rm add}\times G,\textcolor{black}{\la_{\T_{\rm add}}}\otimes m_G,T_\psi)$,
where $G$ is a closed subgroup of $K$, $m_G$ is its normalized
Haar measure, and $T_\psi(x,g)=(Tx,g+\psi(x))$ for a measurable
cocycle $\psi:\T_{\rm add}\to G$. Hence $A_{2,\beta}$ is a factor
of $T_\psi$.

Let $f$ and $F$ be the pullbacks of $e^{2\pi i x}$ and
$e^{2\pi i y}$, respectively, under the factor map onto
$A_{2,\beta}$. Then $|f|=|F|=1$ and
\[
f\circ T_\psi=e^{2\pi i\beta}f,
\qquad F\circ T_\psi=f\cdot F.
\]
Each nonzero fibre Fourier mode of $f$ is an eigenfunction
with eigenvalue $e^{2\pi i\beta}$. Since $T_\psi$ is ergodic,
the corresponding eigenspace is one-dimensional. Thus
$f(x,g)=\xi(x)\eta(g)$ for some $\eta\in\widehat G$ and
a measurable $\xi:\T_{\rm add}\to\T$, with
\beq\label{gaj7}
\eta(\psi(x))=e^{2\pi i\beta}\xi(x)/\xi(Tx).
\eeq
If $\eta^k=1$ for some $k\geq1$, then \eqref{gaj7} gives
$\xi^k\circ T=e^{2\pi i k\beta}\xi^k$. Since $T$ is rotation
by $\alpha$, this would imply $k\beta\in\mathbb Z\alpha+\mathbb Z$,
contrary to the rational independence of $1,\alpha,\beta$.
Hence $\eta$ has infinite order.

Write the fibre Fourier expansion in $L^2$ as
\[
F(x,g)=\sum_{\chi\in\widehat{G}}a_\chi(x)\chi(g).
\]
Comparing the coefficients of $\eta\cdot\chi$ in
$F\circ T_\psi=f\cdot F$ gives
\[
a_{\eta\cdot\chi}(Tx)(\eta\cdot\chi)(\psi(x))=
a_\chi(x)\xi(x).
\]
Thus $|a_{\eta\cdot\chi}\circ T|=|a_\chi|$, so
$\|a_{\eta\cdot\chi}\|_{L^2}=\|a_\chi\|_{L^2}$, and we obtain
that for each $k\geq1$, we have
$\|a_{\eta^k\cdot\chi}\|_{L^2}=\|a_\chi\|_{L^2}$.
Since $\eta$ has infinite order, the characters
$\eta^k\cdot\chi$ are distinct. By Parseval's identity,
\[
\sum_{\rho\in\widehat G}\|a_\rho\|_{L^2(\textcolor{black}{\la_{\T_{\rm add}}})}^2
=\|F\|_{L^2(\textcolor{black}{\la_{\T_{\rm add}}}\otimes m_G)}^2<\infty.
\]
This sum contains infinitely many terms equal to
$\|a_\chi\|_{L^2(\textcolor{black}{\la_{\T_{\rm add}}})}^2$, so
$a_\chi=0$ for every $\chi\in\widehat G$,
which is a contradiction as $F\neq0$.
\end{proof}

\begin{Remark}\label{r:gaj3}
Let $R\in\cf(A_{2,\alpha})$ be ergodic. If there are
unimodular functions $f,F$ and $\beta\in\mathbb R$ such that
\[
f\circ R=e^{2\pi i\beta}f,
\qquad F\circ R=f\cdot F,
\]
then $\beta\in\mathbb Q\alpha+\mathbb Q$.
Indeed, pull back $f$ and $F$ to an ergodic self-joining
represented by $T_\psi$ as above. The Fourier argument
forces the fibre character $\eta$ of the pullback of $f$
to have finite order. Taking $k\geq1$ with $\eta^k=1$ in
\eqref{gaj7} gives $k\beta\in\mathbb Z\alpha+\mathbb Z$.
\end{Remark}

\subsection{On automorphisms with quasi-discrete spectrum}
We say that an automorphism $R$ acting on a space $\zdk$ has {\em quasi-discrete spectrum of order~2} if there are non-zero functions $F,f$ and $\beta\in\R$ such that $f\circ R=e^{2\pi i \beta}f$, $F\circ R
=F\cdot f$, and the set of all such $F$ and $f$ is total in $L^2\zdk$.
Note that in this definition we can additionally assume that $F$ and $f$ are bounded.
We will call $F$ a {\it quasi-eigenfunction of $R$}.

\begin{Lemma}\label{l:gaj20}
If $R$ has quasi-discrete spectrum of order 2, then for any $\lambda\in J_\infty(R)$, we have $(R^{\times\infty},\la)$ has also quasi-discrete spectrum of order~2.\end{Lemma}
\begin{proof} Consider bounded $f_i$ and $F_i$ and tensors of the form  $\bigotimes_{i\in I} F_i\bigotimes_{j\in J}  f_j$, for all finite $I$ and $J$.
\end{proof}

If we additionally assume that $R$ is ergodic, then we can additionally assume that $F$ and $f$ have constant modulus~1.

\begin{Lemma}\label{l:gaj21} Assume that  $R$ is ergodic and has quasi-discrete spectrum of order~2.
 If all eigenvalues of \(R\) are roots of unity then $R$ has purely discrete spectrum.
\end{Lemma}

 \begin{proof}
 Let \(F\circ R=fF\) and \(f\circ R=\lambda f\), where \(|F|=|f|=1\). By the assumption on the eigenvalues, \(\lambda^m=1\) for some \(m\ge1\). Hence \(f^m\) is \(R\)-invariant, and ergodicity implies that \(f^m=c\) for some \(c\in\mathbb T\).
 Iterating the first equation we obtain that
\[
F\circ R^m
=
\left(\prod_{j=0}^{m-1}f\circ R^j\right)F
=
\lambda^{m(m-1)/2}cF.
\]
Thus the spectral measure of \(F\) for \(R\) is supported on the finite set
\[
\{z\in\mathbb T:z^m=\lambda^{m(m-1)/2}c\}.
\]
Every such \(F\) therefore belongs to the pure-point spectral subspace. The ordinary eigenfunctions also belong to that subspace. Their totality, by the quasi-discrete-spectrum assumption, proves that \(R\) has purely discrete spectrum.
 \end{proof}

\begin{Lemma}\label{l:gaj22} Assume that $R$ is ergodic and has quasi-discrete spectrum of order~2. Let $\ca\subset\cd$ be a factor of $R$ with partly continuous spectrum.
Then there exist $G,g\in L^2(\ca)$ (of constant modulus~1) such that $G\circ R=g\cdot G$,
$g\circ R=e^{2\pi i \beta}g$ and $\beta$ is irrational.
\end{Lemma}

\begin{proof}
Let \(U_Rv:=v\circ R\)  for $v\in L^2(Z,\kappa)$.
If unimodular functions \(F,f\) satisfy
\[
U_RF=fF,\quad U_Rf=\lambda f\quad\text{and $\lambda^d=1$ for some $d>0$}
\]
then  \(F\) belongs to the pure-point spectral subspace of $U_R$ (see the proof of Lemma~\ref{l:gaj21}).
The $\mathcal A$-conditional expectation   maps each eigenfunction to an eigenfunction or zero.
Hence, it preserves the pure-point subspace.
Since $\mathcal A$ does not have pure point spectrum, totality of the quasi-eigenfunctions supplies unimodular \(F,f\) such that
\[
U_RF=fF,\quad U_Rf=\lambda f,\quad \mathbb E(F\mid\mathcal A)\ne0\quad\text{and \(\lambda\) has infinite order}.
\]
Let \(\mathcal A\) correspond to a factor map \(\pi:(Z,\kappa, R)\to (Y,\nu, S)\).
Let
$$
\kappa=\int_Y\kappa_y\,d\nu(y)
$$
denote the corresponding disintegration.
Consider the $\mathcal A$-relatively independent product of $\kappa$ with itself:
$$
\rho=\int_Y\kappa_y\otimes\kappa_y\,d\nu(y).
$$
Define two $\Bbb T$-valued functions $Q$ and $q$ on $(Z\times Z,\rho)$:
\[
Q(x,x')=F(x)\overline{F(x')},\qquad
q(x,x')=f(x)\overline{f(x')}.
\]
They are well defined because $\rho\in J^2(R,\kappa)$.
It is straightforward to verify that  \(q\) is \(R\times R\)-invariant and for each $n\in\Bbb N$,
\[
Q\circ(R\times R)^n=q^nQ.
\]
Since  \(\rho\) is invariant under $R\times R$, we have for each $N$,
\[
\begin{aligned}
0<\|P_{\mathcal A}F\|_2^2
&=\int_{Z\times Z} Q\,d\rho\\
&=\frac 1N\sum_{n=1}^N\int_{Z\times Z} Q\circ (R\times R)^n\,d\rho\\
&=\int
   \left(\frac1N\sum_{n=0}^{N-1}q^n\right)Q\,d\rho.
\end{aligned}
\]
Passing to the limit and using  the  dominated convergence we obtain that
$$
0<\int_{\{(z_1,z_2)\in Z\times Z\colon q(z_1,z_2)=1\}}Q\,d\rho
$$
Hence
\[
\rho(\{(z,z')\in Z\times Z\colon f(z)=f(z')\})>0.
\]
Let \(\eta_y:=\kappa_y\circ f^{-1}\).
Then $\eta_y$ is a probability on $\Bbb T$.
Since $\kappa_{Sy}=\kappa_y\circ R^{-1}$ and $U_Rf=\lambda f$,
we obtain that
\[
\eta_{Sy}=\eta_y\circ M_\lambda^{-1},
\]
where $M_\lambda:\Bbb T\to \Bbb T$ is the $\lambda$-multiplication $u\mapsto \lambda u$.
The function
\[
Z\ni z\mapsto r(z):=\eta_{\pi(z)}(\{f(z)\})\in[0,1]
\]
is measurable and \(R\)-invariant.
Since $R$ is ergodic, there is $c\in [0,1]$ such that \(r=c\) almost everywhere in $\kappa$.
Hence, $\eta_y(\{f(z)\})=c$ at $\kappa_y$-a.e. $z$ for $\nu$-a.e. $y$.
We now let
$$
B_y:=\{u\in\Bbb T\mid \eta_y(\{u\})=c\}.
$$
Then  $f(z)\in B_y$ at $\kappa_y$-a.e. $z$, i.e.
$1=\kappa_y(f^{-1}(B_y))=\eta_y(B_y)$.
Thus,
$$
\eta_y(\{u\})=c\quad\text{at $\eta_y$-a.e. $u\in\Bbb T$.}
$$
Moreover,
\[
\begin{aligned}
c=\int_Z r\,d\kappa&=\int_Z \eta_{\pi(z)}(\{f(z)\})\,d\kappa(z)\\
&=\int_Y  \int_Z\eta_y(\{f(z)\})d\kappa_y(z)     d\nu(y)\\
&=\int_Y  \int_Z\kappa_y(\{z'\in Z\colon f(z')=f(z)\}\,d\kappa_y(z)     d\nu(y)\\
&=\int_Y ( \kappa_y\otimes\kappa_y)(\{(z',z)\in Z\times Z\colon f(z')=f(z)\}\,    d\nu(y)\\
&=\rho(\{(z',z)\colon f(z')=f(z)\})>0.
\end{aligned}
\]
Therefore, there is $m\ge 1$ such that  \(\eta_y\) is uniform on exactly \(m\) atoms for a.e. $y$,
and \(m=1/c\).
Consider  a mapping
$$
\psi:Z\ni z\mapsto (\pi(z), f(z))\in Y\times\Bbb T.
$$
Of course, $\psi\circ R=(S\times M_\lambda)\circ\psi$.
Let $\zeta:=\kappa\circ\psi^{-1}$.
Disintegrating $\zeta$ over $\nu$, we obtain that
$$
\zeta=\int_Y(\delta_y\otimes \kappa_y\circ f^{-1})\,d\nu(y)
=\int_Y(\delta_y\otimes \eta_y)\,d\nu(y)
$$
Let $\mathcal F$ be the smallest sigma-algebra
 containing $\mathcal A$ and such that $f$ is $\mathcal F$-measurable.
 Then $\mathcal F$
is a uniform \(m\)-point extension of \(\mathcal A\).

We next show that \(F\) is \(\mathcal F\)-measurable.
Set
$
H:=\mathbb E(F\mid\mathcal F).
$
Since
 \[
\mathbb E\!\left(\mathbb E(F\mid\mathcal F)\mid\mathcal A\right)
=\mathbb E(F\mid\mathcal A)\ne 0,
\]
 it follows that \(H\ne0\).
 Since \(\mathcal F\) is invariant under $R$ and \(f\) is \(\mathcal F\)-measurable,
\[
U_RH=\mathbb E(F\circ R\mid\mathcal F)=\mathbb E(fF\mid\mathcal F)=fH.
\]
It follows that \(H\overline F\) is invariant under $R$.
Hence, \(H\overline F\) is constant.
This constant is nonzero, so \(F\) is \(\mathcal F\)-measurable.

For a  \(\mathcal F\)-measurable function \(v:Z\to\Bbb T\), let \(N(v)\) be the product of the values of $v$ over the \(m\) points of each conditional fibre of \(\mathcal F\) over \(\mathcal A\).
Then  \(N(v):Z\to\Bbb T\)
is an \(\mathcal A\)-measurable function.
Of course,
\[
N(vw)=N(v)N(w)\quad\text{ and } \quad N(a)=a^m
\]
if $v,w:Z\to\Bbb T$ are two  \(\mathcal F\)-measurable functions
and $a\in\Bbb T$ is interpreted as a constant $a$-valued function on $Z$.
 Moreover,
\[
N(U_Rv)=U_R N(v).
\]
Let
$
G:=N(F)$ and  $g:=N(f).
$
These functions are unimodular and \(\mathcal A\)-measurable, and
\[
U_RG=N(U_RF)=N(fF)=gG,
\qquad
U_Rg=N(U_Rf)=N(\lambda f)=\lambda^m g.
\]
Since \(\lambda\) has infinite order, \(\lambda^m=e^{2\pi i\beta}\) for an irrational \(\beta\).
This proves the lemma.
\end{proof}

\subsection{Proof of Theorem \ref{intro:skew}}
We first prove an auxiliary proposition.

\begin{Prop}\label{p:gaj20} Assume that
 $\alpha$, $\beta$ and $1$ are rationally independent.
   Then
$\cf(A_{2,\alpha})\cap \cf(A_{2,\beta})\cap {\rm Erg}={\rm {\bf{DISP}}}_{\rm ec}\cap{\rm Erg}=
{\rm {\bf DISP}}\cap {\rm Erg}$.
\end{Prop}
\begin{proof}
By Proposition~\ref{p:gaj1}, both $\cf(A_{2,\alpha})$ and
$\cf(A_{2,\beta})$ contain ${\bf DISP}_{\rm ec}$.
For the reverse inclusion, let $T$ be an ergodic member of the
intersection and suppose that it has partly continuous spectrum.
 Since $T$ is ergodic, $T$ is a factor of an infinite, ergodic self-joining of $A_{2,\alpha}$:
$$
A_{2,\alpha}\vee A_{2,\alpha}\vee\ldots\to T.$$
This (ergodic) infinite self-joining has quasi-discrete spectrum by Lemma~\ref{l:gaj20}.
Thanks to  Lemma~\ref{l:gaj22}, there exist
 non-trivial $f$, $F$ such that
$$
f\circ {T}=e^{2\pi i\gamma}f\text{ (with $\gamma$ irrational) and }\;F\circ {T}=f\cdot F.$$
Then, by Remark~\ref{r:gaj3},
$\gamma\in\Bbb Q\alpha+\Bbb Q$.
Applying the same remark to $f$ and $F$ with $\beta$ in place of
$\alpha$ gives $\gamma\in\Bbb Q\beta+\Bbb Q$.
This contradicts the rational independence of $1$, $\alpha$ and $\beta$.
Thus every ergodic member of the intersection has discrete spectrum.
\end{proof}

\begin{proof}[Proof of Theorem \ref{intro:skew}]
By Corollary~\ref{intro:generated}, the classes
$\cf(A_{2,\alpha})$ and $\cf(A_{2,\beta})$ are topologically
generated. Since they are nontrivial, they are ec-classes by
Theorem~\ref{intro:topgen}(i). Hence
$$
\begin{aligned}
\cf(A_{2,\alpha})\cap \cf(A_{2,\beta})&=
\cf(A_{2,\alpha})_{\text{\rm ec}}\cap \cf(A_{2,\beta})_{\text{\rm ec}}\\
&=
(\cf(A_{2,\alpha})\cap \cf(A_{2,\beta}))_{\text{\rm ec}}.
\end{aligned}
$$
The second equality follows from the definition of the ec-classes,
since the intersection of two sets of ergodic components of full
measure again has full measure.
By Proposition~\ref{p:gaj20}, the ergodic members of the intersection
are precisely the ergodic automorphisms with discrete spectrum.
This proves sufficiency.
\par

For necessity, suppose that $1,\alpha,\beta$
are linearly dependent over $\Q$.
Since $\alpha$ and $\beta$ are irrational,
there exist integers $a,b,c$, with $ab\neq0$,
such that
\[
a\alpha+b\beta+c=0.
\]

For every nonzero integer $k$, the map
\[
\pi_k:\T_{\rm add}^2\to\T_{\rm add}^2,\qquad
\pi_k(x,y)=(kx,ky),
\]
is a continuous surjective group homomorphism
and hence preserves Haar measure. Moreover, for each $\gamma\in \R$,
\[
\pi_k\circ A_{2,\gamma}
=A_{2,k\gamma}\circ\pi_k.
\]
Thus $A_{2,k\gamma}$ is a factor of
$A_{2,\gamma}$.

Since $a\alpha\equiv-b\beta\pmod 1$,
the automorphism
$R:=A_{2,a\alpha}=A_{2,-b\beta}$
is a factor of both $A_{2,\alpha}$ and
$A_{2,\beta}$. Consequently,
\[
R\in\cf(A_{2,\alpha})
\cap\cf(A_{2,\beta}).
\]

On the other hand, $a\alpha$ is irrational,
so $R$ is ergodic. For
$f(x,y)=e^{2\pi i y}$ and every $n\neq0$,
\[
\langle f\circ R^n,f\rangle=e^{2\pi i\binom n2 a\alpha}
  \int_{\T_{\rm add}}e^{2\pi i n x}\,dx=0.
\]
Hence, $f$ has spectral measure $\la_{\T}$,
and $R$ does not have discrete spectrum.
Since $R$ is ergodic, we conclude that
$R\notin{\bf DISP}_{\rm ec}$ and
therefore, the intersection is strictly larger
than ${\bf DISP}_{\rm ec}$ whenever
$1,\alpha,\beta$ are linearly dependent
over $\Q$.
\end{proof}

\section{The strong \texorpdfstring{$\bfu$}{u}-MOMO property}\label{sec:11}

\subsection[Furstenberg systems, strong u-MOMO and GHK seminorms]{Furstenberg systems, strong $\bfu$-MOMO, Gowers--Host--Kra seminorms and their logarithmic counterparts}
Extend \(\bfu\) arbitrarily to an element of \(\mathbb D^{\mathbb Z}\).
Let \(S\) be the left shift on \(\mathbb D^{\mathbb Z}\).
 Put
\[
X_{\bfu}=\overline{\{S^n u:n\in\mathbb Z\}}.
\]
We denote by \(V(\bfu)\) the set of weak-* limit points of
\[
\frac1N\sum_{n=1}^{N}\delta_{S^n \bfu}.
\]
The systems \((X_u,\kappa,S)\), \(\kappa\in V(\bfu)\), are the Furstenberg systems of \(\bfu\), and \(\pi_0(x):=x_0\).
The logarithmic counterparts of these systems are obtained in a similar way using the weak-* limit points of
\[
\frac1{L_N}\sum_{n=1}^{N}\frac{\delta_{S^n \bfu}}n,
\quad \text{ where $L_N=\sum_{n=1}^{N}\frac1n$.}
\]

Next, we recall (see \cite{Go-Le-Ru1})
 that a topological dynamical system $(Y,R)$ has the
strong $\bfu$-MOMO property, i.e.\ \eqref{momou} is satisfied, if and only if for every $f\in C(Y)$, for every
increasing sequence $(b_k)_{k\ge 1}\subset\mathbb N$ such that
\[
b_{k+1}-b_k \xrightarrow[k\to\infty]{} \infty,
\]
and for every choice of points $y_k\in Y$, one has
\begin{equation}\label{eq:strongMOMO-bk}
\lim_{K\to\infty}\;
\frac{1}{b_K}
\sum_{k=1}^{K-1}
\left|
\sum_{b_k\leq n<b_{k+1}}\bfu(n)\, f\!\left(R^{n-b_k}y_k\right)
\right|
\;=\;0.
\end{equation}

It is easily seen from \eqref{momou} that the strong $\bfu$-MOMO is preserved by: topological conjugacies, in fact by:
\beq\label{lem:permanence}
\text{topological
factors and subsystems.}\eeq
Clearly, to verify
the property, it suffices to verify~\eqref{momou} on a uniformly dense
linear subspace of $C(Y)$.

The logarithmic strong $\bfu$-MOMO is defined in a similar way
but with the following limit
$$
\lim_{K\to\infty}\;
\frac{1}{\log b_K}
\sum_{k=1}^{K-1}
\left|
\sum_{b_k\leq n<b_{k+1}}\frac{\bfu(n)}n\, f\!\left(R^{n-b_k}y_k\right)
\right|
\;=\;0.
$$
instead of (\ref{eq:strongMOMO-bk}).

We also recall that
given $\bfu$ and $(N_k)_{k=1}^\infty$   defining a Furstenberg system of $\bfu$, the corresponding Gowers-Host-Kra (GHK) seminorms are defined as follows (see, e.g.\ \cite{Ho-Kr}):
$$
\|\bfu\|^2_{u^1((N_k))}=\lim_{H\to\infty}\frac1H\sum_{h\leq H}\Big(\lim_{k\to\infty}\frac1{N_k}\sum_{n\leq N_k}\bfu(n+h)\ov{\bfu(n)}\Big)
$$
and, for $s\ge 1$,
$$
\|\bfu\|^{2^{s+1}}_{u^{s+1}((N_k))}=
\lim_{H\to\infty}\frac1H\sum_{h\leq H}\|
\bfu(\cdot+h)\cdot\ov{\bfu(\cdot)}\|^{2^s}_{u^s((N_k))}.$$
We say that $\|\bfu\|_{u^s}=0$ if $\|\bfu\|_{u^s((N_k))}=0$ for all relevant $(N_k)$.
The  logarithmic GHK seminorms are defined similarly  (the modifications are as in   the definition of logarithmic strong $\bfu$-MOMO).


\subsection{Product constructions with the strong \texorpdfstring{$\bfu$}{u}-MOMO property}
Throughout this section we assume that $\|\bfu\|_{u^1}=0$ which gives \eqref{eq:strongMOMO-bk} for $f=1$. Under this assumption, we recall that to show the property~\eqref{eq:strongMOMO-bk} for all continuous functions, it is enough to consider linearly dense subset of continuous functions.

We collect below some facts concerning preservation of the $\bfu$-MOMO property by several simple extensions. The same results hold if we consider the logarithmic strong $\bfu$-MOMO property.

\paragraph{Product with an identity}

\begin{Lemma}\label{l:m19} If a homeomorphism $R'$ acting on a compact metric space $Y'$ satisfies the strong $\bfu$-MOMO property then $R'\times {\rm Id}$ (with the identity acting on another compact metric space $Y^{\prime\prime}$) also does.
\end{Lemma}
\begin{proof} It is enough to consider $F(y',y^{\prime\prime})=f(y')g(y^{\prime\prime})$ with $f\in C(Y')$ and $g\in C(Y^{\prime\prime})$. For $(y'_k,y^{\prime\prime}_k)\in Y'\times Y^{\prime\prime}$ and a sequence
$(b_k)\subset\N$ with $b_{k+1}-b_k\to\infty$,
\begin{align*}
\frac1{b_K}\sum_{k<K}&\Big|\sum_{b_k\leq n<b_{k+1}}F((R'\times \text{Id})^n(y'_k,y^{\prime\prime}_k))\bfu(n)\Big|\\
&=\frac1{b_K}\sum_{k<K}|g(y^{\prime\prime}_k)|\Big|\sum_{b_k\leq n<b_{k+1}}f({R'}^n(y'_k))\bfu(n)\Big|\\
&=O\Bigg(  \frac1{b_K}\sum_{k<K}\Big|\sum_{b_k\leq n<b_{k+1}}f({R'}^n(y'_k))\bfu(n)\Big|     \Bigg)\\
&=o(1)
\end{align*}
when $K\to\infty$.\end{proof}

\paragraph{Infinite product(s) of $A_{2,0}$}

\begin{Lemma}\label{p:momor}
If $A_{2,0}\colon
(x,y)\mapsto(x,xy)$ on $\T^2$
enjoys the strong $\bfu$-MOMO property,
so does the infinite Cartesian product
$R:=A_{2,0}^{\Bbb N}$
of $A_{2,0}$.
\end{Lemma}

\begin{proof}
To show the strong $\bfu$-MOMO condition, it suffices to study the characters.
Consider a character $\chi$ depending only on the first
$t$ coordinates:
\[
\chi((x_j,y_j)_{j\geq1})
=\prod_{j=1}^t x_j^{p_j}y_j^{q_j},
\qquad p_j,q_j\in\Z.
\]
So, we examine the sums of the form:
$$\frac1{b_K}\sum_{k< K}\Big|\sum_{b_k\leq n<b_{k+1}}\chi(R^n((x_1^{(k)},y_1^{(k)}),\ldots,
(x_t^{(k)},y_t^{(k)}),\ldots))\bfu(n)\Big|$$
and we want to show that they go to zero. We have
\begin{align*}
&\Big|\sum_{b_k\leq n<b_{k+1}}
\chi(R^n((x_j^{(k)},y_j^{(k)})_{j\geq1}))
\bfu(n)\Big|\\
&=\Big|\sum_{b_k\leq n<b_{k+1}}
\prod_{j=1}^t
(x_j^{(k)})^{p_j+nq_j}(y_j^{(k)})^{q_j}
\bfu(n)\Big|\\
&=\Big|\sum_{b_k\leq n<b_{k+1}}
\Big(\prod_{j=1}^t(x_j^{(k)})^{q_j}\Big)^n
\bfu(n)\Big|.
\end{align*}
The claim follows from the strong $\bfu$-MOMO
property of $A_{2,0}$ applied to the character
$(x,y)\mapsto y$ and the points
\[
(x_k,y_k)=
\left(\prod_{j=1}^t(x_j^{(k)})^{q_j},1\right),
\qquad k\geq1.
\]
\end{proof}

\begin{Lemma}\label{l:momor1} Assume that $\Lambda\subset\T$ is a Borel subgroup of $\T$ with the property that for each compact $C\subset \Lambda$, the homeomorphism $A_{2,0}|_{C\times\T}\colon C\times\T\to C\times\T$ enjoys the strong $\bfu$-MOMO property.
Let $\Lambda_i\subset\Lambda$ be compact for $i\geq1$. Then the homeomorphism $B$:
\[
B(x_1,x_2,\ldots,y_1,y_2,\ldots)
:=(x_1,x_2,\ldots,x_1y_1,x_2y_2,\ldots).
\]
acting on $\Lambda_1\times\Lambda_2\times\ldots\times\T^\infty$ enjoys the strong $\bfu$-MOMO property.\end{Lemma}
\begin{proof}
Again, it suffices to consider restrictions of characters
of $\T^\infty\times\T^\infty$ to
$(\prod_{i\geq1}\Lambda_i)\times\T^\infty$.
For a character
\[
\chi(x_1,x_2,\ldots,y_1,y_2,\ldots)
=\prod_{j=1}^t x_j^{p_j}y_j^{q_j},
\qquad p_j,q_j\in\Z,
\]
we repeat the computation from the proof of the
previous lemma, using the strong $\bfu$-MOMO property
of $A_{2,0}|_{C\times\T}$, where
\[
C:=\left\{\prod_{j=1}^t x_j^{q_j}:
x_j\in\Lambda_j,\ 1\leq j\leq t\right\}
\subseteq\Lambda
\]
is compact.
\end{proof}

\subsection{Strong \texorpdfstring{$\bfu$}{u}-MOMO for the systems on measures}
Fix a bounded sequence $\bfu\colon\mathbb N\to\mathbb C$.
Let $S$ be a homeomorphism of a compact metric space $Y$ and we ask when the topological system $(M(Y), S_\ast)$ satisfies the strong $\bfu$-MOMO property.

Given $f\in C(Y)$, write
$\wh f(\nu)=\int_Y f\,d\nu$, $\nu\in M(Y)$. Consider the algebra
\begin{equation}\label{eq:polynomial-algebra}
 \mathcal A_Y:=\operatorname{span}
 \left\{\prod_{j=1}^{r}\wh{f_j}:\ r\geq0,\ f_j\in C(Y)\right\},
\end{equation}
where the empty product is $1$. Clearly (by the definition of weak-$\ast$-topology), we have $\ca_Y\subset C(M(Y))$. Moreover, it separates the points of the space $M(Y)$ and is closed under complex conjugation since $\ov{\wh f}=\wh{\ov{f}}$. Hence, by the Stone-Weierstrass theorem,
\beq\label{lem:polynomial-density}
\mbox{the algebra $\mathcal A_Y$ is uniformly dense in $C(M(Y))$}.
\eeq

\begin{Prop}\label{prop:measure-momo}
Let $S$ be a homeomorphism of a nonempty compact metric space $Y$.
Then
\begin{equation}\label{eq:measure-equivalence}
\begin{split}
 &(M(Y),S_*)\text{ has strong }u\text{-MOMO}\\
 &\qquad\Longleftrightarrow\quad
 (Y^r,S^{\times r})\text{ has strong }u\text{-MOMO for every }r\geq1.
\end{split}
\end{equation}

The same equivalence holds for the logarithmic strong $\bfu$-MOMO property.
\end{Prop}

\begin{proof}
Assume first that all finite Cartesian powers have strong $u$-MOMO.
Let $f_1,\ldots,f_r\in C(Y)$, where $r\geq1$, and set
\[
 P(\nu):=\prod_{j=1}^{r}\int_Y f_j\,d\nu,
 \qquad H(y_1,\ldots,y_r):=\prod_{j=1}^{r}f_j(y_j).
\]
For every finite interval $I\subseteq\mathbb N$,
\begin{equation}\label{eq:product-integral}
 \sum_{n\in I}u(n)P(S_*^n\nu)
 =\int_{Y^r}\sum_{n\in I}u(n)
 H\bigl((S^{\times r})^n\mathbf y\bigr)\,d\nu^{\otimes r}(\mathbf y).
\end{equation}
Consequently,
\begin{equation}\label{eq:block-norm}
 \left\lVert\sum_{n\in I}u(n)P\circ S_*^n\right\rVert_{C(M(Y))}
 \leq
 \left\lVert\sum_{n\in I}u(n)H\circ(S^{\times r})^n
 \right\rVert_{C(Y^r)}.
\end{equation}
Sum~\eqref{eq:block-norm} over the blocks of an admissible sequence
$(b_k)$ and divide by $b_K$. Strong $u$-MOMO for $S^{\times r}$ gives
the property for $P$. The constant $1$ is covered by taking $r=1$ and
$f_1=1$.
Now,~\eqref{lem:polynomial-density}  gives strong $u$-MOMO on $M(Y)$.

Conversely, suppose that $(M(Y),S_*)$ has strong $u$-MOMO. For each
$r\geq1$, define
\begin{equation}\label{eq:weighted-embedding}
 \iota_r\colon Y^r\longrightarrow M(Y),\qquad
 \iota_r(y_1,\ldots,y_r)
 :=\frac1{2^r-1}\sum_{j=1}^{r}2^{j-1}\delta_{y_j}.
\end{equation}
This map is obviously continuous. It is also
injective, including at tuples with repeated coordinates. Indeed, the
mass assigned to an atom $y$ is
\[
 \frac1{2^r-1}\sum_{\{j:y_j=y\}}2^{j-1}.
\]
The uniqueness of binary expansion recovers the subset
$\{j:y_j=y\}$ from this mass, and thus recovers every coordinate.
Since $Y^r$ is compact and $M(Y)$ is Hausdorff, $\iota_r$ is a
homeomorphism onto its closed image. Moreover,
\[
 S_*\circ\iota_r=\iota_r\circ S^{\times r}.
\]
Hence $(Y^r,S^{\times r})$ is conjugate to a closed invariant subsystem
of $(M(Y),S_*)$, and~\eqref{lem:permanence} applies.
\end{proof}

Given a topological system $(X,T)$, let
\[
 Y:=X^{\mathbb N},\qquad
 S:=T^{\times\mathbb N},\qquad
 S(x_1,x_2,\ldots)=(Tx_1,Tx_2,\ldots).
\]
The space $Y$ is considered with the product topology, whence it is metrizable,
and $S$ is a homeomorphism on it. On $M(Y)$ we
use the weak-$\ast$ topology and the induced homeomorphism
\[
 S_*=(T^{\times\mathbb N})_*.
\]
This acts on measures on $X^{\mathbb N}$.

\begin{Th}\label{thm:main}
Let $(X,T)$ be a topological dynamical system. The following conditions
are equivalent:
\begin{enumerate}[(i)]
\item\label{cond:one} $(M(X),T_*)$ has strong $\bfu$-MOMO.
\item\label{cond:finite} For every $r\geq1$, $(X^r,T^{\times r})$
has strong $\bfu$-MOMO.
\item\label{cond:infinite} $(X^{\mathbb N},T^{\times\mathbb N})$
has strong $\bfu$-MOMO.
\item\label{cond:measures} $(M(X^{\mathbb N}),(T^{\times\mathbb N})_*)$
has strong $\bfu$-MOMO.
\end{enumerate}

The same result holds for the logarithmic strong $\bfu$-MOMO property.
\end{Th}

\begin{proof}
We prove the statement for a general bounded weight $u$.

\emph{(i) is equivalent to (ii).}
This is Proposition~\ref{prop:measure-momo} applied to $(X,T)$. In
particular, (i) gives strong $u$-MOMO for each Cartesian power through
the weighted Dirac embedding~\eqref{eq:weighted-embedding}, whereas
(ii) gives (i) through the block estimate~\eqref{eq:block-norm} and the
density of polynomial observables.

\emph{(ii) implies (iii).}
Let $\pi_r\colon X^{\mathbb N}\to X^r$ be the projection onto the first
$r$ coordinates. Continuous cylinder functions
\[
 G=H\circ\pi_r,\qquad r\geq1,\quad H\in C(X^r),
\]
form an algebra containing the constants, closed under complex
conjugation, and separating points of $X^{\mathbb N}$. They are
therefore uniformly dense in $C(X^{\mathbb N})$. Since $\pi_r$ is onto
and intertwines $S$ with $T^{\times r}$,
\[
 \left\lVert\sum_{n\in I}u(n)G\circ S^n\right\rVert_{C(X^{\mathbb N})}
 =\left\lVert\sum_{n\in I}u(n)H\circ(T^{\times r})^n
 \right\rVert_{C(X^r)}.
\]
Condition (ii) proves strong $u$-MOMO for each cylinder function, and the density of cylindric functions gives (iii).

\emph{(iii) implies (ii).}
Each $(X^r,T^{\times r})$ is a topological factor of $(Y,S)$ via
$\pi_r$, so~\eqref{lem:permanence} applies.

\emph{(iii) implies (iv).}
For every $r\geq1$, the system $(Y^r,S^{\times r})$ is topologically
conjugate to $(Y,S)$ by interleaving coordinates. Explicitly,
\[
 \Psi_r\bigl((x_j^{(1)})_{j\geq1},\ldots,(x_j^{(r)})_{j\geq1}\bigr)
 =(x_1^{(1)},\ldots,x_1^{(r)},x_2^{(1)},\ldots,x_2^{(r)},\ldots).
\]
Thus (iii) gives strong $u$-MOMO for every finite power of $(Y,S)$.
Proposition~\ref{prop:measure-momo}, applied to $(Y,S)$, yields (iv).

\emph{(iv) implies (iii).}
The Dirac embedding $y\mapsto\delta_y$ identifies $(Y,S)$ with a
closed invariant subsystem of $(M(Y),S_*)$.
\end{proof}

\begin{Cor}\label{cor:MOMO-measure-iterations}
Let $\boldsymbol u:\mathbb N\to\mathbb C$ be bounded, and let $(X,T)$ be a
topological dynamical system. Set
\[
 (X_0,T_0)=(X,T),\qquad
 (X_{k+1},T_{k+1})=(M(X_k),(T_k)_*)\quad(k\geq0).
\]
For every $k\geq1$, the following are equivalent:
\begin{enumerate}[(i)]
\item $(X_k,T_k)$ has the strong $\boldsymbol u$-MOMO property;
\item $(M(X),T_*)$ has the strong $\boldsymbol u$-MOMO property;
\item $(X^r,T^{\times r})$ has the strong $\boldsymbol u$-MOMO property
      for every $r\geq1$.
\end{enumerate}
The same statement holds for the logarithmic strong
$\boldsymbol u$-MOMO property.
\end{Cor}

\begin{proof}
Suppose that $(M(X),T_*)$ has strong $\boldsymbol u$-MOMO. By
Theorem~\ref{thm:main}, all finite powers of $X$ have this property. Applying the
same theorem to $X^r$ shows that $M(X^r)$ has it for each $r\geq1$.
The marginal map
\[
 q_r:M(X^r)\longrightarrow M(X)^r,\qquad
 q_r(\lambda)=((p_1)_*\lambda,\ldots,(p_r)_*\lambda),
\]
where $p_j:X^r\to X$ are the coordinate projections, is a continuous
equivariant surjection: a preimage of $(\mu_1,\ldots,\mu_r)$ is
$\mu_1\otimes\cdots\otimes\mu_r$.
Thus all finite powers of $M(X)$ have strong $\boldsymbol u$-MOMO, and
Theorem~\ref{thm:main} yields the property for $M(M(X))$. Conversely, use the Dirac
embedding $M(X)\ni\mu\mapsto\delta_\mu\in M(M(X))$.
Iteration proves the assertion; (ii)$\Leftrightarrow$(iii) is Theorem~\ref{thm:main}.
The same argument applies to logarithmic averages.
\end{proof}

\subsection{A criterion for the strong \texorpdfstring{$\bfu$}{u}-MOMO property}
Let
\[
\mathbb A:=\{1,e^{2\pi i/3},e^{4\pi i/3}\},
\qquad \mathrm{Id}_{\mathbb A}(a)=a.
\]

\begin{Prop}\label{p:rolemomo}
Let $(X,T)$ be a topological system.
Then
 it satisfies the strong $\bfu$-MOMO property if and only if for all $\nu\in M(X\times\mathbb{A},T\times {\rm Id}_{\mathbb{A}})$, $\kappa\in V(\bfu)$ and all joinings $\rho\in J((T\times {\rm Id}_{\mathbb{A}},\nu),(S,\kappa))$, we have
$$\int_{X\times\mathbb{A}\times X_{\bfu}}f\ot id_{\mathbb{A}}\ot\pi_0\,d\rho=0$$
for all $f\in C(X)$. The same property holds in the logarithmic case.\end{Prop}

\begin{proof}
We apply the Lifting Lemma, i.e.\ Proposition~3.1 from \cite{Ka-Ku-Le-Ru},  to \(T\times\operatorname{Id}_{\mathbb A}\) and \(S\).
Let \((N_j)_j\) be a sequence along which \(u\) is generic for \(\kappa\).
 The lemma provides a subsequence \((N_{j_\ell})_\ell\), integers
\[
0=b_1<b_2<\cdots,\qquad b_{k+1}-b_k\to\infty,
\]
and points \((y_k,e'_k)\in X\times \mathbb A\) such that the following sequence
\[
(x_n,e_n):=\bigl(T^{\,n-b_k}y_k,e'_k\bigr)
\qquad\text{for }b_k\le n<b_{k+1}
\]
satisfies
\[
\frac1{N_{j_\ell}}
\sum_{n<N_{j_\ell}}\delta_{(x_n,e_n,S^nu)}
\to\rho.
\]
By subdividing the orbit pieces if necessary, we may additionally arrange that
\[
\frac{b_{k+1}-b_k}{b_k}\to0,
\]
while retaining \(b_{k+1}-b_k\to\infty\).
This subdivision does not change the sequence \((x_n,e_n)\).
Choose \(K_\ell\) so that
\[
b_{K_\ell}\le N_{j_\ell}<b_{K_\ell+1}.
\]
Then
\[
\frac{N_{j_\ell}-b_{K_\ell}}{N_{j_\ell}}\longrightarrow0.
\]
Since \(f\) and \(u\) are bounded, replacing the cutoff \(N_{j_\ell}\) by \(b_{K_\ell}\) changes the normalized average by a quantity tending to zero.
Therefore,
\[
\begin{aligned}
\int_{X\times A\times X_u}f\otimes\operatorname{id}_A\otimes\pi_0\,d\rho
&=\lim_{\ell\to\infty}
\frac1{b_{K_\ell}}
\sum_{k<K_\ell}e'_k
\sum_{b_k\le n<b_{k+1}}
f(T^{\,n-b_k}y_k)u(n)\\
&=0.
\end{aligned}
\]
The last equality follows from the strong \(\bfu\)-MOMO property and \(|e'_k|=1\).

The logarithmic case follows in the same way, using the logarithmic lifting lemma
(see Proposition~3.6 in \cite{Ka-Ku-Le-Ru}) and logarithmically weighted averages.

For the other direction, in order to show that
$$\lim\frac1{b_K}\sum_{k<K}\Big|\sum_{b_k\leq n<b_{k+1}}f(T^nx_k)\bfu(n)\Big|=0,$$
it is enough to show that for a relevant choice of $(e_k)\subset \mathbb{A}$, we have
$$
\lim\frac1{b_K}\sum_{k<K}\sum_{b_k\leq n<b_{k+1}}e_kf(T^nx_k)\bfu(n)=0.$$
To show this, we can assume that
$$
\frac1{b_K}\sum_{k<K}\sum_{b_k\leq n<b_{k+1}}\delta_{(T^nx_k,e_k,S^n\bfu)}\to \rho\in M(X\times\mathbb{A}\times X_{\bfu},T\times \text{Id}_{\mathbb{A}}\times S),$$
where the $T\times \text{Id}_{\mathbb{A}}\times S$-invariance of $\rho$ follows from $K/b_K\to \infty$ when $K\to\infty$.
Moreover, the projection of $\rho$ on the $X_{\bfu}$-coordinate is $\kappa$ a measure which belongs to $V(\bfu)$.
Therefore, the limit we are interested in equals
$
\int f\ot Id_{\mathbb{A}}\ot\pi_0\,d\rho
$
 which is  zero.
\end{proof}

\subsection{
Proofs of Theorems~\ref{intro:transfer} and \ref{intro:momo7}}



We will need the following auxiliary lemma.

\begin{Lemma}\label{l:irrmult1} Under the assumptions of Theorem~\ref{intro:transfer}
there exists an (analytically) measurable map
$$
\Phi \colon M^e(Z,R)\to M^e(M(Z,R)\times X, \text{{\rm Id}}\times T)$$
which is 1-1 and $(R,\nu)$ is measure-theoretically isomorphic to $(\text{{\rm Id}}\times T,\Phi(\nu))$ for each $\nu\in M^e(Z,R)$.
\end{Lemma} \begin{proof}
Let us recall that the set
$$
\mathcal{R}:=M^{\rm graph}\big((M(Z,R)\times X)\times Z,(\text{Id}\times T)\times R\big)
$$
(see Lemma~\ref{l:sm1}) is a Borel subset
of  $M\big((M(Z,R)\times X)\times Z, (\text{Id}\times T)\times R\big)$.
Since the mapping $M(Z,R)\ni\kappa\mapsto\delta_\kappa\in M(M(Z,R))$ is continuous,
and the two marginal projections  $\mathcal R\ni \lambda\mapsto (\pi_{M(Z,R)})_*\lambda\in M(M(Z,R))$
and  $\mathcal R\ni \lambda\mapsto (\pi_Z)_*\lambda\in M(Z,R)$ are also continuous, it follows that the subset
$$
\mathcal{R}_1:=\{\lambda\in\mathcal{R}\colon \delta_{(\pi_Z)_\ast\lambda}=
(\pi_{M(Z,R)})_\ast\lambda\}
$$
is closed in $\mathcal R$.
Moreover (by our assumption),
 $$
 (\pi_Z)_\ast(\mathcal{R}_1)\supset M^e(Z,R).
 $$
By the Jankov-von Neumann theorem, there exists  an analytic selector
$$
\phi \colon M^e(Z,R)\to \mathcal{R}_1
$$
 of the projection $(\pi_Z)_\ast\restriction\mathcal R_1$.
It is straightforward to check that   the map $\Phi:=(\pi_{M(Z,R)\times X})_\ast\circ \phi$ satisfies  our claim.
\end{proof}

\begin{proof}[Proof of Theorem~\ref{intro:transfer}]
By Lemma~\ref{l:m19}, the system \((M(Z,R)\times X,\mathrm{Id}\times T)\) has the strong \(u\)-MOMO property.
We now replace \((X,T)\) by this new system, retaining the old notation \((X,T)\) for it.
 Lemma~\ref{l:irrmult1}  then provides an injective analytically measurable map
\[
\Phi:M^e(Z,R)\longrightarrow M^e(X,T)
\]
which assigns to each ergodic measure on $Z$ an
ergodic measure  on $X$ yielding isomorphic automorphisms.

Suppose that $\bfu\not\perp (Z,R)$. A standard argument gives
$\xi\in M(Z,R)$, $\kappa\in V(\bfu)$, a joining
$\rho\in J((Z,\xi),(S,\kappa))$, and a function $f\in C(Z)$ such that
\[
\int_{Z\times X_{\bfu}}f\otimes\pi_0\,d\rho\neq0.
\]
Let $P$ be a probability measure on $M^e(Z,R)$ such that $\xi=\int_{M^e(Z,R)}\mu\, dP(\mu)$. Set
$$
\nu:=\int_{M^e(X,T)}\theta\, d(\Phi_\ast(P))(\theta).$$
Since $\Phi$ sends an ergodic measure to an ergodic measure (and the underlying automorphisms are isomorphic), and $\Phi$ is 1-1, in view of Proposition~\ref{fields}, we obtain that  $(T,\nu)$ is isomorphic to $(R,\xi)$, say,  via a  map $J:(Z,\xi)\to (X,\nu)$.
Let $\rho':=\rho\circ (J\times \text{Id}_{X_{\bfu}})^{-1}$.
Then $\rho'$ is a joining  of $(T,\nu)$ with $(S,\kappa)$, and
$$
\int f\circ J^{-1}\ot\pi_0\,d\rho'\neq0.
$$
 Approximating $f\circ J^{-1}$ by a continuous function $G\in C(X)$, we obtain that
$\int G\ot\pi_0\,d\rho'\neq0$.
Since $(X,T)$ has the strong $\bfu$-MOMO property, we obtain a contradiction with Proposition~\ref{p:rolemomo}.

The logarithmic case follows by the same argument, using logarithmic empirical measures and the logarithmic version of the joining criterion.
\end{proof}

\begin{proof}[Proof of Theorem \ref{intro:momo7}]
By Theorem~\ref{intro:obstructions}~(i), \(\mathcal F=\mathcal F_{\text{ec}}\).

Suppose first that \(C_{\mathcal F}\perp \bfu\).
By the equivalence  from \cite{Ka-Ku-Le-Ru}, every topological system in \(C_{\mathcal F}\) satisfies the strong $\bfu$-MOMO property.
Since \((X,T)\) is a universal model for \(\mathcal F\), all its invariant measures yield systems in \(\mathcal F\).
Thus, \((X,T)\in C_{\mathcal F}\), and it has the strong $\bfu$-MOMO property.

Conversely, suppose that \((X,T)\) has the strong $\bfu$-MOMO property.
Let \((Z,R)\in C_{\mathcal F}\).
For each \(\nu\in M^e(Z,R)\), the system \((Z,\nu,R)\) belongs to \(\mathcal F\).
By the universality of the model,
there exists  a measure \(\nu'\in M(X,T)\) such that
\[
(Z,\nu,R)\cong(X,\nu',T).
\]
The measure \(\nu'\) is ergodic because the system on the left is ergodic. Therefore, the assumptions of Theorem~\ref{intro:transfer} hold, and
\[
(Z,R)\perp \bfu.
\]
Since \((Z,R)\) was arbitrary, \(C_{\mathcal F}\perp \bfu\).
\end{proof}

\begin{Cor}\label{cor:topgen-momo}
Let $(X,T)$ be a topological system and let
$\bfu:\N\to\D$ satisfy $\|\bfu\|_{u^1}=0$.
Then the following are equivalent:
\begin{enumerate}[(i)]
\item $\mathcal C_{\cf{(X,T)}}\perp\bfu$;
\item $(X^r,T^{\times r})$ has the strong
$\bfu$-MOMO property for every $r\geq1$;
\item $(X^{\N},T^{\times\N})$ has the strong
$\bfu$-MOMO property.
\end{enumerate}
\end{Cor}

\begin{proof}
If $\cf(X,T)$ is trivial, every $(Z,R)\in\mathcal C_{\cf(X,T)}$
has a unique invariant measure, a Dirac mass at a fixed point $z_0$. For $f\in C(Z)$, the Birkhoff averages of
$|f-f(z_0)|$ converge uniformly to zero. Since $|\bfu(n)|\leq1$,
this gives \eqref{eq:strongMOMO-bk} for $f-f(z_0)$. The constant part
satisfies the same condition by $\|\bfu\|_{u^1}=0$. Thus every system
in $\mathcal C_{\cf(X,T)}$ has the strong $\bfu$-MOMO property.
All finite and countable Cartesian powers of $(X,T)$ belong to
$\mathcal C_{\cf(X,T)}$, since their invariant measures are joinings
of their marginals. This proves (i)--(iii) in the trivial case.

Assume now that $\cf(X,T)$ is nontrivial. By Theorem~\ref{intro:topgen}(ii),
the system
\[
\bigl(M(X^{\N}),(T^{\times\N})_*\bigr)
\]
is a universal model for $\cf{(X,T)}$.
Hence, by Theorem~\ref{intro:momo7},
condition~(i) is equivalent to the strong
$\bfu$-MOMO property of this model.
The equivalence with conditions~(ii)
and~(iii) follows from
Theorem~\ref{thm:main}.
\end{proof}

\begin{Remark}
Let $R$ be a nontrivial ergodic automorphism,
and let $(X,T)$ and $(Y,S)$ be two uniquely
ergodic topological models of $R$.
Then, for every $\bfu:\N\to\D$ satisfying
$\|\bfu\|_{u^1}=0$, the following conditions
are equivalent:
\begin{enumerate}[(i)]
\item $(X^r,T^{\times r})$ has the strong
$\bfu$-MOMO property for every $r\geq1$;
\item $(Y^r,S^{\times r})$ has the strong
$\bfu$-MOMO property for every $r\geq1$.
\end{enumerate}
Indeed, unique ergodicity implies
\[
\cf{(X,T)}=\cf(R)=\cf{(Y,S)},
\]
so the assertion follows immediately from
Corollary~\ref{cor:topgen-momo}.
Thus, the simultaneous strong $\bfu$-MOMO
property of all finite Cartesian powers
does not depend on the choice of a
uniquely ergodic model of $R$.
\end{Remark}

\section{Proofs of Propositions \ref{intro:bridge}, \ref{t:m1}, \ref{intro:mobius-proper} and \ref{intro:msj17}}

Let $\Lambda\subset\T$ be a Borel subgroup. On each ergodic component $(X_{\bfu},\kappa_\gamma,S)$, let $\mathcal{K}^\Lambda_\gamma$
denote the maximal factor with discrete spectrum whose eigenvalue group is contained in $\Lambda$
(equivalently: its $L^2$-space is the closed linear span of eigenfunctions with eigenvalues in $\Lambda$).
Let $\mathcal{K}^\Lambda_{\rm rel}$ denote the corresponding relative $\Lambda$-Kronecker  factor,  see Lemma~\ref{kapitan}.

\begin{Prop}\label{prop:lambda-orth}
For $f=\pi_0\in L^2(X_{\bfu},\kappa)$ the following are equivalent:
\begin{enumerate}[(i)]
\item $\pi_0\perp L^2\bigl(\mathcal{K}^\Lambda_{\rm rel}\bigr)$.
\item $\displaystyle \int_\Gamma\left(\sum_{\lambda\in\Lambda}
    \sigma_{\pi_0,\gamma}(\{\lambda\})^2\right)\,d\PP(\gamma)=0$.
\end{enumerate}
\end{Prop}

\begin{proof}
Since $\gamma\mapsto\kappa_\gamma$ is Borel
and $\kappa\mapsto\sigma_{\pi_0,\kappa}$
is weak-* continuous, the family
$\gamma\mapsto\sigma_{\pi_0,\gamma}$
is Borel. Moreover,
\[
\sum_{\lambda\in\Lambda}
\sigma_{\pi_0,\gamma}(\{\lambda\})^2
=
(\sigma_{\pi_0,\gamma}\otimes
 \sigma_{\pi_0,\gamma})(\Delta_\Lambda),
\]
where
$\Delta_\Lambda=\{(z,z):z\in\Lambda\}$.
Since $\Lambda$ is Borel, the expression
is measurable in $\gamma$.
Fix an ergodic component $\gamma$. In the ergodic system $(X_{\bfu},\kappa_\gamma,S)$, the factor $\mathcal{K}^\Lambda_\gamma$
is the closed span of eigenfunctions whose eigenvalues lie in $\Lambda$.
If $\sigma_{\pi_0,\gamma}(\{\lambda\})>0$ for some $\lambda\in\Lambda$, then $\pi_0$ has a nontrivial spectral atom at $\lambda$,
hence a nonzero projection onto the corresponding eigenspace, and therefore $\pi_0\not\perp L^2(\mathcal{K}^\Lambda_\gamma)$.
Conversely, if $\sigma_{\pi_0,\gamma}(\{\lambda\})=0$ for all $\lambda\in\Lambda$, then the spectral measure of $\pi_0$ has no point mass on $\Lambda$,
so $\pi_0$ is orthogonal to the span of all eigenfunctions with eigenvalues in $\Lambda$, i.e.\ $\pi_0\perp L^2(\mathcal{K}^\Lambda_\gamma)$.

Since the terms are nonnegative,
\[
\sum_{\lambda\in\Lambda}\sigma_{\pi_0,\gamma}(\{\lambda\})^2=0
\quad\Longleftrightarrow\quad
\sigma_{\pi_0,\gamma}(\{\lambda\})=0\ \text{ for all }\lambda\in\Lambda.
\]
Thus, condition (ii) is equivalent to $\pi_0\perp L^2(\mathcal{K}^\Lambda_\gamma)$ for $\PP$-a.e.\ $\gamma$.

Finally, by construction, $\mathcal{K}^\Lambda_{\rm rel}$ is (cf.\ Lemma~\ref{kapitan}) the direct integral of the fibers $\mathcal{K}^\Lambda_\gamma$,
so $\pi_0\perp L^2(\mathcal{K}_{\rm rel}^\Lambda)$ holds iff $\pi_0\perp L^2(\mathcal{K}^\Lambda_\gamma)$ for $\PP$-a.e.\ $\gamma$.
\end{proof}
By Corollary~\ref{rabit},
$\mathcal{K}^\Lambda_{\rm rel}=\mathcal{A}_{{\rm {\bf{DISP}}(\Lambda)_{ec}}}(S,\kappa)$.
Therefore, condition (ii) (applied to all Furstenberg systems $\kappa\in V(\bfu)$) in the above proposition is equivalent to the Veech condition (for $\bfu$).

\begin{proof}[Proof of Proposition \ref{intro:bridge}]
Recall that
\[
A_{2,0}(y,z)=(y,yz).
\]
\((i)\Longleftrightarrow(iv)\).
By Lemma~\ref{kapitan}  and Corollary~\ref{rabit}, the maximal \(\mathrm{DISP}(\Lambda)_{\text{ec}}\)-factor of a Furstenberg system \((X_u,\kappa,S)\) is the  relative \(\Lambda\)-Kronecker factor \(\mathcal K^\Lambda_{\mathrm{rel}}\) of this system.
Therefore, the
 Veech criterion from \cite[Theorem A]{Ka-Ku-Le-Ru} implies that   (i) is equivalent to
\[
\pi_0\perp L^2(\mathcal K^\Lambda_{\mathrm{rel}},\kappa)
\qquad\text{for every }\kappa\in V(u).
\]
By Proposition~\ref{prop:lambda-orth}, this is precisely condition (iv).

\noindent \((i)\Longrightarrow(iii)\).
Fix a nonempty compact  subset \(C\subseteq\Lambda\).
Each ergodic invariant measure of \(A_{2,0}|_{C\times\mathbb T}\) is concentrated on a fibre \(\{y\}\times\mathbb T\), where the transformation is the rotation by \(y\).
The  eigenvalues of this transformation  belong to the subgroup generated by \(y\), hence to \(\Lambda\).
Thus,
\[
(C\times\mathbb T,A_{2,0})
\in \mathcal{C}_{\mathrm{DISP}(\Lambda)_{ec}}.
\]
The  equivalence between the orthogonality and the strong $\bfu$-MOMO from \cite{Ka-Ku-Le-Ru} yields  (iii).

\

\noindent\((iii)\Longrightarrow(iv)\).
Suppose that (iv) fails for some Furstenberg measure \(\kappa\).
By Proposition~\ref{prop:lambda-orth},
\[
\pi_0\not\perp L^2(\mathcal K^\Lambda_{\mathrm{rel}},\kappa).
\]
The linear span of the
 bounded relative \(\Lambda\)-eigenfunctions is closed under complex conjugation
 and dense in $L^2(\mathcal K^\Lambda_{\mathrm{rel}},\kappa)$.
 Consequently, there exist a bounded relative eigenfunction \(v\) and an invariant measurable function \(a:X_u\to\Lambda\) such that
\[
v\circ S=av \quad\text{and }\quad
\int_{X_u}v\pi_0\,d\kappa\ne0.
\]
Thanks to  inner regularity of the probability measure \(\kappa\circ a^{-1}\),
there exists  a compact set \(C\subseteq\Lambda\), containing \(1\), such that
\[
\int_{X_u}v\,\mathbf 1_{\{a\in C\}}\pi_0\,d\kappa\ne0.
\]
Indeed, the discarded integral can be made arbitrarily small because \(v\) and \(\pi_0\) are bounded.
Put \(L:=\|v\|_\infty\), and define
\[
\Theta(x):=
\begin{cases}
\bigl(a(x),\,v(x)/|v(x)|,\,|v(x)|\bigr),
 & a(x)\in C,\ v(x)\ne0,\\[2mm]
(1,1,0),&\text{otherwise}.
\end{cases}
\]
This is a measurable map taking values in
\[
W=C\times\mathbb T\times[0,L].
\]
Since \(a\) and \(|v|\) are invariant,
\[
\Theta\circ S=R_C\circ\Theta
\quad\text{ and }\quad
R_C(y,z,t)=(y,yz,t).
\]
By (iii) and Lemma~\ref{l:m19}, \((W,R_C)\) satisfies the strong $\bfu$-MOMO.
However, the joining of \((W,\kappa\circ\Theta^{-1},R_C)\) and \((X_u,\kappa,S)\) given by
\[
\rho=\kappa\circ (\Theta,\mathrm{id}_{X_u})^{-1}
\]
and the continuous function \(F(y,z,t)=tz\) satisfy
\[
\int_{W\times X_u}F\otimes\pi_0\,d\rho
=
\int_{X_u}v\,\mathbf 1_{\{a\in C\}}\pi_0\,d\kappa
\ne0.
\]
This contradicts Proposition~\ref{p:rolemomo}, applied with its auxiliary \(\mathbb A\)-coordinate fixed at \(1\).
Hence (iv) holds.

\

\noindent
\((ii)\Longleftrightarrow(iii)\).
For a compact subset  \(C\subseteq\Lambda\),
apply \cite[Lemma 1.8]{Ka-Le-Ri-Te} to the bounded sequence in the normed space \(C(C)\) given by
\[
z_n(y)=u(n)y^n, \quad n\in\Bbb N.
\]
It identifies  (ii) for  \(C\) with the block condition
\[
\frac1{b_K}\sum_{k<K}
\sup_{y\in C}
\left|\sum_{b_k\le n<b_{k+1}}u(n)y^n\right|
\longrightarrow0
\]
for every increasing sequence with \(b_{k+1}-b_k\to\infty\). The same equivalence holds logarithmically.
Applying
 (iii) to the observable \((y,z)\mapsto z\) we obtain this block condition.
  Therefore (ii) holds.

Conversely, assume that (ii) holds.
 For integers \(p,q\), consider the character
\[
\chi_{p,q}(y,z):=y^p z^q.
\]
Then
\[
\chi_{p,q}\!\left(A_{2,0}^n(y,z)\right)
=y^p z^q y^{qn}.
\]
The strong $\bfu$-MOMO condition for  $\chi_{p,q}$  follows from the block condition for the compact set
\[
C^{(q)}:=\{y^q:y\in C\}\subseteq\Lambda.
\]
This also covers \(q=0\), when \(C^{(0)}=\{1\}\).
The finite linear combinations of these characters are uniformly dense in \(C(C\times\mathbb T)\).
Thus, the  strong $\bfu$-MOMO holds for every continuous observable, proving (iii).

For the logarithmic version, use the logarithmic Veech criterion, Proposition~\ref{p:rolemomo}  and \cite[Lemma 1.8]{Ka-Le-Ri-Te}.
 The compact-restriction argument above applies without modification.
\end{proof}

As a corollary we obtain the following.

\begin{proof}[Proof of Proposition~\ref{t:m1}]
By \cite[Corollary 1.10]{Ka-Ku-Le-Ru},
$$
\|\bfu\|_{u^2}=0
\quad\Longleftrightarrow\quad
\mathcal{C}_{\mathrm{DISP}_{\mathrm{ec}}}\perp \bfu.
$$
Apply Proposition~\ref{intro:bridge} with \(\Lambda=\mathbb T\).
Since
\({\rm{\bf{DISP}}}(\mathbb T)={\rm{\bf{DISP}}}\), the latter condition is equivalent to
\[
\lim_{H\to\infty}\limsup_{M\to\infty}
\frac1M\sum_{m<M}
\sup_{y\in C}
\left|\frac1H\sum_{h<H}u(m+h)y^h\right|=0
\]
for every nonempty compact subset \(C\subseteq\mathbb T\).

Because \(\mathbb T\) itself is compact, this is equivalent to the same condition with \(C=\mathbb T\): that condition implies all the others by restricting the supremum. Writing \(y=e^{2\pi i\alpha}\), we obtain exactly the local \(1\)-Fourier uniformity condition~(\ref{l1fu1}).

The logarithmic assertion follows from the logarithmic versions of the same results.
\end{proof}

\begin{proof}[Proof of Proposition~\ref{intro:mobius-proper}]
\noindent\textit{(i).} By the Steinhaus theorem, a proper Borel subgroup of $\T$ has Haar
measure zero. Thus every nonempty compact set $C\subset\Lambda$ is null.
By the M\"obius version of \cite[Corollary~1.1]{Ka-Le-Ri-Te},
\begin{equation}\label{eq:local-log-mobius}
 \lim_{H\to\infty}\limsup_{M\to\infty}
 \frac1{\log M}\sum_{m=1}^M\frac1m
\sup_{y\in C}
\left|\frac1H\sum_{h=1}^H\mob(m+h)y^h\right|=0.
\end{equation}
The implication $(ii)\Rightarrow(i)$ in the logarithmic version of
Proposition~\ref{intro:bridge}, applied with $\bfu=\mob$, now gives
$\mathcal{C}_{{\rm {\bf DISP}}(\Lambda)_{\rm ec}}\perp_{\log}\mob$.  (Note that required first-seminorm cancellation
of $\mob$ is known \cite{Ma-Ra} and also follows from the one-frequency case $C=\{1\}$ of
\eqref{eq:local-log-mobius}.)

The equivalence between orthogonality of an ec-class and the strong MOMO
property of all its topological systems \cite{Ka-Ku-Le-Ru}, in its logarithmic
form, shows that each $(Z,R)\in \mathcal{C}_{{\rm {\bf DISP}}(\Lambda)_{\rm ec}}$ has the logarithmic strong
$\mob$-MOMO property. The assertion concerning a single set $A$ of full
logarithmic density, valid for every $f\in C(Z)$ and uniformly on $Z$,
then follows from \cite[Theorem~1.1]{Go-Le-Ru1}.

\medskip
\noindent
\textit{(ii).} Let $C\subset\Lambda$ be nonempty and compact. By monotonicity of
packing dimension, $\dimP C=0$. The local Fourier uniformity theorem of
Huang--Xu--Ye for compact sets of packing dimension zero \cite{Hu-Xu-Ye}
gives, directly for the M\"obius function,
\begin{equation}\label{eq:local-cesaro-mobius}
 \lim_{H\to\infty}\limsup_{M\to\infty}
 \frac1M\sum_{m=1}^M
 \sup_{y\in C}
\left|\frac1H\sum_{h=1}^H\mob(m+h)y^h\right|=0.
\end{equation}
{Consequently, the implication $(ii)\Rightarrow(i)$ in
Proposition~\ref{intro:bridge} gives} $\mathcal{C}_{{\rm {\bf DISP}}(\Lambda)_{\rm ec}}\perp\mob$. {(The required condition $\|\mob\|_{u^1}=0$
is known \cite{Ma-Ra}.)}
\end{proof}

\begin{proof}[Proof of Proposition~\ref{intro:msj17}]
Let $\bfu:\N\to\D$ be multiplicative with $\|\bfu\|_{u^1}=0$. Since $T$ is weakly mixing and has MSJ, its distinct
prime powers are disjoint \cite[Corollary~6.5]{Ju-Ru}.
Moreover, $T^p$ and $T^q$ are simple, hence PID,
by \cite[Theorem~6.1]{Ju-Ru}.
Any joining of their $s$-fold Cartesian powers
is pairwise independent, and therefore is the
product joining by \cite[Proposition~5.3]{Ju-Ru}.
Consequently,
\[
  (T^{\times s})^p\perp(T^{\times s})^q
  \qquad
  (s\geq 1,\quad p\neq q\text{ primes}).
\]
Thus every $T^{\times s}$ has AOP
(see \cite{Ab-Ku-Le-Ru} for the definition).
By \cite{Ab-Ku-Le-Ru}, every uniquely
ergodic model $(Y_s,S_s)$ of $T^{\times s}$
has the strong $\bfu$-MOMO property;
the required cancellation for constant functions
follows from $\|\bfu\|_{u^1}=0$.

Fix a uniquely ergodic model $(X_0,T_0)$ of $T$. Fix $r\geq 1$. By the unique ergodicity of $(X_0,T_0)$, every ergodic
invariant measure on $X_0^r$ is an ergodic $r$-fold self-joining of $T_0$.
The MSJ property implies that there are only countably many such
measures, each yielding a system isomorphic to $T^{\times s}$ for some
$1\leq s\leq r$. Hence \cite[Theorem~4.1]{Ka-Le-Ra}, through the
implication $\mathrm{PF1}\Rightarrow\mathrm{PF3}$, gives the strong
$\bfu$-MOMO property for $(X_0^r,T_0^{\times r})$.

Since $r$ was arbitrary and $\cf(X_0,T_0)=\cf(T)$,
Corollary~\ref{cor:topgen-momo} yields
$\mathcal C_{\cf(T)}\perp\bfu$.
By Theorem~\ref{intro:momo7}, every universal model
of $\cf(T)$ has the strong $\bfu$-MOMO property.
\end{proof}

\noindent
\underline{AI Declaration}:
This article draws on our earlier preprint \cite{Aa-Da-Ku-Le}, which we prepared without AI assistance. We used ChatGPT and Claude to help edit and organize the present manuscript, and review mathematical arguments. We take full responsibility for the article’s content.

\vspace{2ex}

\noindent
\underline{Acknowledgments}: 
The research of the second, third and fourth authors was supported in part by Narodowe Centrum
Nauki under  grant UMO-2026/61/B/ST1/00295.

%
%
%

\par\medskip
\begin{samepage}
\noindent
School of Math. Sciences,\\
Tel Aviv University,\\
69978 Tel Aviv, Israel

\medskip\noindent
Faculty of Mathematics and Computer Science\\
Nicolaus Copernicus University,\\
Chopin street 12/18, 87-100 Toru\'n, Poland

\smallskip\noindent
and B. Verkin Institute for Low Temperature Physics and Engineering\\
of the National Academy of Sciences of Ukraine\\
47 Nauky Ave., Kharkiv, 61103, Ukraine

\medskip\noindent
Faculty of Mathematics and Computer Science\\
Nicolaus Copernicus University,\\
Chopin street 12/18, 87-100 Toru\'n, Poland

\smallskip\noindent
\texttt{aaro@tau.ac.il}, \texttt{alexandre.danilenko@gmail.com},\\
\texttt{joasiak@mat.umk.pl}, \texttt{mlem@mat.umk.pl}
\end{samepage}

\end{document}